\documentclass[11pt,a4paper]{amsart}

\usepackage[a4paper,margin=2.35cm,headheight=15pt]{geometry}
\usepackage[T1]{fontenc}
\usepackage[utf8]{inputenc}
\usepackage{lmodern}
\usepackage{amsmath,amssymb,amsthm,mathtools,enumerate}
\usepackage{booktabs}
\usepackage{microtype}
\usepackage[backref]{hyperref}

\numberwithin{equation}{section}

\newtheorem{theorem}{Theorem}[section]
\newtheorem{lemma}[theorem]{Lemma}
\newtheorem{proposition}[theorem]{Proposition}
\newtheorem{corollary}[theorem]{Corollary}
\theoremstyle{definition}
\newtheorem{definition}[theorem]{Definition}
\newtheorem{example}[theorem]{Example}
\theoremstyle{remark}
\newtheorem{remark}[theorem]{Remark}

\title[Sharp Young Inequalities]{Sharp Young inequalities on locally compact groups}

\author{Jinsong Wu}
\address{Jinsong Wu, Beijing Institute of Mathematical Sciences and Applications, Beijing 101408, China}
\email{wjs@bimsa.cn}

\author{Fulin Yang}
\address{Fulin Yang, Beijing Institute of Mathematical Sciences and Applications, Beijing 101408, China}
\address{Yau Mathematical Sciences Center, Tsinghua University, Beijing 100084, China}
\email{fulinyang@bimsa.cn}

\date{}


\begin{document}

\begin{abstract}
In this paper,  we give the optimal constants respectively for the Young inequality and the reverse Young inequality on second countable locally compact group.
\end{abstract}

\maketitle

\section{Introduction}\label{sec:introduction}
Young's convolution inequality originates in the work of Young
\cite{You1912} and is one of the basic bilinear estimates in harmonic
analysis.  Let $G$ be a locally compact group equipped with a left Haar
measure.  Its convolution is
\begin{align*}
 (f*g)(x)=\int_{G}f(y)g(y^{-1}x)\,dy.
\end{align*}
For a nonunimodular group, the form compatible with a fixed left Haar
measure is the modularly balanced convolution
\begin{align*}
 f*\left(g\Delta_{G}^{\frac{1}{p'}}\right),
\end{align*}
where $\Delta_{G}$ is the modular function.  This normalization goes
back to the general locally compact formulation used by Klein and
Russo \cite{KR1978} and is also used in \cite{Sat2024}.  Standard
background on Haar measure, modular functions, and convolution may be
found in \cite{Fol2016}.  More general Lebesgue versions have
been studied, for example, in \cite{MG2020}.  

For functions on $\mathbb{R}^{d}$, the optimal constant in the forward
Young inequality was determined independently by Beckner
\cite{Bec1975} and Brascamp--Lieb \cite{BL1976}.  Brascamp and Lieb
also determined the optimal constant in the reverse range, and Barthe
later gave a direct proof treating the two ranges in a unified manner
\cite{Bar1998}.  The constants are expressed through
\begin{align}
 B_{s}
 =\frac{s^{\frac{1}{2s}}}{|s'|^{\frac{1}{2s'}}},
 \qquad
 s'=\frac{s}{s-1}.
 \label{eq:B-s-definition}
\end{align}
For $1<s<\infty$, the absolute value in \eqref{eq:B-s-definition} is redundant. For $0<s<1$, one has $s'<0$. We use the continuous conventions $B_{1}=B_{\infty}=1.$

The sharp Euclidean theory is a distinguished case of the
Brascamp--Lieb family.  Lieb proved Gaussian optimality for general
Brascamp--Lieb data \cite{Lie1990}, while Bennett, Carbery, Christ, and
Tao characterized extremizers \cite{BCCT2008}.  Barthe's reverse Brascamp--Lieb theorem
\cite{BarReverse1998}, and later forward--reverse extensions
\cite{LCCV2018,CL2021,BW2022}, place reverse Young inequalities in a
broader multilinear framework.  Bennett and Bez gave direct proofs of sharp multilinear Young
and reverse Young inequalities \cite{BB2009}.  A sharp analogue on
the sphere was obtained by Carlen, Lieb, and Loss \cite{CLL2004}.

This theory is linked to the Pr\'ekopa--Leindler and
Brunn--Minkowski inequalities, heat-flow monotonicity, entropy
subadditivity, and the entropy-power inequality; see
\cite{BL1976,Bar1998,CCE2009,DCT1991,Tos2014,WM2014,San2015}.  These
links place sharp Young and reverse Young inequalities at the
intersection of harmonic analysis, probability and information
theory, optimal transport, and nonlinear integral inequalities.
Nonlinear Brascamp--Lieb theory also has applications to Fourier
restriction, Kakeya-type estimates, and nonlinear partial
differential equations; see \cite{BBBCF2020} and the references
therein.

Fourier duality for Brascamp--Lieb data on discrete and compact
abelian groups was developed by Bennett and Jeong \cite{BJ2022}.
Bennett and Cowling subsequently established a Fourier-dual structure
theorem for arbitrary locally compact abelian groups \cite{BC2024}.
Their results recover the sharp forward constant from the Euclidean vector component.  

The sharp-constant problem on nonabelian groups has a substantial
history.  Fournier proved that the constant one is not sharp on a unimodular locally compact group without
compact open subgroups \cite{Fou1977}.  Nielsen later treated the
modularly balanced inequality on general locally compact groups and
calculated the forward constant for simply connected solvable Lie
groups and nilpotent Lie groups \cite{Nie1994}.  Klein and Russo
established extension estimates for semidirect products and applied
sharp convolution estimates to the Hausdorff--Young inequality on Heisenberg groups \cite{KR1978}.
Related sharpness and compact-open-subgroup phenomena were studied by
Quek and Yap \cite{QY1983}.

Saeki related Young's inequality to the $L^{p}$-conjecture for locally
compact groups \cite{Sae1990}.  Beyond the value of the optimal
constant, Christ established a stability theory for Euclidean
near-extremizers \cite{Chr2019}.  For Heisenberg groups, where the
sharp constant is known to agree with the Euclidean constant in the
same topological dimension although extremizers do not exist, Christ
gave a precise description of near-extremizing triples
\cite{Chr2017}.  O'Neill subsequently obtained a quantitative
stability theorem for the Heisenberg convolution inequality
\cite{ONe2021}.  These works concern the geometry of near equality and
are complementary to the global constants determined below.

The distinction between local and global constants is essential.
Bennett etc \cite{BBBCF2020} proved, as a consequence
of their nonlinear Brascamp--Lieb theorem, that the sharp forward Young
constant on shrinking neighborhoods of the identity of an arbitrary
Lie group converges to the Euclidean constant of its tangent Lie
algebra.  This local theorem does not by itself
determine the global constant: for example, a compact group has global
Young constant one, whereas the nontrivial local Euclidean constant is
strictly smaller than one in the interior range.  Related local
comparison and transplantation ideas enter the study of sharp
Hausdorff--Young constants on Lie groups \cite{CMMP2019}.

For semisimple groups, the Kunze--Stein phenomenon and its endpoint
forms provide convolution improvements away from the Young scaling
surface; see Cowling \cite{Cow1978} and Ionescu \cite{Ion2000}.  They
do not determine the sharp Young constants considered here, but form
an important part of the surrounding semisimple convolution theory.
The contraction of semisimple groups to Cartan motion groups has a
representation-theoretic precedent in the work of Dooley and Rice
\cite{DR1985}.  Our contraction argument is instead a norm-level
comparison for compactly supported functions and their convolution
quotients.

For unimodular locally compact groups, Satomi \cite{Sat2023,Sat2024} derived forward upper and reverse lower bounds. 
He also obtained a convex-functional convolution inequality \cite{Sat2022} and pushforward formulas  \cite{SatPush2026} of nonunimodular groups in terms of modular functions; this is closely related to the
measure-theoretic framework used below.  Very recently, Cowling, Li, and Liang initiated a nonabelian Brascamp--Lieb theory for compact and homogeneous Lie groups \cite{CLL2026}. 

Sharp convolution estimates are also closely connected with Fourier
inequalities.  Iterated convolution and Plancherel identities allow
Young-type bounds to be compared with Hausdorff--Young constants, as
in \cite{KR1978,CMMP2019}; operator-valued Fourier estimates on
nilpotent Lie groups were obtained in \cite{BSL2003}.  Fourier
inequalities for group extensions were studied by F\"uhr \cite{Fue2006}; compact-extension results were
developed by Baklouti and Inoue \cite{BI2020}.  Recent sharp
Hausdorff--Young results cover completely solvable and finite-center
semisimple Lie groups \cite{WY2026HY}, and quantum Euclidean spaces and Heisenberg groups \cite{QX2026}.  Young's
inequality for locally compact quantum groups was established in
\cite{LWW2017}, while optimal constant-one inequalities for a
different convolution on quantum tori appear in \cite{STTZ2026}.
Sharp Hausdorff--Young inequalities for several non-Kac locally
compact quantum groups and scaling Fourier--Young inequalities were
obtained in \cite{WY2026QG,WY2026Scaling}.  These operator-algebraic
results use different Fourier transforms or convolutions and are cited
as parallel developments.

By the Gleason--Yamabe theorem \cite{Gle1952,Yam1953}, there are an open subgroup
$G_{0}\subseteq G$ and a compact normal subgroup
$C\triangleleft G_{0}$ such that $G_{0}/C$ is a Lie group.  The
noncompact Lie dimension is
\begin{align*}
 \mathrm{n}(G) ={}\dim(G_{0}/C)- \max\left\{ \dim(K):K\subseteq G_{0}/C\text{ is a compact subgroup} \right\}.
\end{align*}
The value is independent of the choices.  It is invariant under
passage to an open subgroup and under quotienting by a compact normal
subgroup; see \cite[Proposition~2.8 and Corollaries~2.9--2.10]{JTZ2023}.
The same invariant occurs naturally in recent nonabelian
Brunn--Minkowski theory \cite{JTZ2023,JT2026}.  For a connected
finite-center semisimple group with maximal compact subgroup $K$, it
equals $\dim(G/K)$.  For an infinite central cover, unwrapping a
central circle creates an additional noncompact direction, and
$\mathrm{n}(G)$ records this change.

Our main theorem determines the sharp Young and reverse Young constants.

\begin{theorem}\label{thm:main}
Let $G$ be a second countable locally compact group. The following assertions hold.
\begin{enumerate}[\rm(i)]
 \item\label{item:main-forward} Let $1\leq p,q,r\leq\infty$ satisfy $\frac{1}{p}+\frac{1}{q}=1+\frac{1}{r}.$
 Then every $f\in L^{p}(G)$ and $g\in L^{q}(G)$ satisfy
 \begin{align*}
  \left\|f*\left(g\Delta_{G}^{\frac{1}{p'}}\right)\right\|_{L^{r}(G)}
  \leq
  \left(\frac{B_{p}B_{q}}{B_{r}}\right)^{\mathrm{n}(G)}
  \|f\|_{L^{p}(G)}\|g\|_{L^{q}(G)}.
 \end{align*}
 The constant in this inequality is optimal.
 \item\label{item:main-reverse} Let $0<p,q,r<1$ satisfy $\frac{1}{p}+\frac{1}{q}=1+\frac{1}{r}.$
 Then all nonnegative $f\in L^{p}(G)$ and $g\in L^{q}(G)$ satisfy
 \begin{align*}
  \left\|f*\left(g\Delta_{G}^{\frac{1}{p'}}\right)\right\|_{L^{r}(G)}
  \geq
  \left(\frac{B_{p}B_{q}}{B_{r}}\right)^{\mathrm{n}(G)}
  \|f\|_{L^{p}(G)}\|g\|_{L^{q}(G)}.
 \end{align*}
 The constant in this inequality is optimal.
\end{enumerate}
\end{theorem}

The analytic core of Theorem~\ref{thm:main} is the following semisimple theorem.  Since semisimple groups are unimodular, its convolution admits $\Delta_{G}=1$.

\begin{theorem}\label{thm:semisimple-main}
Let $G$ be a connected real semisimple Lie group and let
\begin{align*}
 \mathrm{n}(G)
 =\dim(G)-\max\{\dim(C):C\subseteq G\text{ is compact}\}.
\end{align*}
In the exponent range of
Theorem~\ref{thm:main}\,(\ref{item:main-forward}),
\begin{align*}
 \|f*g\|_{L^{r}(G)}
 \leq
 \left(\frac{B_{p}B_{q}}{B_{r}}\right)^{\mathrm{n}(G)}
 \|f\|_{L^{p}(G)}\|g\|_{L^{q}(G)},
\end{align*}
and the constant is optimal.  In the exponent range of
Theorem~\ref{thm:main}\,(\ref{item:main-reverse}), all nonnegative $f$ and
$g$ satisfy
\begin{align*}
 \|f*g\|_{L^{r}(G)}
 \geq
 \left(\frac{B_{p}B_{q}}{B_{r}}\right)^{\mathrm{n}(G)}
 \|f\|_{L^{p}(G)}\|g\|_{L^{q}(G)},
\end{align*}
and this constant is also optimal.
\end{theorem}

The Haar normalization does not affect either optimal constant. Indeed, if Haar measure is multiplied by a positive number $c$, then the left-hand side of either inequality is multiplied by $c^{1+\frac{1}{r}}$, whereas the product on the right-hand side is multiplied by $c^{\frac{1}{p}+\frac{1}{q}}$.

Thus, even in the semisimple case, the global result contains two
features not supplied by the known forward subgroup comparison: the
matching sharpness inequality and the reverse estimate.  Arbitrary
centers introduce a further global issue because the Lie algebra alone
does not detect an unwrapped compact central direction.

{\bf Organisation of the paper.}
In Section~\ref{sec:preliminaries}, we record the analytic and measure theoretic preliminaries. In Sections~\ref{sec:extensions}--\ref{sec:proof-main}, we prove the finite-center semisimple theorem.
In Section~\ref{sec:global-reduction}, we treat arbitrary semisimple global forms.
In Section~\ref{sec:connected-lie-groups}, we prove the theorem for all connected Lie groups.
In Section~\ref{sec:locally-compact-groups}, we complete the proof for second countable locally compact groups.
In Section~\ref{sec:examples}, we give classical and exceptional examples.

\section{Preliminaries}
\label{sec:preliminaries}

\subsection{Haar measures and weighted Young constants}

Let $L$ be a second countable locally compact group, let $d\mu_{L}$ be a left Haar measure, and let $\Delta_{L}$ be the modular function with the convention
\begin{align*}
 \int_{L}u(xy)\,d\mu_{L}(x)=\Delta_{L}(y)^{-1}\int_{L}u(x)\,d\mu_{L}(x).
\end{align*}
The corresponding right Haar measure is
\begin{align*}
 d\nu_{L}(x)=\Delta_{L}(x)^{-1}\,d\mu_{L}(x).
\end{align*}
Equivalently, inversion sends $d\mu_{L}$ to $d\nu_{L}$.
We refer to \cite{Fol2016} for these standard Haar-measure conventions.

We record the following standard two-order form of Weil's formula.
The distinction between left and right Haar measure on the second
factor is essential.

\begin{lemma}\label{lem:two-weil-formulas}
Let $L$ be a second countable unimodular locally compact group, let
$C$ be a compact subgroup, and let $P$ be a closed subgroup such that
\begin{align*}
 L=CP=PC.
\end{align*}
Let $M=C\cap P$.  Normalize Haar measures on $C$ and $M$ to have mass
one.  For each fixed Haar measure $d\mu_{L}$ on $L$, there are uniquely
normalized right and left Haar measures $d\nu_{P}$ and $d\mu_{P}$ on
$P$ such that, for every nonnegative Borel function $F$,
\begin{align*}
 \int_{L}F(x)\,d\mu_{L}(x)=\int_{C}\int_{P}F(ch)\,d\nu_{P}(h)\,dc,
 \quad
 \int_{L}F(x)\,d\mu_{L}(x)=\int_{P}\int_{C}F(hc)\,dc\,d\mu_{P}(h).
\end{align*}
They are related by
\begin{align*}
 d\mu_{P}(h)=\Delta_{P}(h)\,d\nu_{P}(h).
\end{align*}
\end{lemma}

Lemma~\ref{lem:two-weil-formulas} is the rho-function form of Weil's
integral formula for the homogeneous space $L/P$; see
\cite[Proposition~2.56 and Theorem~2.58]{Fol2016}.  Under the identification
$C/(C\cap P)\simeq L/P$, the rho-function is
$\rho(ch)=\Delta_{P}(h)$.  The first formula follows after normalizing
$d\mu_{P}$, and the second follows by inversion because $L$ is
unimodular.  The relation between $d\mu_{P}$ and $d\nu_{P}$ and the
uniqueness of their normalizations are the standard left--right Haar
measure relations.

We also record the standard Borel-coordinate and Weil-disintegration
facts for a normal extension, in the conventions used below.  They
will be used in Proposition~\ref{prop:normal-extension}.

\begin{lemma}\label{lem:borel-section}
Let
\begin{align*}
 1\longrightarrow N\longrightarrow L
 \overset{\pi}{\longrightarrow}Q\longrightarrow1
\end{align*}
be an exact sequence of second countable locally compact groups.
There is a Borel section
\begin{align*}
 s:Q\longrightarrow L,
 \qquad \pi\circ s=\operatorname{id}_{Q},
 \qquad s(e_{Q})=e_{L}.
\end{align*}
For such a section, the maps
\begin{align*}
 \alpha_{x}(n)=s(x)ns(x)^{-1},
 \quad
 \omega(x,y)=s(x)s(y)s(xy)^{-1}
\end{align*}
satisfy $\alpha_{x}\in\operatorname{Aut}(N)$ and
$\omega(x,y)\in N$.  More precisely, the maps
$(x,n)\mapsto\alpha_{x}(n)$ and $(x,y)\mapsto\omega(x,y)$ are
Borel; no topology on $\operatorname{Aut}(N)$ is needed below.
Moreover,
\begin{align*}
 (ns(x))(ms(y))
 =n\alpha_{x}(m)\omega(x,y)s(xy),
\end{align*}
and
\begin{align*}
 N\times Q\longrightarrow L,
 \qquad (n,x)\longmapsto ns(x),
\end{align*}
is a Borel isomorphism.
Fix left Haar measures $dn$ on $N$ and $dx$ on $Q$.  There is a
unique normalization of left Haar measure $dg$ on $L$ such that
\begin{align*}
 \int_{L}F(g)\,dg
 =\int_{Q}\int_{N}F(s(x)n)\,dn\,dx
\end{align*}
for every nonnegative Borel function $F$.  Define the Borel action
modulus $D:Q\to(0,\infty)$ by
\begin{align*}
 \int_{N}u(\alpha_{x}(n))\,dn
 =D(x)^{-1}\int_{N}u(n)\,dn.
\end{align*}
Then
\begin{align*}
 D(xy)=D(x)D(y)\Delta_{N}(\omega(x,y)),
\end{align*}
and the left-coordinate Weil formula and modular formula are
\begin{align*}
 \int_{L}F(g)\,dg=\int_{Q}D(x)^{-1}\int_{N}F(ns(x))\,dn\,dx,
 \quad
 \Delta_{L}(ns(x))=\Delta_{N}(n)\frac{\Delta_{Q}(x)}{D(x)}.
\end{align*}
In particular, $\Delta_{L}|_{N}=\Delta_{N}$.  For every nonnegative
Borel function $H$ on $L$ and every $0<t<\infty$, the function
\begin{align*}
 x\longmapsto\int_{N}H(ns(x))^{t}\,dn
\end{align*}
is Borel.
If $L$, $N$, and $Q$ are unimodular, then $D=1$ and
\begin{align*}
 \int_{L}F(g)\,dg
 =\int_{Q}\int_{N}F(ns(x))\,dn\,dx
\end{align*}
for every nonnegative Borel function $F$, and each $\alpha_{x}$
preserves $dn$.
\end{lemma}

\begin{proof}
The existence of a Borel section and the associated Borel coordinate
isomorphisms is the standard Borel cross-section theorem; see
\cite[Theorem~12.17]{Kec1995}.  The disintegration formula, the action modulus, and
the modular-function formula for a normal subgroup are the
normal-subgroup form of Weil's integral formula; see
\cite[Sections~2.5--2.6]{Fol2016}.

It remains only to verify the cocycle convention used in the displayed
formulas.  The identity
\begin{align*}
 \alpha_{x}\circ\alpha_{y}
 =\operatorname{Ad}_{\omega(x,y)}\circ\alpha_{xy}
\end{align*}
and
\begin{align*}
 \int_{N}u(wnw^{-1})\,dn
 =\Delta_{N}(w)\int_{N}u(n)\,dn
\end{align*}
give that
\begin{align*}
 D(xy)=D(x)D(y)\Delta_{N}(\omega(x,y)).
\end{align*}
Changing from the coordinates $s(x)n$ to $ns(x)$ gives the stated
factor $D(x)^{-1}$.  The standard modular formula then gives that
\begin{align*}
 \Delta_{L}(ns(x))
 =\Delta_{N}(n)\frac{\Delta_{Q}(x)}{D(x)}.
\end{align*}
The fiber-measurability assertion follows from the joint Borel
coordinate map and Tonelli's theorem.  If $L$, $N$, and $Q$ are
unimodular, the last formula gives $D=1$, which proves the final
assertions.
\end{proof}

Suppose first that $1\leq p,q,r\leq\infty$ satisfy the exponent
relation in Theorem~\ref{thm:main}\,(\ref{item:main-forward}). Define the weighted Young constant
\begin{align}
 \mathsf{Y}_{p,q}(L) =\sup_{a,b\neq0}
 \frac{ \left\|a*\left(b\Delta_{L}^{\frac{1}{p'}}\right)\right\|_{L^{r}(L,d\mu_{L})}
 }{  \|a\|_{L^{p}(L,d\mu_{L})}\|b\|_{L^{q}(L,d\mu_{L})} }.
 \label{eq:weighted-forward-constant}
\end{align}
The supremum may be restricted to nonnegative functions. If
$0<p,q,r<1$ satisfy the exponent relation in
Theorem~\ref{thm:main}\,(\ref{item:main-reverse}), define
\begin{align}
 \mathsf{R}_{p,q}(L)=\inf_{a,b\geq0,\,a,b\neq0}
 \frac{ \left\|a*\left(b\Delta_{L}^{\frac{1}{p'}}\right)\right\|_{L^{r}(L,d\mu_{L})}
 }{  \|a\|_{L^{p}(L,d\mu_{L})}\|b\|_{L^{q}(L,d\mu_{L})} }.
 \label{eq:weighted-reverse-constant}
\end{align}
When $L$ is unimodular, these are the usual optimal Young and reverse Young constants.
Throughout the paper, the interior forward range means
\begin{align*}
 1<p,q,r<\infty,
 \qquad
 \frac{1}{p}+\frac{1}{q}=1+\frac{1}{r},
\end{align*}
and the reverse range means
\begin{align*}
 0<p,q,r<1,
 \qquad
 \frac{1}{p}+\frac{1}{q}=1+\frac{1}{r}.
\end{align*}

\begin{theorem}\label{thm:euclidean-young}
Let
\begin{align*}
 C_{p,q,r}=\frac{B_{p}B_{q}}{B_{r}},
 \qquad
 \frac{1}{p}+\frac{1}{q}=1+\frac{1}{r}.
\end{align*}
If $1\leq p,q,r\leq\infty$, then
\begin{align*}
 \|f*g\|_{L^{r}(\mathbb{R}^{n})}
 \leq C_{p,q,r}^{n}
 \|f\|_{L^{p}(\mathbb{R}^{n})}
 \|g\|_{L^{q}(\mathbb{R}^{n})}.
\end{align*}
If $0<p,q,r<1$ and $f,g\geq0$, then
\begin{align*}
 \|f*g\|_{L^{r}(\mathbb{R}^{n})}
 \geq C_{p,q,r}^{n}
 \|f\|_{L^{p}(\mathbb{R}^{n})}
 \|g\|_{L^{q}(\mathbb{R}^{n})}.
\end{align*}
The constants are optimal.  Away from the forward boundary, equality
is attained by suitable Gaussian functions.  One possible pair, up to
common dilation and multiplication by constants, is
\begin{align*}
 F(X)=\exp\left(-|p'|\,|X|^{2}\right),
 \qquad
 D(X)=\exp\left(-|q'|\,|X|^{2}\right).
\end{align*}
The sharp interior forward inequality is
\cite[Theorem~4]{Bec1975}.  The sharp reverse inequality is
\cite[Theorem~8]{BL1976}; see also
\cite[Theorem~1]{Bar1998} for a direct monotone-transport proof of
both inequalities.  The forward boundary cases follow from the
classical Young inequality and the corresponding limiting argument.
\end{theorem}

\subsection{Forward and reverse integral inequalities}

Negative conjugate exponents occur in the dual formulation of the
reverse inequality.  The following lemma records the approximation
that will be used whenever a negative power is present.  In
particular, a negative-exponent test function must never be cut off by
setting it equal to zero.

\begin{lemma}\label{lem:negative-exponent-approximation}
Let $(X,\mu)$ be a $\sigma$-finite measure space, let $0<a<1$, and
let
\begin{align*}
 a'=\frac{a}{a-1}<0.
\end{align*}
For every measurable $h\geq0$ satisfying
$0<\|h\|_{L^{a}(X)}<\infty$,
\begin{align*}
 \|h\|_{L^{a}(X)}
 =\inf\left\{
 \int_{X}h(x)w(x)\,d\mu(x):
 \begin{array}{c}
 0<w<\infty\ \text{almost everywhere},\\
 \left(\int_{X}w^{a'}\,d\mu\right)^{\frac{1}{a'}}=1
 \end{array}
 \right\}.
\end{align*}
There is a measurable function $b$ such that
\begin{align*}
 0<b<\infty\ \text{almost everywhere},
 \qquad
 b^{a'}\in L^{1}(X),
 \qquad
 hb\in L^{1}(X).
\end{align*}
If $w>0$ almost everywhere satisfies
\begin{align*}
 \int_{X}w^{a'}\,d\mu<\infty,
 \qquad
 \int_{X}hw\,d\mu<\infty,
\end{align*}
and $0<\delta<1<M$, let
\begin{align*}
 w_{\delta,M}
 =b\min\left\{M,
 \max\left\{\delta,\frac{w}{b}\right\}\right\}.
\end{align*}
Then $w_{\delta,M}$ is finite and strictly positive,
\begin{align*}
 \lim_{\delta\downarrow0}\lim_{M\uparrow\infty}
 \int_{X}w_{\delta,M}^{a'}\,d\mu
 =\int_{X}w^{a'}\,d\mu.
\end{align*}
Then also
\begin{align*}
 \lim_{\delta\downarrow0}\lim_{M\uparrow\infty}
 \int_{X}h w_{\delta,M}\,d\mu
 =\int_{X}hw\,d\mu.
\end{align*}
After division by $\|w_{\delta,M}\|_{L^{a'}(X)}$, these relative
truncations are admissible in the unweighted negative-exponent duality
formula of Lemma~\ref{lem:negative-exponent-approximation} and converge
in both quantities appearing there.
More generally, if $W:X\to(0,\infty)$ is measurable and
\begin{align*}
 0<\int_{X}h^{a}W\,d\mu<\infty,
\end{align*}
then
\begin{align*}
 \left(\int_{X}h^{a}W\,d\mu\right)^{\frac{1}{a}}=
 \inf\left\{
 \int_{X}hZ\,d\mu:
 \begin{array}{c}
 0<Z<\infty\ \text{almost everywhere},\\
 \displaystyle\int_{X}Z^{a'}W^{1-a'}\,d\mu=1
 \end{array}
 \right\}.
\end{align*}
The tests in the preceding weighted duality formula may be approximated
by normalized relative truncations which remain strictly positive on
all of $X$.
If $(Y,\lambda)$ is $\sigma$-finite and
$h:Y\times X\to[0,\infty]$ is jointly measurable with
$h(y,\cdot)\in L^{a}(X)$ for almost every $y$, the baselines can be
chosen jointly measurably in $(y,x)$.
Finally, let $G$ be a second countable locally compact group, let
$\chi:G\to(0,\infty)$ be measurable, and let $0<p,q,r<1$.  If
\begin{align*}
 \|f*(g\chi)\|_{L^{r}(G)}
 \geq C\|f\|_{L^{p}(G)}\|g\|_{L^{q}(G)}
\end{align*}
holds for every bounded compactly supported $f,g\geq0$, then it holds
for all measurable $f,g\geq0$, with the extended-value convention.
\end{lemma}

\begin{proof}
The reverse H\"older inequality for $0<a<1$ gives
\begin{align*}
 \int_{X}hw\,d\mu\geq \|h\|_{L^{a}(X)}\left(\int_{X}w^{a'}\,d\mu\right)^{\frac{1}{a'}}.
\end{align*}
This proves one direction of the unweighted negative-exponent duality
formula in Lemma~\ref{lem:negative-exponent-approximation}.  Choose
$\rho>0$ almost everywhere with $\rho\in L^{a}(X)$ and let
\begin{align*}
 h_{\varepsilon}=h+\varepsilon\rho,\quad
 w_{\varepsilon}=\left(\int_{X}h_{\varepsilon}^{a}\,d\mu\right)^{-\frac{1}{a'}}h_{\varepsilon}^{a-1}.
\end{align*}
Since $(a-1)a'=a$, one has
\begin{align*}
 \left(\int_{X}w_{\varepsilon}^{a'}\,d\mu\right)^{\frac{1}{a'}}=1.
\end{align*}
Moreover,
\begin{align*}
 0\leq h h_{\varepsilon}^{a-1}\leq h^{a},
 \qquad
 h_{\varepsilon}^{a}\leq h^{a}+\varepsilon^{a}\rho^{a}.
\end{align*}
Dominated convergence therefore gives
\begin{align*}
 \int_{X}h w_{\varepsilon}\,d\mu
 \longrightarrow \|h\|_{L^{a}(X)},
\end{align*}
which proves the unweighted negative-exponent duality formula in
Lemma~\ref{lem:negative-exponent-approximation}.

Using the same strictly positive function $\rho$, let
\begin{align*}
 b=(h+\rho)^{a-1}.
\end{align*}
Then
\begin{align*}
 b^{a'}=(h+\rho)^{a}\in L^{1}(X),
 \qquad
 hb=h(h+\rho)^{a-1}\leq h^{a}.
\end{align*}
This proves the global-baseline assertion of
Lemma~\ref{lem:negative-exponent-approximation}.

For fixed $\delta$, the functions $w_{\delta,M}$ increase as
$M\uparrow\infty$ to
\begin{align*}
 w_{\delta,\infty}
 =b\max\left\{\delta,\frac{w}{b}\right\}.
\end{align*}
Since $a'<0$,
\begin{align*}
 0<w_{\delta,M}^{a'}\leq\delta^{a'}b^{a'},
\end{align*}
so dominated convergence applies.  As $\delta\downarrow0$,
$w_{\delta,\infty}\downarrow w$ and hence
$w_{\delta,\infty}^{a'}\uparrow w^{a'}$.  Monotone convergence proves
the convergence of the negative-power integrals in
Lemma~\ref{lem:negative-exponent-approximation}.  Moreover,
\begin{align*}
 0<w_{\delta,M}\leq w+\delta b\leq w+b.
\end{align*}
Dominated convergence, first in $M$ and then in $\delta$, proves the
convergence of the pairings in
Lemma~\ref{lem:negative-exponent-approximation}.  Normalization follows
from the convergence of the negative-power integrals in that lemma and
homogeneity.

Apply the unweighted negative-exponent duality formula in
Lemma~\ref{lem:negative-exponent-approximation} to the measure
$d\mu_{W}=W\,d\mu$.  If $\varphi$ is the test function and
$Z=\varphi W$, then
\begin{align*}
 \int_{X}h\varphi\,d\mu_{W}=\int_{X}hZ\,d\mu,\quad
 \int_{X}\varphi^{a'}\,d\mu_{W}=\int_{X}Z^{a'}W^{1-a'}\,d\mu.
\end{align*}
This proves the weighted negative-exponent duality formula in
Lemma~\ref{lem:negative-exponent-approximation}.  The preceding
baseline construction on $(X,\mu_{W})$ yields the asserted global
strictly positive truncations.

For the parameterized assertion, use the same $\rho$ and set
\begin{align*}
 b(y,x)=\bigl(h(y,x)+\rho(x)\bigr)^{a-1}.
\end{align*}
This function is jointly measurable, and all normalizing integrals
are measurable in $y$ by Tonelli's theorem.

For the final assertion, choose compact sets $E_{j}\uparrow G$ and let
\begin{align*}
 f_{j}=\min\{f,j\}\mathbf{1}_{E_{j}},
 \qquad
 g_{j}=\min\{g,j\}\mathbf{1}_{E_{j}}.
\end{align*}
Then $f_{j}\uparrow f$, $g_{j}\uparrow g$, and
\begin{align*}
 f_{j}*(g_{j}\chi)\uparrow f*(g\chi)
\end{align*}
pointwise.  Monotone convergence applied to the $p$-th, $q$-th, and
$r$-th powers proves the last assertion.
\end{proof}

For $s<0$ and a strictly positive measurable function $u$, write
\begin{align*}
 \|u\|_{L^{s}(\Omega)}
 =\left(\int_{\Omega}u^{s}\right)^{\frac{1}{s}}.
\end{align*}
The usual limiting conventions are used when one of the quantities vanishes or is infinite.

\begin{lemma}\label{lem:minkowski-directions}
Let $u:\Omega\times Z\to[0,\infty]$ be measurable. If $1\leq s\leq\infty$, then
\begin{align*}
 \left\|\int_{Z}u(\cdot,z)\,dz\right\|_{L^{s}(\Omega)}
 \leq
 \int_{Z}\|u(\cdot,z)\|_{L^{s}(\Omega)}\,dz.
\end{align*}
If $0<s<1$, then
\begin{align*}
 \left\|\int_{Z}u(\cdot,z)\,dz\right\|_{L^{s}(\Omega)}
 \geq
 \int_{Z}\|u(\cdot,z)\|_{L^{s}(\Omega)}\,dz.
\end{align*}
\end{lemma}

\begin{proof}
The first assertion is Minkowski's integral inequality. For $0<s<1$, after normalizing each nonzero slice and using the probability measure proportional to its $L^{s}$ quasi-norm, the assertion follows from the concavity of $t\mapsto t^{s}$. Truncation and monotone convergence remove all finiteness assumptions.
\end{proof}

\begin{lemma}\label{lem:modular-holder}
Let $v$ be nonnegative, let $\delta$ be strictly positive, and set
\begin{align*}
 T=\int v,
 \qquad
 U=\int v\delta^{-1},
 \qquad
 M=\left(\int v\delta^{-\frac{q}{p'}}\right)^{\frac{1}{q}}.
\end{align*}
In the reverse range, when $T=U=0$, the expression
$T^{\frac{1}{r}}U^{\frac{1}{p'}}$ is interpreted as its positive
regularization limit, namely zero.
If $1<p,q,r<\infty$ satisfy the exponent relation in
Theorem~\ref{thm:main}\,(\ref{item:main-forward}), then
\begin{align*}
 M\leq T^{\frac{1}{r}}U^{\frac{1}{p'}}.
\end{align*}
If $0<p,q,r<1$ satisfy the exponent relation in
Theorem~\ref{thm:main}\,(\ref{item:main-reverse}), then
\begin{align*}
 M\geq T^{\frac{1}{r}}U^{\frac{1}{p'}}.
\end{align*}
\end{lemma}

\begin{proof}
In the forward range, $\frac{1}{q}=\frac{1}{r}+\frac{1}{p'},$
and ordinary H\"older applied to
\begin{align*}
 v\delta^{-\frac{q}{p'}}
 =v^{\frac{q}{r}}\left(v\delta^{-1}\right)^{\frac{q}{p'}}
\end{align*}
proves the forward assertion of Lemma~\ref{lem:modular-holder}.

In the reverse range, let $a=-\frac{q}{p'}>0$ and normalize $v$ to a probability density. Jensen's inequality for the convex function $t\mapsto t^{-a}$ gives
\begin{align*}
 \mathbb{E}\left(\delta^{a}\right)
 \geq
 \mathbb{E}\left(\delta^{-1}\right)^{-a}.
\end{align*}
Since
\begin{align*}
 1+a=\frac{q}{r},
 \qquad
 -\frac{a}{q}=\frac{1}{p'},
\end{align*}
this is the reverse assertion of Lemma~\ref{lem:modular-holder}.
Approximation removes the strict positivity and finiteness assumptions.
\end{proof}

\begin{lemma}\label{lem:compact-holder}
Let $S,T,U$ be nonnegative functions on a probability space and suppose
\begin{align*}
 \int S=\int U=1.
\end{align*}
In the interior forward range,
\begin{align*}
 \int S^{\frac{1}{p}}T^{\frac{1}{r}}U^{\frac{1}{p'}}
 \leq
 \left(\int ST\right)^{\frac{1}{r}}.
\end{align*}
In the reverse range,
\begin{align*}
 \int S^{\frac{1}{p}}T^{\frac{1}{r}}U^{\frac{1}{p'}}
 \geq
 \left(\int ST\right)^{\frac{1}{r}}.
\end{align*}
\end{lemma}

\begin{proof}
In the forward range, use
\begin{align*}
 S^{\frac{1}{p}}T^{\frac{1}{r}}U^{\frac{1}{p'}}
 =(ST)^{\frac{1}{r}}S^{\frac{1}{q'}}U^{\frac{1}{p'}},
 \qquad
 \frac{1}{r}+\frac{1}{q'}+\frac{1}{p'}=1,
\end{align*}
and apply H\"older.

In the reverse range, let
\begin{align*}
 X=S^{\frac{1}{p}}T^{\frac{1}{r}}U^{\frac{1}{p'}},
 \qquad
 \alpha=\frac{1-\frac{r}{p}}{1-r},
 \qquad
 \beta=\frac{-\frac{r}{p'}}{1-r}.
\end{align*}
Then $\alpha,\beta\geq0$ and $\alpha+\beta=1$. Ordinary H\"older gives
\begin{align*}
 \int ST=\int X^{r}S^{1-\frac{r}{p}}U^{-\frac{r}{p'}}
 \leq\left(\int X\right)^{r}
 \left(\int S^{\alpha}U^{\beta}\right)^{1-r}
 \leq
 \left(\int X\right)^{r}.
\end{align*}
This proves the reverse assertion of Lemma~\ref{lem:compact-holder},
including vanishing functions by positive approximation.
\end{proof}

\begin{proposition}\label{prop:normal-extension}
Let
\begin{align*}
 1\longrightarrow N\longrightarrow L
 \longrightarrow Q\longrightarrow1
\end{align*}
be an exact sequence of second countable unimodular locally compact
groups.  In the interior forward range,
\begin{align*}
 \mathsf{Y}_{p,q}(L)
 \leq
 \mathsf{Y}_{p,q}(N)\mathsf{Y}_{p,q}(Q).
\end{align*}
In the reverse range,
\begin{align*}
 \mathsf{R}_{p,q}(L)
 \geq
 \mathsf{R}_{p,q}(N)\mathsf{R}_{p,q}(Q).
\end{align*}
Here the constants are unweighted because all three groups are
unimodular.
\end{proposition}

\begin{proof}
Use the Borel section and Haar normalizations of
Lemma~\ref{lem:borel-section}.  For a nonnegative Borel function $f$
on $L$, let
\begin{align*}
 f_{x}(n)=f(ns(x)),
 \qquad x\in Q,\quad n\in N.
\end{align*}
The maps
\begin{align*}
 x\longmapsto\|f_{x}\|_{L^{p}(N)}
\end{align*}
are measurable by Lemma~\ref{lem:borel-section}.  Directly from the
product formula in that lemma, one obtains
\begin{align}
 (f*g)_{z}(n)
 =\int_{Q}\int_{N}
 f_{x}(m)
 g_{x^{-1}z}\left(
 \omega(x^{-1},x)^{-1}
 \alpha_{x^{-1}}(m^{-1}n)
 \omega(x^{-1},z)
 \right)\,dm\,dx.
 \label{eq:normal-extension-convolution}
\end{align}
For fixed $x$ and $z$, all automorphisms and translations of $N$ in
\eqref{eq:normal-extension-convolution} preserve Haar measure.
Therefore the $N$-Young inequality and ordinary Minkowski give
\begin{align*}
 \|(f*g)_{z}\|_{L^{r}(N)}
 &\leq
 \mathsf{Y}_{p,q}(N)
 \int_{Q}
 \|f_{x}\|_{L^{p}(N)}
 \|g_{x^{-1}z}\|_{L^{q}(N)}\,dx
\end{align*}
in the forward range.  Applying the $Q$-Young inequality and using the
unimodular Weil formula in Lemma~\ref{lem:borel-section} proves the
forward assertion of Proposition~\ref{prop:normal-extension}.

In the reverse range, reverse Minkowski for the positive exponent
$0<r<1$ and the reverse Young inequality on $N$ reverse the first
displayed inequality.  The reverse Young inequality on $Q$ then gives
the reverse assertion of Proposition~\ref{prop:normal-extension} for bounded compactly supported
nonnegative inputs.  For general inputs choose
\begin{align*}
 0\leq f_{j}\uparrow f,
 \qquad
 0\leq g_{j}\uparrow g,
\end{align*}
with $f_{j}$ and $g_{j}$ bounded and compactly supported.  Then
$f_{j}*g_{j}\uparrow f*g$, and monotone convergence for the
$p$-th, $q$-th, and $r$-th powers proves the general assertion.
\end{proof}

\subsection{Iwasawa and Cartan decompositions}

For the remainder of this subsection and Sections~\ref{sec:extensions}--\ref{sec:proof-main}, let $G$ be a connected real semisimple Lie group with finite center. Fix a Cartan involution and write
\begin{align*}
 \mathfrak{g}=\mathfrak{k}\oplus\mathfrak{p}.
\end{align*}
Let $K$ be the corresponding maximal compact subgroup. Fix an Iwasawa decomposition
\begin{align*}
 G=KAN,\qquad
 \mathfrak{g}=\mathfrak{k}\oplus\mathfrak{a}\oplus\mathfrak{n},
\end{align*}
and let $H=AN$. The group $H$ is connected, simply connected, and solvable. Moreover,
\begin{align}
 \dim H=\dim\mathfrak{a}+\dim\mathfrak{n}=\dim\mathfrak{p}=\dim(G/K)=d.
 \label{eq:dimension-AN}
\end{align}
The maps $K\times H\to G$ and $H\times K\to G$ given by multiplication are diffeomorphisms, and $K\cap H=\{e\}$.  Lemma~\ref{lem:two-weil-formulas}, applied with $C=K$ and $P=H$, permits Haar measures to be normalized so that
\begin{align}
 dg=dh\,dk,
 \qquad
 \int_{K}dk=1,
 \label{eq:HK-measure}
\end{align}
where $dh$ is left Haar measure on $H$.  The other Weil formula gives
\begin{align}
 dg=dk\,d\nu_{H}(h)
 =dk\,\Delta_{H}(h)^{-1}\,dh.
 \label{eq:KH-measure}
\end{align}
These facts are standard; see \cite{Hel2001,HN2012,Kna2002}.

Choose an $\operatorname{Ad}(K)$-invariant inner product on $\mathfrak{p}$. The polar map
\begin{align*}
 \Phi:K\times\mathfrak{p}\longrightarrow G,
 \qquad
 \Phi(k,X)=k\exp(X),
\end{align*}
is a diffeomorphism. Normalize Lebesgue measure on $\mathfrak{p}$ so that
\begin{align}
 \Phi^{*}(dg)=J(X)\,dk\,dX,
 \qquad
 J(0)=1.
 \label{eq:polar-jacobian}
\end{align}
The function $J$ is smooth, positive, and $\operatorname{Ad}(K)$-invariant. The restricted-root formula implies that there are constants $C,c>0$ such that
\begin{align}
 J(X)\leq C\exp(c|X|),
 \qquad X\in\mathfrak{p}.
 \label{eq:J-exponential-bound}
\end{align}

\section{One-dimensional extensions and the Iwasawa subgroup}
\label{sec:extensions}

\subsection{The extension estimate}

Let $H$ be a second countable locally compact group and let
$\alpha:\mathbb{R}\to\operatorname{Aut}(H)$ be a continuous action. We use the multiplication
\begin{align*}
 (h,t)(k,s)=\left(h\alpha_{t}(k),t+s\right)
\end{align*}
on $H\rtimes_{\alpha}\mathbb{R}$. Let $dh$ be left Haar measure on $H$, and define $m(t)>0$ by
\begin{align*}
 d(\alpha_{t}h)=m(t)\,dh.
\end{align*}
Then $m$ is a continuous homomorphism and
\begin{align}
 d\mu_{H\rtimes\mathbb{R}}(h,t)=m(t)^{-1}\,dh\,dt,
 \qquad
 \Delta_{H\rtimes\mathbb{R}}(h,t)
 =\frac{\Delta_{H}(h)}{m(t)}.
 \label{eq:semidirect-Haar-modular}
\end{align}

\begin{proposition}\label{prop:one-dimensional-extension}
Let $S=H\rtimes_{\alpha}\mathbb{R}$.
If $1<p,q,r<\infty$ satisfy the exponent relation in
Theorem~\ref{thm:main}\,(\ref{item:main-forward}), then
\begin{align*}
 \mathsf{Y}_{p,q}(S)
 \leq
 \mathsf{Y}_{p,q}(H)C_{p,q,r}.
\end{align*}
If $0<p,q,r<1$ satisfy the exponent relation in
Theorem~\ref{thm:main}\,(\ref{item:main-reverse}), then
\begin{align*}
 \mathsf{R}_{p,q}(S)
 \geq
 \mathsf{R}_{p,q}(H)C_{p,q,r}.
\end{align*}
\end{proposition}

The forward assertion is the closed-normal-subgroup extension estimate
of Cowling, Martini, M\"uller, and Parcet
\cite[Proposition~2.2\,(iii)]{CMMP2019}, applied to the exact sequence
\begin{align*}
 1\longrightarrow H\longrightarrow S
 \longrightarrow\mathbb{R}\longrightarrow1.
\end{align*}
Indeed,
\begin{align*}
 \mathsf{Y}_{p,q}(S)
 \leq
 \mathsf{Y}_{p,q}(H)\mathsf{Y}_{p,q}(\mathbb{R})
 =
 \mathsf{Y}_{p,q}(H)C_{p,q,r}.
\end{align*}
In the semidirect-product setting, this extension mechanism also goes
back to \cite[Lemma~2.4]{KR1978}.  We prove only the reverse assertion.

\begin{proof}[Proof of the reverse assertion]
It is enough to begin with bounded, compactly supported, nonnegative functions. Let
\begin{align*}
 c=a*\left(b\Delta_{S}^{\frac{1}{p'}}\right),
 \qquad
 a_{s}(h)=a(h,s),
 \qquad
 b_{u}(h)=b(h,u),
\end{align*}
and define
\begin{align*}
 \widetilde{b}_{s,u}(x)=b_{u}(\alpha_{-s}x).
\end{align*}
The group law, \eqref{eq:semidirect-Haar-modular}, and
\begin{align*}
 \Delta_{H}(\alpha_{t}x)=\Delta_{H}(x)
\end{align*}
give the exact slice formula
\begin{align*}
 c_{t}(h)
 =\int_{\mathbb{R}}
  m(s)^{-1}m(t-s)^{-\frac{1}{p'}}
  \left[
   a_{s}*_{H}
   \left(\widetilde{b}_{s,t-s}\Delta_{H}^{\frac{1}{p'}}\right)
  \right](h)\,ds.
\end{align*}
Changing variables under $\alpha_{-s}$ gives
\begin{align*}
 \|\widetilde{b}_{s,u}\|_{L^{q}(H)}
 =m(s)^{\frac{1}{q}}\|b_{u}\|_{L^{q}(H)}.
\end{align*}
Let
\begin{align*}
 A(s)=m(s)^{-\frac{1}{p}}\|a_{s}\|_{L^{p}(H)},
 \qquad
 D(u)=m(u)^{-\frac{1}{q}}\|b_{u}\|_{L^{q}(H)}.
\end{align*}
The exponent relation and $m(t)=m(s)m(t-s)$ imply
\begin{align*}
 m(s)^{-1+\frac{1}{q}}m(t-s)^{-\frac{1}{p'}}
 =m(t)^{\frac{1}{r}} m(s)^{-\frac{1}{p}}m(t-s)^{-\frac{1}{q}}.
\end{align*}

Lemma~\ref{lem:minkowski-directions} and the definition of
$\mathsf{R}_{p,q}(H)$ give
\begin{align*}
 m(t)^{-\frac{1}{r}}\|c_{t}\|_{L^{r}(H)}
 \geq
 \mathsf{R}_{p,q}(H)(A*_{\mathbb{R}}D)(t).
\end{align*}
Furthermore,
\begin{align*}
 \|A\|_{L^{p}(\mathbb{R})}=\|a\|_{L^{p}(S)},
 \qquad
 \|D\|_{L^{q}(\mathbb{R})}=\|b\|_{L^{q}(S)}.
\end{align*}
Taking the $L^{r}$ quasi-norm in $t$ and applying the reverse part of
Theorem~\ref{thm:euclidean-young} in dimension one proves the reverse
assertion for the bounded compactly supported core.  Bounded compactly
supported truncations increase to arbitrary nonnegative inputs, their
weighted convolutions increase pointwise, and monotone convergence
proves the general assertion.
\end{proof}

\subsection{Iteration along a solvable flag}

\begin{lemma}\label{lem:solvable-flag}
Let $S$ be a connected, simply connected solvable Lie group of dimension $n$. There is a sequence
\begin{align*}
 \{e\}=S_{0}\triangleleft S_{1}\triangleleft\cdots\triangleleft S_{n}=S
\end{align*}
such that every $S_{j}$ is connected, simply connected, and
\begin{align*}
 S_{j}\simeq S_{j-1}\rtimes\mathbb{R}.
\end{align*}
\end{lemma}

\begin{proof}
Let $\mathfrak{s}$ be a nonzero solvable Lie algebra. Since $[\mathfrak{s},\mathfrak{s}]$ is a proper subspace, it is contained in a hyperplane $\mathfrak{h}$. Such a hyperplane is an ideal. Choose a Lie algebra homomorphism
\begin{align*}
 d\chi:\mathfrak{s}\longrightarrow\mathbb{R}
\end{align*}
with kernel $\mathfrak{h}$. Because $S$ is simply connected, $d\chi$ integrates to a surjective Lie group homomorphism
\begin{align*}
 \chi:S\longrightarrow\mathbb{R}.
\end{align*}
Choose $X\in\mathfrak{s}$ with $d\chi(X)=1$. If $H=\ker\chi$, then
\begin{align*}
 H\times\mathbb{R}\longrightarrow S,
 \qquad
 (h,t)\longmapsto h\exp(tX),
\end{align*}
is a semidirect-product isomorphism. Its inverse is
\begin{align*}
 g\longmapsto
 \left(g\exp(-\chi(g)X),\chi(g)\right).
\end{align*}
Thus $H$ is closed, connected, and simply connected. Repeating the argument for $H$ proves the lemma.
\end{proof}

\begin{corollary}
\label{cor:solvable-bounds}
Let $S$ be a connected, simply connected solvable Lie group of dimension $n$. In the interior forward range,
\begin{align*}
 \mathsf{Y}_{p,q}(S)\leq C_{p,q,r}^{n}.
\end{align*}
In the reverse range,
\begin{align*}
 \mathsf{R}_{p,q}(S)\geq C_{p,q,r}^{n}.
\end{align*}
\end{corollary}

The forward assertion is contained in the stronger result of Nielsen
\cite[Corollary~(a)]{Nie1994}, which determines the exact forward
constant for every connected simply connected solvable Lie group; see
also \cite[Corollary~2.7]{CMMP2019} for the corresponding normal-series
formulation.

\begin{proof}[Proof of the reverse assertion]
Apply the reverse part of
Proposition~\ref{prop:one-dimensional-extension} successively along
the flag in Lemma~\ref{lem:solvable-flag}, starting from the trivial
group.  Since every quotient is isomorphic to $\mathbb{R}$, each step
contributes one factor $C_{p,q,r}$.
\end{proof}

Applying Corollary~\ref{cor:solvable-bounds} to $H=AN$ and using \eqref{eq:dimension-AN} gives
\begin{align}
 \mathsf{Y}_{p,q}(AN)\leq C_{p,q,r}^{d}
 \label{eq:AN-forward-bound}
\end{align}
in the interior forward range, and
\begin{align}
 \mathsf{R}_{p,q}(AN)\geq C_{p,q,r}^{d}
 \label{eq:AN-reverse-bound}
\end{align}
in the reverse range.

\section{Transfer from the Iwasawa subgroup to the semisimple group}
\label{sec:transfer}

\begin{proposition}
\label{prop:AN-to-G-transfer}
Let $G$ be a connected real semisimple Lie group with finite center, and let $H=AN$. In the interior forward range,
\begin{align*}
 \mathsf{Y}_{p,q}(G)\leq\mathsf{Y}_{p,q}(H).
\end{align*}
In the reverse range,
\begin{align*}
 \mathsf{R}_{p,q}(G)\geq\mathsf{R}_{p,q}(H).
\end{align*}
\end{proposition}

The forward assertion is the special case $H=AN$ of Satomi's
closed-subgroup comparison theorem
\cite[Theorem~1.2]{Sat2024}.  We prove only the reverse assertion.

\begin{proof}[Proof of the reverse assertion]
It suffices to consider nonnegative $f$ and $g$ satisfying
\begin{align*}
 \|f\|_{L^{p}(G)}=\|g\|_{L^{q}(G)}=1.
\end{align*}
For $k,l\in K$, define
\begin{align*}
 S(k)&=\int_{H}f(hk)^{p}\,dh,
 \notag\\
 T(k,l)&=\int_{H}g(k^{-1}hl)^{q}\,dh,
 \notag\\
 U(k,l)&=\int_{H}g(k^{-1}hl)^{q}\Delta_{H}(h)^{-1}\,dh.
\end{align*}
Equations \eqref{eq:HK-measure} and \eqref{eq:KH-measure}, left invariance, and the unimodularity of $G$ give
\begin{align}
 \int_{K}S(k)\,dk=1,
 \qquad
 \int_{K}T(k,l)\,dl=1,
 \qquad
 \int_{K}U(k,l)\,dk=1.
 \label{eq:S-T-U-marginals}
\end{align}
In the second identity $k$ is fixed, and in the third identity $l$ is fixed.

For fixed $k,l\in K$, let
\begin{align*}
 a_{k}(h)=f(hk),
 \qquad
 b_{k,l}(h)=g(k^{-1}hl)\Delta_{H}(h)^{-\frac{1}{p'}}.
\end{align*}
Then
\begin{align*}
 (f*g)(h'l)
 =\int_{K}
 \left[
  a_{k}*_{H}
  \left(b_{k,l}\Delta_{H}^{\frac{1}{p'}}\right)
 \right](h')\,dk.
\end{align*}
Lemma~\ref{lem:modular-holder}, with
\begin{align*}
 v(h)=g(k^{-1}hl)^{q},
 \qquad
 \delta(h)=\Delta_{H}(h),
\end{align*}
gives
\begin{align}
 \|b_{k,l}\|_{L^{q}(H)}
 &\geq T(k,l)^{\frac{1}{r}}U(k,l)^{\frac{1}{p'}}
 \label{eq:b-reverse-bound}
\end{align}
Reverse Minkowski, the definition of
$\mathsf{R}_{p,q}(H)$, \eqref{eq:b-reverse-bound}, and the reverse
assertion of Lemma~\ref{lem:compact-holder} give
\begin{align*}
 \|(f*g)(\cdot l)\|_{L^{r}(H)}
 &\geq
 \mathsf{R}_{p,q}(H)
 \int_{K}S(k)^{\frac{1}{p}}
 T(k,l)^{\frac{1}{r}}
 U(k,l)^{\frac{1}{p'}}\,dk
 \\
 &\geq
 \mathsf{R}_{p,q}(H)
 \left(\int_{K}S(k)T(k,l)\,dk\right)^{\frac{1}{r}}.
\end{align*}
Raising to the power $r$, integrating over $l$, and using
\eqref{eq:S-T-U-marginals} proves the reverse assertion of
Proposition~\ref{prop:AN-to-G-transfer}.

For bounded compactly supported inputs, all transformed slices have
support in one fixed compact subset of $H$.  The reverse calculation
is justified by regularization before any negative power is formed.
Choose a compact neighborhood $E\subset H$ of the identity and
$\rho\in C_{c}(G)$, $\rho\geq0$, which is strictly positive on
\begin{align*}
 \{k^{-1}hl:k,l\in K,\ h\in E\}.
\end{align*}
For $\varepsilon>0$, let
\begin{align*}
 g_{\varepsilon}=g+\varepsilon\rho.
\end{align*}
The functions $T_{\varepsilon}$ and $U_{\varepsilon}$ associated
with $g_{\varepsilon}$ are finite and strictly positive on
$K\times K$.  Hence the preceding argument applies to the normalized
pair and, by homogeneity, gives
\begin{align}
 \|f*g_{\varepsilon}\|_{L^{r}(G)}
 \geq
 \mathsf{R}_{p,q}(H)
 \|f\|_{L^{p}(G)}
 \|g_{\varepsilon}\|_{L^{q}(G)}.
 \label{eq:regularized-reverse-subgroup-comparison}
\end{align}
The parameter $\varepsilon$ is removed from this complete inequality,
not separately from factors containing the negative exponent
$\frac{1}{p'}$.  Indeed, for $0<\varepsilon\leq1$,
\begin{align*}
 0\leq g_{\varepsilon}\leq g+\rho,
 \qquad
 0\leq f*g_{\varepsilon}\leq f*(g+\rho).
\end{align*}
These dominating functions are bounded and compactly supported, and
\begin{align*}
 g_{\varepsilon}&\longrightarrow g,\\
 f*g_{\varepsilon}
 &=f*g+\varepsilon(f*\rho)
 \longrightarrow f*g
\end{align*}
pointwise.  Dominated convergence, applied to the $q$-th and $r$-th
powers, therefore gives
\begin{align*}
 \|g_{\varepsilon}\|_{L^{q}(G)}\longrightarrow\|g\|_{L^{q}(G)},\quad
 \|f*g_{\varepsilon}\|_{L^{r}(G)}\longrightarrow\|f*g\|_{L^{r}(G)}.
\end{align*}
Letting $\varepsilon\downarrow0$ in
\eqref{eq:regularized-reverse-subgroup-comparison} proves the reverse
comparison for bounded compactly supported nonnegative inputs.

For arbitrary nonnegative inputs, choose bounded compactly supported
$f_{j}\uparrow f$ and $g_{j}\uparrow g$.  Then
$f_{j}*g_{j}\uparrow f*g$ pointwise, so monotone convergence applied
to the $p$-th, $q$-th, and $r$-th powers passes the reverse inequality
to the limit.
\end{proof}

Combining Proposition~\ref{prop:AN-to-G-transfer} with \eqref{eq:AN-forward-bound} and \eqref{eq:AN-reverse-bound} yields
\begin{align}
 \mathsf{Y}_{p,q}(G)\leq C_{p,q,r}^{d}
 \label{eq:G-forward-upper}
\end{align}
in the interior forward range, and
\begin{align}
 \mathsf{R}_{p,q}(G)\geq C_{p,q,r}^{d}
 \label{eq:G-reverse-lower}
\end{align}
in the reverse range.

\section{Contraction to the Cartan motion group}
\label{sec:contraction}

This section proves that the constants in \eqref{eq:G-forward-upper} and \eqref{eq:G-reverse-lower} cannot be improved.

We first isolate the local comparison.  Unlike a global polar
decomposition, this argument only uses a tubular neighborhood of the
compact subgroup and therefore also applies to semisimple groups with
infinite center whenever a maximal compact subgroup is fixed.

\begin{lemma}\label{lem:tubular-contraction}
Let $L$ be a unimodular Lie group, let $C$ be a compact subgroup, and
normalize $dc$ by $\int_{C}dc=1$.  Choose an
$\operatorname{Ad}(C)$-invariant complement
\begin{align*}
 \mathfrak{l}=\mathfrak{c}\oplus\mathfrak{v},
 \qquad d=\dim\mathfrak{v}.
\end{align*}
Equip $\mathfrak{v}$ with an $\operatorname{Ad}(C)$-invariant inner
product and let $dX$ denote its Lebesgue measure.
Let $L_{0}=C\ltimes\mathfrak{v}$ be the motion group.  Then
\begin{align*}
 \mathsf{Y}_{p,q}(L)&\geq\mathsf{Y}_{p,q}(L_{0})
\end{align*}
in the interior forward range, and
\begin{align*}
 \mathsf{R}_{p,q}(L)&\leq\mathsf{R}_{p,q}(L_{0})
\end{align*}
in the reverse range.
\end{lemma}

\begin{proof}
The slice theorem gives an open neighborhood $U$ of zero in
$\mathfrak{v}$ for which
\begin{align*}
 \Theta:C\times U\longrightarrow L,
 \qquad \Theta(c,X)=c\exp(X),
\end{align*}
is a diffeomorphism onto a neighborhood of $C$.  Rescale $dX$ and
Haar measure $dg$ so that
\begin{align*}
 \Theta^{*}(dg)=J(X)\,dc\,dX,
 \qquad J(0)=1,
\end{align*}
where $J$ is smooth and positive.  Let
\begin{align*}
 \Theta_{\varepsilon}(c,X)=c\exp(\varepsilon X).
\end{align*}
On each fixed compact subset of $C\times\mathfrak{v}$ this is defined
and injective for all sufficiently small $\varepsilon$, and
\begin{align}
 \Theta_{\varepsilon}^{*}(dg)
 =\varepsilon^{d}J(\varepsilon X)\,dc\,dX.
 \label{eq:tubular-scaled-haar}
\end{align}
The Baker--Campbell--Hausdorff formula gives, in $C^{\infty}$ on
compact subsets,
\begin{align*}
 (c,X)*_{\varepsilon}(c',Y)
 \longrightarrow
 \left(cc',\operatorname{Ad}(c'^{-1})X+Y\right),
\end{align*}
and the analogous convergence for inversion.  The limiting law is
isomorphic to the standard semidirect-product law on
$C\ltimes\mathfrak{v}$.

After the two test functions below have been fixed, let $K_{1}$ and
$K_{2}$ be compact subsets of $\mathfrak{v}$ containing the
$\mathfrak{v}$-projections of their supports.  Uniform convergence of multiplication and
inversion on compact sets gives a compact
$K_{3}\subset\mathfrak{v}$ and $\varepsilon_{0}>0$ such that every
$*_{\varepsilon}$-product relevant to their convolution belongs to
$C\times K_{3}$ whenever $0<\varepsilon\leq\varepsilon_{0}$.  After
decreasing $\varepsilon_{0}$, assume also that
$\varepsilon K_{3}\subset U$.  Hence the entire convolution support
remains inside the tubular chart.

Take $F_{1},F_{2}\in C_{c}(L_{0})$, nonnegative in the reverse range, and define functions supported in the tubular neighborhood by
\begin{align*}
 f_{1,\varepsilon}(\Theta_{\varepsilon}(c,X))=\varepsilon^{-\frac{d}{p}}F_{1}(c,X)\quad\mbox{and}\quad
 f_{2,\varepsilon}(\Theta_{\varepsilon}(c,X))=\varepsilon^{-\frac{d}{q}}F_{2}(c,X).
\end{align*}
Equations \eqref{eq:tubular-scaled-haar} and dominated convergence give that
\begin{align*}
 \|f_{1,\varepsilon}\|_{L^{p}(L)}\longrightarrow\|F_{1}\|_{L^{p}(L_{0})}\quad\mbox{and}\quad
 \|f_{2,\varepsilon}\|_{L^{q}(L)}\longrightarrow\|F_{2}\|_{L^{q}(L_{0})}.
\end{align*}
Furthermore,
\begin{align*}
 H_{\varepsilon}(c,Z)
 =\varepsilon^{\frac{d}{r}}
 (f_{1,\varepsilon}*f_{2,\varepsilon})
 (\Theta_{\varepsilon}(c,Z))
\end{align*}
converges uniformly on compact subsets to $F_{1}*_{L_{0}}F_{2}$.  The powers cancel because $\frac{d}{r}-\frac{d}{p}-\frac{d}{q}+d=0.$
The support observation and \eqref{eq:tubular-scaled-haar} give, for
$0<r<\infty$,
\begin{align*}
 \|f_{1,\varepsilon}*f_{2,\varepsilon}\|_{L^{r}(L)}^{r}
 =\int_{C}\int_{K_{3}}
 |H_{\varepsilon}(c,Z)|^{r}J(\varepsilon Z)\,dZ\,dc.
\end{align*}
Uniform convergence on $C\times K_{3}$ and dominated convergence give
\begin{align*}
 \|f_{1,\varepsilon}*f_{2,\varepsilon}\|_{L^{r}(L)}
 \longrightarrow
 \|F_{1}*_{L_{0}}F_{2}\|_{L^{r}(L_{0})}.
\end{align*}
For $r=\infty$ this follows directly from uniform convergence.
Taking the supremum of the limiting quotient proves the forward
assertion of Lemma~\ref{lem:tubular-contraction}; taking the infimum
over nonzero nonnegative pairs proves the reverse assertion of that
lemma.  In the reverse range, bounded
compactly supported truncations increase to arbitrary nonnegative
inputs, their convolutions increase pointwise, and monotone
convergence shows that compactly supported tests give the same
infimum.
\end{proof}

\begin{lemma}\label{lem:motion-group-constants}
Let $C$ be compact and act orthogonally on a $d$-dimensional Euclidean
space $V$.  Then
\begin{align*}
 \mathsf{Y}_{p,q}(C\ltimes V)=C_{p,q,r}^{d}
\end{align*}
in the interior forward range, and
\begin{align*}
 \mathsf{R}_{p,q}(C\ltimes V)=C_{p,q,r}^{d}
\end{align*}
in the reverse range.
\end{lemma}

\begin{proof}
Apply Proposition~\ref{prop:normal-extension} to
\begin{align*}
 1\longrightarrow V\longrightarrow C\ltimes V
 \longrightarrow C\longrightarrow1.
\end{align*}
The sharp constants on $C$ are one, while Theorem
\ref{thm:euclidean-young} gives $C_{p,q,r}^{d}$ on $V$.  This proves the
forward upper bound and reverse lower bound.  For the opposite
inequalities, take radial Euclidean Gaussian extremizers $F$ and $D$
and lift them by
\begin{align*}
 \widetilde{F}(c,X)=F(X),
 \qquad
 \widetilde{D}(c,X)=D(X).
\end{align*}
Orthogonal invariance and $\int_{C}dc=1$ give
\begin{align*}
 \widetilde{F}*_{C\ltimes V}\widetilde{D}
 =\widetilde{F*_{V}D},
\end{align*}
so the quotient is exactly the Euclidean sharp constant.
\end{proof}

For $0<\varepsilon\leq1$, define
\begin{align*}
 \Phi_{\varepsilon}:K\times\mathfrak{p}\longrightarrow G,
 \qquad
 \Phi_{\varepsilon}(k,X)=k\exp(\varepsilon X).
\end{align*}
Pull multiplication and inversion on $G$ back through $\Phi_{\varepsilon}$ and denote the resulting group by
\begin{align*}
 G_{\varepsilon}=(K\times\mathfrak{p},*_{\varepsilon}).
\end{align*}
Let
\begin{align*}
 dm_{\varepsilon}(k,X)=J(\varepsilon X)\,dk\,dX.
\end{align*}
We use $dm_{\varepsilon}$ as the Haar measure in convolution on $G_{\varepsilon}$.
Then
\begin{align}
 \Phi_{\varepsilon}^{*}(dg)
 =\varepsilon^{d}dm_{\varepsilon}.
 \label{eq:scaled-Haar-pullback}
\end{align}
Equation~\eqref{eq:scaled-Haar-pullback} follows directly from
\eqref{eq:polar-jacobian} and the change of variables
$X\mapsto\varepsilon X$.

\begin{lemma}\label{lem:cartan-contraction}
As $\varepsilon\downarrow0$, multiplication and inversion for $*_{\varepsilon}$ converge smoothly on compact subsets to
\begin{align*}
 (k,X)*_{0}(l,Y)
 =\left(kl,\operatorname{Ad}(l^{-1})X+Y\right).
\end{align*}
The group with the multiplication just displayed is isomorphic to the
standard Cartan motion group $K\ltimes\mathfrak{p}$, and its Haar measure is
\begin{align*}
 dm_{0}(k,X)=dk\,dX.
\end{align*}
\end{lemma}

This is the classical Cartan contraction of a semisimple Lie group;
see \cite[Section~2, especially Proposition~2.6 and
Definition~2.7]{DR1985}.  Dooley and Rice use the left-coordinate
model of the Cartan motion group.  Under the coordinate change
\begin{align*}
 (k,X)\longmapsto
 \left(k,\operatorname{Ad}(k)X\right),
\end{align*}
their limiting multiplication becomes the right-coordinate
multiplication displayed in Lemma~\ref{lem:cartan-contraction}.
Since $\operatorname{Ad}(K)$ preserves Lebesgue measure on
$\mathfrak{p}$, the product measure $dk\,dX$ is Haar measure for the
limiting group.

For a function $F$ on $\mathfrak{p}$, write
\begin{align*}
 \widetilde{F}(k,X)=F(X).
\end{align*}

\begin{lemma}\label{lem:motion-euclidean}
If $F,D$ are $\operatorname{Ad}(K)$-invariant nonnegative functions on $\mathfrak{p}$, then
\begin{align*}
 (\widetilde{F}*_{0}\widetilde{D})(k,X)
 =(F*_{\mathfrak{p}}D)(X).
\end{align*}
\end{lemma}

\begin{proof}
The multiplication in Lemma~\ref{lem:cartan-contraction} gives
\begin{align*}
 (l,Y)^{-1_{0}}
 =\left(l^{-1},-\operatorname{Ad}(l)Y\right)
\end{align*}
and hence
\begin{align*}
 (\widetilde{F}*_{0}\widetilde{D})(k,X)
 =\int_{K}\int_{\mathfrak{p}}
 F(Y)D\left(X-\operatorname{Ad}(k^{-1}l)Y\right)\,dY\,dl.
\end{align*}
For each $l$, make the orthogonal change of variables
\begin{align*}
 Z=\operatorname{Ad}(k^{-1}l)Y.
\end{align*}
The $\operatorname{Ad}(K)$-invariance of $F$ and $\int_{K}dl=1$ give
the convolution identity in Lemma~\ref{lem:motion-euclidean}.
\end{proof}

Let
\begin{align*}
 F(X)=\exp\left(-|p'|\,|X|^{2}\right),
 \qquad
 D(X)=\exp\left(-|q'|\,|X|^{2}\right).
\end{align*}
Assume either that $1<p,q,r<\infty$ or that $0<p,q,r<1$. Define $f_{\varepsilon}$ and $g_{\varepsilon}$ on $G$ by
\begin{align*}
 f_{\varepsilon}(k\exp X)=F\left(\frac{X}{\varepsilon}\right)\quad\mbox{and}\quad
 g_{\varepsilon}(k\exp X)=D\left(\frac{X}{\varepsilon}\right).
\end{align*}
These functions concentrate along the compact subgroup $K$.

By \eqref{eq:scaled-Haar-pullback}, convolution and norms satisfy the exact identities
\begin{align}
 \varepsilon^{-d}(f_{\varepsilon}*g_{\varepsilon})\circ\Phi_{\varepsilon}
 &=\widetilde{F}*_{\varepsilon}\widetilde{D},
 \label{eq:exact-scaled-convolution}\\
 \|f_{\varepsilon}\|_{L^{p}(G)}
 &=\varepsilon^{\frac{d}{p}}
 \|\widetilde{F}\|_{L^{p}(G_{\varepsilon},m_{\varepsilon})},
 \notag\\
 \|g_{\varepsilon}\|_{L^{q}(G)}
 &=\varepsilon^{\frac{d}{q}}
 \|\widetilde{D}\|_{L^{q}(G_{\varepsilon},m_{\varepsilon})},
 \notag\\
 \|f_{\varepsilon}*g_{\varepsilon}\|_{L^{r}(G)}
 &=\varepsilon^{d+\frac{d}{r}}
 \|\widetilde{F}*_{\varepsilon}\widetilde{D}
 \|_{L^{r}(G_{\varepsilon},m_{\varepsilon})}.
 \label{eq:exact-scaled-convolution-norm}
\end{align}
The powers of $\varepsilon$ cancel in the quotient because $\frac{d}{p}+\frac{d}{q}=d+\frac{d}{r}.$

We next justify passage to the limit. Let
\begin{align*}
 \ell(k\exp X)=|X|.
\end{align*}
This is the distance from the base point in $G/K$, and therefore
\begin{align*}
 \ell(x)\leq\ell(y)+\ell(y^{-1}x).
\end{align*}
If $a,b>0$, then
\begin{align}
 a\ell(y)^{2}+b\ell(y^{-1}x)^{2}
 \geq
 \frac{a}{2}\ell(y)^{2}
 +\frac{\min(a,b)}{4}\ell(x)^{2}.
 \label{eq:length-Gaussian-bound}
\end{align}
Equations \eqref{eq:J-exponential-bound} and \eqref{eq:length-Gaussian-bound} show that, for some $C,c_{0}>0$ independent of sufficiently small $\varepsilon$,
\begin{align*}
 \varepsilon^{-d}(f_{\varepsilon}*g_{\varepsilon})
 \left(k\exp(\varepsilon X)\right)
 \leq C\exp(-c_{0}|X|^{2}).
\end{align*}
Indeed, the remaining integral is bounded by
\begin{align*}
 \int_{\mathfrak{p}}
 \exp\left(-\frac{|p'|}{2}|Y|^{2}\right)
 J(\varepsilon Y)\,dY,
\end{align*}
uniformly for small $\varepsilon$. Furthermore,
\begin{align*}
 J(\varepsilon X)\leq C\exp(c\varepsilon|X|).
\end{align*}
Consequently, the $r$-th powers in \eqref{eq:exact-scaled-convolution-norm} have an integrable majorant for every fixed $r>0$. Smooth convergence of $*_{\varepsilon}$ to $*_{0}$ on compact subsets, followed by dominated convergence, gives
\begin{align}
 \|\widetilde{F}*_{\varepsilon}\widetilde{D}
 \|_{L^{r}(G_{\varepsilon},m_{\varepsilon})}
 \longrightarrow
 \|F*_{\mathfrak{p}}D\|_{L^{r}(\mathfrak{p})}.
 \label{eq:convolution-Lr-limit}
\end{align}
The same, simpler argument gives convergence of the $L^{p}$ and $L^{q}$ norms.

Using Theorem~\ref{thm:euclidean-young} and \eqref{eq:exact-scaled-convolution}--\eqref{eq:convolution-Lr-limit}, we obtain
\begin{align}
 \lim_{\varepsilon\downarrow0}
 \frac{
  \|f_{\varepsilon}*g_{\varepsilon}\|_{L^{r}(G)}
 }{
  \|f_{\varepsilon}\|_{L^{p}(G)}
  \|g_{\varepsilon}\|_{L^{q}(G)}
 }
 =C_{p,q,r}^{d}.
 \label{eq:sharpness-limit}
\end{align}

\begin{proposition}\label{prop:sharpness}
If $1<p,q,r<\infty$ satisfy the exponent relation in
Theorem~\ref{thm:main}\,(\ref{item:main-forward}), then
\begin{align*}
 \mathsf{Y}_{p,q}(G)\geq C_{p,q,r}^{d}.
\end{align*}
If $0<p,q,r<1$ satisfy the exponent relation in
Theorem~\ref{thm:main}\,(\ref{item:main-reverse}), then
\begin{align*}
 \mathsf{R}_{p,q}(G)\leq C_{p,q,r}^{d}.
\end{align*}
\end{proposition}

\begin{proof}
It follows immediately from
Lemmas~\ref{lem:tubular-contraction} and
\ref{lem:motion-group-constants}.  Equivalently, it is the explicit
limit \eqref{eq:sharpness-limit}; the Gaussian pair is extremizing for
the appropriate Euclidean inequality by
Theorem~\ref{thm:euclidean-young}.
\end{proof}

\section{The finite-center case and endpoint estimates}
\label{sec:proof-main}

\begin{proof}[Proof of the finite-center case of Theorem~\ref{thm:semisimple-main}]
Suppose first that $1<p,q,r<\infty$. The upper estimate \eqref{eq:G-forward-upper} and Proposition~\ref{prop:sharpness} give
\begin{align*}
 \mathsf{Y}_{p,q}(G)=C_{p,q,r}^{d}.
\end{align*}

If $0<p,q,r<1$, the lower estimate \eqref{eq:G-reverse-lower} and Proposition~\ref{prop:sharpness} give
\begin{align*}
 \mathsf{R}_{p,q}(G)=C_{p,q,r}^{d}.
\end{align*}

It remains to treat the boundary of the forward Young region. On that boundary,
\begin{align*}
 C_{p,q,r}=1.
\end{align*}
The ordinary Young inequality gives an upper bound equal to one on the unimodular group $G$.

Choose a nonnegative normalized two-sided $C_{c}$ approximate
identity $(u_{j})$ whose supports shrink to the identity and with
\begin{align*}
 \|u_{j}\|_{L^{1}(G)}=1.
\end{align*}
If $p=1$, then $r=q$.
For $g\in C_{c}(G)$,
\begin{align*}
 u_{j}*g\longrightarrow g
\end{align*}
in $L^{q}$ when $q<\infty$ and uniformly when $q=\infty$, the latter
by uniform continuity of compactly supported continuous functions
under translations.  Hence the optimal constant is at least one.
The case $q=1$ uses the right-convolution half of the same two-sided
approximate identity: $f*u_{j}\to f$ in $L^{p}(G)$ for
$p<\infty$, and uniformly for $f\in C_{c}(G)$ when $p=\infty$.

If $r=\infty$ and $1<p,q<\infty$, then $q=p'$. Choose a nonzero nonnegative $f\in C_{c}(G)$ and set
\begin{align*}
 g(x)=f(x^{-1})^{p-1}.
\end{align*}
Since $G$ is unimodular,
\begin{align*}
 (f*g)(e)
 =\int_{G}f(y)^{p}\,dy
 =\|f\|_{L^{p}(G)}\|g\|_{L^{q}(G)}.
\end{align*}
Thus the $L^{p}*L^{q}\to L^{\infty}$ constant is exactly one. The remaining corner triples are
\begin{align*}
 (p,q,r)=(1,1,1),\quad
 (1,\infty,\infty),\quad
 (\infty,1,\infty).
\end{align*}
They follow directly from Tonelli's theorem or by taking a constant $L^{\infty}$ function and a nonnegative $L^{1}$ function. This completes the proof.
\end{proof}

\begin{remark}
The argument of this section alone uses the finite-center hypothesis
to ensure that the Iwasawa subgroup has noncompact dimension
$\dim(G/K)$ and that the global Cartan decomposition has a compact
factor.  Infinite central covers, including
$\widetilde{\operatorname{SL}}_{2}(\mathbb{R})$, require the additional
arguments in Section~\ref{sec:global-reduction}.
\end{remark}

\section{Arbitrary centers and global forms}
\label{sec:global-reduction}

This section removes the finite-center restriction.  The first step
is a weighted normal-extension theorem in which the action modulus
and the Mackey cocycle cancel exactly.  We then prove the helical
rank-one base case by a fiberized form of Barthe's transport argument,
use a contact parabolic for the remaining simply connected simple
groups of Hermitian type, and finally pass to arbitrary global forms
through a normal series adapted to the central lattice.

\subsection{Weighted normal extensions}

\begin{theorem}\label{thm:weighted-normal-extension}
Let
\begin{align*}
 1\longrightarrow N\longrightarrow L
 \overset{\pi}{\longrightarrow}Q\longrightarrow1
\end{align*}
be an exact sequence of second countable locally compact groups.  In
the interior forward range,
\begin{align*}
 \mathsf{Y}_{p,q}(L)
 \leq
 \mathsf{Y}_{p,q}(N)\mathsf{Y}_{p,q}(Q).
\end{align*}
In the reverse range,
\begin{align*}
 \mathsf{R}_{p,q}(L)
 \geq
 \mathsf{R}_{p,q}(N)\mathsf{R}_{p,q}(Q).
\end{align*}
All constants in this statement are the weighted constants from
\eqref{eq:weighted-forward-constant} and
\eqref{eq:weighted-reverse-constant}.
\end{theorem}

\begin{proof}
Choose a Borel section
\begin{align*}
 s:Q\longrightarrow L,
 \qquad
 s(e_{Q})=e_{L},
\end{align*}
and let
\begin{align*}
 \alpha_{x}(n)=s(x)ns(x)^{-1},\quad \omega(x,y)=s(x)s(y)s(xy)^{-1}.
\end{align*}
Then
\begin{align}
 \alpha_{x}\circ\alpha_{y}
 =\operatorname{Ad}_{\omega(x,y)}\circ\alpha_{xy}.
 \label{eq:weighted-twisted-action}
\end{align}
Let $D(x)>0$ be determined by
\begin{align}
 \int_{N}u(\alpha_{x}(n))\,dn
 =D(x)^{-1}\int_{N}u(n)\,dn.
 \label{eq:weighted-action-modulus}
\end{align}
Since the modulus of $\operatorname{Ad}_{w}$ is
$\Delta_{N}(w)^{-1}$, equation
\eqref{eq:weighted-twisted-action} gives
\begin{align}
 D(xy)
 =D(x)D(y)\Delta_{N}(\omega(x,y)).
 \label{eq:weighted-D-cocycle}
\end{align}
Since $N$ is normal, one has
\begin{align*}
 \Delta_{L}|_{N}=\Delta_{N}.
\end{align*}
After fixing the left Haar measures on $N$ and $L$, the left Haar
measure on $Q$ may be normalized so that the right-coordinate Weil
formula is
\begin{align}
 \int_{L}F(g)\,dg
 =
 \int_{Q}\int_{N}F(s(x)n)\,dn\,dx
 \label{eq:weighted-extension-right-Weil}
\end{align}
for every nonnegative Borel function $F$.  The coordinate relation
\begin{align*}
 s(x)n=\alpha_{x}(n)s(x)
\end{align*}
and \eqref{eq:weighted-action-modulus} give
\begin{align*}
 \int_{N}F(s(x)n)\,dn
 =
 D(x)^{-1}\int_{N}F(ns(x))\,dn.
\end{align*}
Consequently,
\begin{align*}
 \int_{L}F(g)\,dg
 =\int_{Q}D(x)^{-1}\int_{N}F(ns(x))\,dn\,dx.
\end{align*}
Comparing the two sides of
\eqref{eq:weighted-extension-right-Weil} after right translation and
using \eqref{eq:weighted-action-modulus} yields
\begin{align*}
 \Delta_{L}(ns(x)) =\Delta_{N}(n)\frac{\Delta_{Q}(x)}{D(x)}.
\end{align*}
All Borel and fiber-measurability assertions for $\alpha$, $\omega$,
$D$, and the coordinate slices follow from
Lemma~\ref{lem:borel-section} and Tonelli's theorem.

For functions $f$ and $g$ on $L$, let
\begin{align*}
 f_{x}(n)=f(ns(x)),
 \qquad
 g_{x}(n)=g(ns(x)),
\end{align*}
and let
\begin{align*}
 c=f*\left(g\Delta_{L}^{\frac{1}{p'}}\right).
\end{align*}
Fix $z\in Q$, let $y=x^{-1}z$, and define
\begin{align*}
 a=\omega(x^{-1},x)^{-1},
 \qquad
 b=\omega(x^{-1},z).
\end{align*}
A direct multiplication gives
\begin{align*}
 (ms(x))^{-1}ns(z)=a\alpha_{x^{-1}}(m^{-1}n)b\,s(y).
\end{align*}
Consequently,
\begin{align*}
 c_{z}(n)=\int_{Q}D(x)^{-1}\Delta_{Q}(y)^{\frac{1}{p'}}D(y)^{-\frac{1}{p'}}I_{x,z}(n)\,dx,
\end{align*}
where
\begin{align*}
 I_{x,z}(n)=\int_{N}f_{x}(m)g_{y}\left(a\alpha_{x^{-1}}(m^{-1}n)b\right)\times
 \Delta_{N}\left(a\alpha_{x^{-1}}(m^{-1}n)b\right)^{\frac{1}{p'}}dm.
\end{align*}
Define
\begin{align*}
 h_{x,z}(v)
 =
 \left(\Delta_{N}(a)\Delta_{N}(b)\right)^{\frac{1}{p'}}
 g_{y}\left(a\alpha_{x^{-1}}(v)b\right).
\end{align*}
Automorphisms preserve the modular function, and hence
\begin{align*}
 I_{x,z}
 =f_{x}*_{N}
 \left(h_{x,z}\Delta_{N}^{\frac{1}{p'}}\right).
\end{align*}
We now compute the norm of $h_{x,z}$.  Left translation by $a$ does
not change Haar measure, right translation by $b$ contributes
$\Delta_{N}(b)^{-1}$, and
\eqref{eq:weighted-action-modulus} applied to $\alpha_{x^{-1}}$
gives
\begin{align}
 \int_{N}\left|g_{y}\left(a\alpha_{x^{-1}}(v)b\right)\right|^{q}\,dv=D(x^{-1})^{-1}\Delta_{N}(b)^{-1} \|g_{y}\|_{L^{q}(N)}^{q}.
 \label{eq:weighted-h-change-variables}
\end{align}
Applying \eqref{eq:weighted-D-cocycle} to $(x^{-1},x)$ and recalling
that $a=\omega(x^{-1},x)^{-1}$ give
\begin{align}
 D(x^{-1})D(x)=\Delta_{N}(a).
 \label{eq:weighted-D-inverse}
\end{align}
Since $\frac{1}{p'}-\frac{1}{q}=-\frac{1}{r},$ equations \eqref{eq:weighted-h-change-variables} and
\eqref{eq:weighted-D-inverse} imply
\begin{align}
 \|h_{x,z}\|_{L^{q}(N)}
 =D(x)^{\frac{1}{q}}
 \left(\Delta_{N}(a)\Delta_{N}(b)\right)^{-\frac{1}{r}}
 \|g_{y}\|_{L^{q}(N)}.
 \label{eq:weighted-h-norm}
\end{align}
The cocycle identity with the triple $(x^{-1},x,y)$ yields
\begin{align}
 \Delta_{N}(a)\Delta_{N}(b)
 =\Delta_{N}(\omega(x,y))^{-1}.
 \label{eq:weighted-cocycle-cancellation}
\end{align}

Let
\begin{align*}
 A(x)=D(x)^{-\frac{1}{p}}\|f_{x}\|_{L^{p}(N)},\quad B(x)=D(x)^{-\frac{1}{q}}\|g_{x}\|_{L^{q}(N)}.
\end{align*}
Equations \eqref{eq:weighted-D-cocycle},
\eqref{eq:weighted-h-norm}, and
\eqref{eq:weighted-cocycle-cancellation} give the exact cancellation
\begin{align*}
 D(x)^{-1}D(y)^{-\frac{1}{p'}}D(x)^{\frac{1}{q}}\left(\Delta_{N}(a)\Delta_{N}(b)\right)^{-\frac{1}{r}}
 =D(z)^{\frac{1}{r}}D(x)^{-\frac{1}{p}}D(y)^{-\frac{1}{q}}.
\end{align*}
The weighted Young inequality on $N$ and Minkowski's inequality
therefore give
\begin{align}
 D(z)^{-\frac{1}{r}}
 \|c_{z}\|_{L^{r}(N)}
 \leq
 \mathsf{Y}_{p,q}(N)
 \left[A*\left(B\Delta_{Q}^{\frac{1}{p'}}\right)\right](z)
 \label{eq:weighted-fiber-final}
\end{align}
in the forward range.  In the reverse range, reverse Minkowski and
the weighted reverse Young inequality on $N$ reverse
\eqref{eq:weighted-fiber-final}.  Finally,
$$\|A\|_{L^{p}(Q)}=\|f\|_{L^{p}(L)},\quad\|B\|_{L^{q}(Q)}=\|g\|_{L^{q}(L)},$$
and
$$ \|c\|_{L^{r}(L)}^{r}=\int_{Q}D(z)^{-1}\|c_{z}\|_{L^{r}(N)}^{r}\,dz.$$
Hence taking the $L^{r}(Q)$ norm in
\eqref{eq:weighted-fiber-final} and applying the corresponding
weighted inequality on $Q$ proves both assertions.

The calculation is first carried out for nonnegative compactly
supported Borel simple functions.  For arbitrary nonnegative inputs,
choose bounded compactly supported Borel functions satisfying
\begin{align*}
 0\leq f_{j}\uparrow f,
 \qquad
 0\leq g_{j}\uparrow g.
\end{align*}
Since $\Delta_{L}^{\frac{1}{p'}}>0$,
\begin{align*}
 f_{j}*\left(g_{j}\Delta_{L}^{\frac{1}{p'}}\right)
 \uparrow
 f*\left(g\Delta_{L}^{\frac{1}{p'}}\right)
\end{align*}
pointwise.  Monotone convergence applies to the two input powers and
the output power, proving the reverse assertion for all admissible
nonnegative inputs.  The same approximation and
\begin{align*}
 \left|f*\left(g\Delta_{L}^{\frac{1}{p'}}\right)\right|
 \leq
 |f|*\left(|g|\Delta_{L}^{\frac{1}{p'}}\right)
\end{align*}
prove the forward assertion for arbitrary complex inputs.
\end{proof}

\subsection{Transfer through a compact factor}

\begin{proposition}\label{prop:compact-factor-transfer}
Let $L$ be a second countable unimodular locally compact group, let
$C$ be compact, and let $P$ be closed.  Assume
\begin{align*}
 L=CP=PC,
 \qquad C\cap P\ \text{is compact}.
\end{align*}
Normalize the Haar measures as in
Lemma~\ref{lem:two-weil-formulas}.  Then
\begin{align*}
 \mathsf{Y}_{p,q}(L)&\leq\mathsf{Y}_{p,q}(P)
\end{align*}
in the interior forward range, and
\begin{align*}
 \mathsf{R}_{p,q}(L)&\geq\mathsf{R}_{p,q}(P)
\end{align*}
in the reverse range.  The constants on $P$ are the weighted constants
defined in \eqref{eq:weighted-forward-constant} and
\eqref{eq:weighted-reverse-constant}.
\end{proposition}

\begin{proof}
We give the calculation because it is also the reason that both Weil
formulas are needed.  Normalize nonnegative $f$ and $g$ by
\begin{align*}
 \|f\|_{L^{p}(L)}=\|g\|_{L^{q}(L)}=1.
\end{align*}
For $c,d\in C$, let
$$S(c)=\int_{P}f(hc)^{p}\,d\mu_{P}(h),$$
and let
$$ T(c,d)=\int_{P}g(c^{-1}hd)^{q}\,d\mu_{P}(h),\quad U(c,d)=\int_{P}g(c^{-1}hd)^{q}\Delta_{P}(h)^{-1}\,d\mu_{P}(h).$$
The two identities in Lemma~\ref{lem:two-weil-formulas} give
\begin{align}
 \int_{C}S(c)\,dc&=1,
 \label{eq:compact-factor-S}\\
 \int_{C}T(c,d)\,dd&=1,\qquad c\in C,
 \label{eq:compact-factor-T}\\
\nonumber \int_{C}U(c,d)\,dc&=1,\qquad d\in C.
\end{align}
For fixed $c,d$, define
\begin{align*}
 a_{c}(h)=f(hc),\quad
 b_{c,d}(h)=g(c^{-1}hd)\Delta_{P}(h)^{-\frac{1}{p'}}.
\end{align*}
Using the $PC$ Weil formula to integrate the convolution variable,
one obtains
\begin{align}
 (f*g)(h'd)
 =\int_{C}
 \left[
 a_{c}*_{P}
 \left(b_{c,d}\Delta_{P}^{\frac{1}{p'}}\right)
 \right](h')\,dc.
 \label{eq:compact-factor-slices}
\end{align}
Lemma~\ref{lem:modular-holder} gives
\begin{align*}
 \|b_{c,d}\|_{L^{q}(P)}
 \leq
 T(c,d)^{\frac{1}{r}}U(c,d)^{\frac{1}{p'}}
\end{align*}
in the forward range and the reverse inequality in the reverse range.
Apply Minkowski, respectively reverse Minkowski, to
\eqref{eq:compact-factor-slices}, then apply the corresponding
weighted inequality on $P$.  Lemma~\ref{lem:compact-holder} yields
\begin{align*}
 \|(f*g)(\cdot d)\|_{L^{r}(P)}
 &\leq
 \mathsf{Y}_{p,q}(P)
 \left(\int_{C}S(c)T(c,d)\,dc\right)^{\frac{1}{r}}
\end{align*}
in the forward range, and
\begin{align*}
 \|(f*g)(\cdot d)\|_{L^{r}(P)}
 &\geq
 \mathsf{R}_{p,q}(P)
 \left(\int_{C}S(c)T(c,d)\,dc\right)^{\frac{1}{r}}
\end{align*}
in the reverse range.  Raise to the power $r$, integrate over $d$, and
use \eqref{eq:compact-factor-S}--\eqref{eq:compact-factor-T}.
This proves both assertions for bounded compactly supported
nonnegative functions.  For general nonnegative inputs choose
$0\leq f_{j}\uparrow f$ and $0\leq g_{j}\uparrow g$ with bounded
compact supports.  Then $f_{j}*g_{j}\uparrow f*g$, so monotone
convergence applies to the two input powers and the output power.
The forward estimate for complex inputs follows by applying the
nonnegative estimate to $|f|$ and $|g|$.
\end{proof}

For a connected Lie group $L$, let
\begin{align*}
 \mathrm{n}(L)
 =\dim(L)-\max\{\dim(C):C\subseteq L\text{ is compact}\}.
\end{align*}
When $L$ is semisimple with finite center, this is
$\dim(L/K)$.  For an infinite central cover the maximal compact
subgroup may be smaller; for example,
\begin{align*}
 \mathrm{n}\left(\widetilde{\operatorname{PSL}}_{2}(\mathbb{R})\right)
 =3.
\end{align*}

We retain the notation $C_{p,q,r}$ from
Theorem~\ref{thm:euclidean-young}.

\subsection{The helical rank-one base case}
\label{subsec:helical-rank-one}

Let
\begin{align*}
 G_{1}=\widetilde{\operatorname{PSL}}_{2}(\mathbb{R}),
 \qquad
 K_{1}=\{k_{t}:t\in\mathbb{R}\},
 \qquad
 H_{1}=AN.
\end{align*}
The two multiplication maps $K_{1}\times H_{1}\to G_{1}$ and
$H_{1}\times K_{1}\to G_{1}$ are diffeomorphisms.  Let
$d\nu_{H_{1}}$ and $d\mu_{H_{1}}$ be right and left Haar measures on
$H_{1}$, normalized so that
\begin{align}
 \int_{G_{1}}F(g)\,dg
 &=\int_{\mathbb{R}}\int_{H_{1}}
 F(k_{t}h)\,d\nu_{H_{1}}(h)\,dt,
 \label{eq:rank-one-KH-Haar}\\
 &=\int_{H_{1}}\int_{\mathbb{R}}
 F(hk_{s})\,ds\,d\mu_{H_{1}}(h).
 \label{eq:rank-one-HK-Haar}
\end{align}
The two coordinate diffeomorphisms and these measure normalizations
are \cite[Fact~2.4(2), (4), equations~(2.5)--(2.7)]{JT2026}.
Thus
\begin{align}
 d\mu_{H_{1}}(h)
 =\Delta_{H_{1}}(h)\,d\nu_{H_{1}}(h).
 \label{eq:rank-one-left-right-Haar}
\end{align}
The last identity is also recorded in
\cite[Corollary~4.2]{JT2026}.

After identifying the groups denoted by $G$ and $H$ in Jing and Tran
with $G_{1}$ and $H_{1}$ below, the following lemma records the exact
consequences of \cite[Lemma~4.1, Corollary~4.2, and
Proposition~5.1]{JT2026} that are needed in the functional convolution
argument.  Only the passage from their transported diagonal
$k_{t}hk_{T(t)}$ to the two-speed map $k_{a(x)}hk_{b(x)}$ is carried
out here.

\begin{lemma}\label{lem:ordered-Iwasawa-diagonal-map}
Let
\begin{align*}
 q:G_{1}\longrightarrow\mathbb{R},
 \qquad
 q(k_{t}h)=t.
\end{align*}
For every $h\in H_{1}$, there is an increasing diffeomorphism
$\phi_{h}:\mathbb{R}\to\mathbb{R}$ such that
\begin{align*}
 q(k_{t}hk_{s})=t+\phi_{h}(s).
\end{align*}
If $Z\in\mathfrak{k}_{1}$ is determined by $k_{t}=\exp(tZ)$, then
\begin{align*}
 \operatorname{Ad}_{h}Z
 =\Delta_{H_{1}}(h)Z+Y_{h}
\end{align*}
for a uniquely determined $Y_{h}\in\mathfrak{h}_{1}$.
Let $I\subseteq\mathbb{R}$ be an interval and let
$a,b:I\to\mathbb{R}$ be locally absolutely continuous and strictly
increasing.  Then
\begin{align*}
 \Psi:I\times H_{1}\longrightarrow G_{1},
 \qquad
 \Psi(x,h)=k_{a(x)}hk_{b(x)},
\end{align*}
is injective.  At every common differentiability point of $a$ and
$b$, its Jacobian relative to $dx\,d\nu_{H_{1}}(h)$ and $dg$ is
\begin{align*}
 J_{\Psi}(x,h)
 =a'(x)+b'(x)\Delta_{H_{1}}(h).
\end{align*}
\end{lemma}

\begin{proof}
By \cite[Lemma~4.1, equation~(4.3)]{JT2026}, for every $h\in H_{1}$
there is an increasing homeomorphism
$\phi_{h}:\mathbb{R}\to\mathbb{R}$ such that
\begin{align}
 \phi_{h}(0)=0,
 \qquad
 q(k_{t}hk_{s})=t+\phi_{h}(s).
 \label{eq:JT-ordered-Iwasawa-coordinate}
\end{align}
Here $\phi_{h}(s)=q(hk_{s})$ is smooth, and the inverse action is
induced by $h^{-1}$; hence $\phi_{h}$ is an increasing
diffeomorphism.  Moreover,
\cite[Corollary~4.2, equation~(4.4)]{JT2026} gives a unique
$Y_{h}\in\mathfrak{h}_{1}$ and a positive character
$\vartheta:H_{1}\to\mathbb{R}_{>0}$ such that
\begin{align}
 \operatorname{Ad}_{h}Z
 =\vartheta(h)Z+Y_{h},
 \qquad
 \vartheta(h)=\phi_{h}'(0)=\Delta_{H_{1}}(h).
 \label{eq:JT-adjoint-modular-coordinate}
\end{align}
In particular, their Haar-measure identity becomes
\begin{align*}
 d\mu_{H_{1}}(h)
 =\Delta_{H_{1}}(h)\,d\nu_{H_{1}}(h).
\end{align*}
Equations \eqref{eq:JT-ordered-Iwasawa-coordinate} and
\eqref{eq:JT-adjoint-modular-coordinate} are precisely the first two
assertions of Lemma~\ref{lem:ordered-Iwasawa-diagonal-map} in the Haar
measure conventions \eqref{eq:rank-one-KH-Haar}--
\eqref{eq:rank-one-left-right-Haar}.

If $x=x'$, cancellation immediately gives $h=h'$.  After
interchanging the two pairs if necessary, it therefore remains to
exclude the case $x<x'$.  Suppose that
\begin{align*}
 k_{a(x)}hk_{b(x)}=k_{a(x')}h'k_{b(x')}.
\end{align*}
After cancellation,
\begin{align*}
 k_{a(x)-a(x')}h
 =h'k_{b(x')-b(x)}.
\end{align*}
The $K_{1}H_{1}$ coordinate of the left-hand side is negative,
whereas the coordinate of the right-hand side is
\begin{align*}
 \phi_{h'}\bigl(b(x')-b(x)\bigr)>\phi_{h'}(0)=0.
\end{align*}
Thus $\Psi$ is injective.

It remains to identify the Jacobian in the two-parameter form used
here.  For the transported diagonal
\begin{align*}
 \Psi_{T}(t,h)=k_{t}hk_{T(t)},
\end{align*}
the computation in
\cite[proof of Proposition~5.1, equations~(5.2)--(5.4)]{JT2026}
gives
\begin{align*}
 J_{\Psi_{T}}(t,h)
 =1+T'(t)\Delta_{H_{1}}(h).
\end{align*}
For $\Psi(x,h)=k_{a(x)}hk_{b(x)}$, the same differential has the two
speeds $a'(x)$ and $b'(x)$ in place of $1$ and $T'(t)$.  To make this
adaptation explicit, choose a basis $X_{1},X_{2}$ of
$\mathfrak{h}_{1}$ normalized so that the associated right-invariant
frame has unit density for $d\nu_{H_{1}}$.  By
\eqref{eq:rank-one-KH-Haar}, the frame $(Z,X_{1},X_{2})$ has unit
density for $dg$ at the identity.  Let $\omega^{R}$ denote the right
Maurer form.  At a common differentiability point of $a$ and $b$,
direct differentiation gives
\begin{align*}
 \omega^{R}_{\Psi(x,h)}
 \bigl(d\Psi_{(x,h)}(\partial_{x})\bigr)
 &=
 \operatorname{Ad}_{k_{a(x)}}
 \bigl(a'(x)Z+b'(x)\operatorname{Ad}_{h}Z\bigr),\\
 \omega^{R}_{\Psi(x,h)}
 \bigl(d\Psi_{(x,h)}(0,X_{i}^{R}(h))\bigr)
 &=
 \operatorname{Ad}_{k_{a(x)}}X_{i},
 \qquad i=1,2.
\end{align*}
Since $G_{1}$ is unimodular,
\begin{align*}
 \left|\det\operatorname{Ad}_{k_{a(x)}}\right|=1.
\end{align*}
Thus the common factor $\operatorname{Ad}_{k_{a(x)}}$ may be removed
when computing the absolute determinant.  The remaining three
vectors are
\begin{align*}
 a'(x)Z+b'(x)\operatorname{Ad}_{h}Z,
 \qquad X_{1},
 \qquad X_{2}.
\end{align*}
Write $Y_{h}=y_{1}(h)X_{1}+y_{2}(h)X_{2}$.  By
\eqref{eq:JT-adjoint-modular-coordinate}, the matrix of these three
vectors relative to $(Z,X_{1},X_{2})$ is
\begin{align*}
 \begin{pmatrix}
  a'(x)+b'(x)\Delta_{H_{1}}(h) & 0 & 0\\
  b'(x)y_{1}(h) & 1 & 0\\
  b'(x)y_{2}(h) & 0 & 1
 \end{pmatrix}.
\end{align*}
Since $a$ and $b$ are increasing, their derivatives are nonnegative
at every point where they exist.  Taking the absolute determinant
therefore gives
\begin{align*}
 J_{\Psi}(x,h)
 =a'(x)+b'(x)\Delta_{H_{1}}(h),
\end{align*}
which proves the required two-speed extension of the tangent
calculation underlying \cite[proof of Proposition~5.1]{JT2026}.
\end{proof}

Assume in this subsection that either $1<p,q,r<\infty$ or $0<p,q,r<1$, and that $\frac{1}{p}+\frac{1}{q}=1+\frac{1}{r}.$
Let
\begin{align*}
 \theta=\frac{r'}{p'},
 \qquad
 \eta=\frac{r'}{q'},
 \qquad
 0<\theta,\eta<1,
 \qquad
 \theta+\eta=1,
\end{align*}
and define
\begin{align*}
 \kappa_{p,q,r}
 =\theta^{\frac{1}{p'}}\eta^{\frac{1}{q'}}.
\end{align*}

The following mixed-Iwasawa estimate is the functional weighted input
used in the double transport.  It is not part of the set-theoretic
transported-diagonal result in \cite[Proposition~5.1]{JT2026}; it is
deduced here from the sharp solvable-group estimate in
Corollary~\ref{cor:solvable-bounds} and the modular relation
\eqref{eq:rank-one-left-right-Haar}.

\begin{lemma}\label{lem:mixed-Iwasawa-convolution}
For nonnegative $F\in L^{p}(H_{1},\nu_{H_{1}}), G_{0}\in L^{q}(H_{1},\mu_{H_{1}}),$ let
\begin{align*}
 \mathcal{C}(F,G_{0})(h)
 =\Delta_{H_{1}}(h)
 \int_{H_{1}}F(a)G_{0}(a^{-1}h)\,d\nu_{H_{1}}(a).
\end{align*}
For every $\alpha,\beta>0$, one has
\begin{align*}
&\left(\int_{H_{1}}\mathcal{C}(F,G_{0})(h)^{r}\bigl(\alpha+\beta\Delta_{H_{1}}(h)\bigr)^{1-r}d\nu_{H_{1}}(h)\right)^{\frac{1}{r}}\\
&\leq C_{p,q,r}^{2}\kappa_{p,q,r}\alpha^{-\frac{1}{p'}}\beta^{-\frac{1}{q'}}\|F\|_{L^{p}(H_{1},\nu_{H_{1}})}\|G_{0}\|_{L^{q}(H_{1},\mu_{H_{1}})}
\end{align*}
in the forward range.  In the reverse range, the preceding inequality
holds with the opposite direction.
\end{lemma}

\begin{proof}
Let $\Delta=\Delta_{H_{1}}$ and let
$\mu=\mu_{H_{1}}$, $\nu=\nu_{H_{1}}$.  Define
\begin{align*}
 A=F\Delta^{-\frac{1}{p}},
 \qquad
 B=G_{0},
 \qquad
 V=A*\left(B\Delta^{\frac{1}{p'}}\right),
\end{align*}
where convolution is taken with respect to $\mu$.  Since
$d\mu=\Delta\,d\nu$ and
$\Delta(a^{-1}h)=\Delta(a)^{-1}\Delta(h)$, Tonelli's theorem gives
\begin{align*}
 V(h)
 &=\int_{H_{1}}F(a)\Delta(a)^{-\frac{1}{p}}
 G_{0}(a^{-1}h)\Delta(a^{-1}h)^{\frac{1}{p'}}\,d\mu(a)\\
 &=\Delta(h)^{\frac{1}{p'}}
 \int_{H_{1}}F(a)G_{0}(a^{-1}h)\,d\nu(a).
\end{align*}
Consequently,
\begin{align*}
 \mathcal{C}(F,G_{0})=\Delta^{\frac{1}{p}}V,
 \qquad
 \|A\|_{L^{p}(H_{1},\mu)}=\|F\|_{L^{p}(H_{1},\nu)},
 \qquad
 \|B\|_{L^{q}(H_{1},\mu)}=\|G_{0}\|_{L^{q}(H_{1},\mu)}.
\end{align*}
Because $H_{1}$ is a two-dimensional connected simply connected
solvable group, Corollary~\ref{cor:solvable-bounds} gives
\begin{align*}
 \|V\|_{L^{r}(H_{1},\mu)}
 \leq C_{p,q,r}^{2}
 \|F\|_{L^{p}(H_{1},\nu)}
 \|G_{0}\|_{L^{q}(H_{1},\mu)}
\end{align*}
in the forward range, with the reverse inequality in the reverse
range.

For every $h\in H_{1}$, weighted arithmetic--geometric mean gives
\begin{align*}
 \alpha+\beta\Delta(h)
 \geq
 \left(\frac{\alpha}{\theta}\right)^{\theta}
 \left(\frac{\beta\Delta(h)}{\eta}\right)^{\eta}.
\end{align*}
The exponent relation implies
\begin{align*}
 \frac{r}{p}+\eta(1-r)=1,
 \qquad
 \theta(1-r)=-\frac{r}{p'},
 \qquad
 \eta(1-r)=-\frac{r}{q'}.
\end{align*}
Hence, when $r>1$,
\begin{align*}
 \Delta^{\frac{r}{p}-1}
 \left(\alpha+\beta\Delta\right)^{1-r}
 \leq
 \kappa_{p,q,r}^{r}
 \alpha^{-\frac{r}{p'}}\beta^{-\frac{r}{q'}},
\end{align*}
whereas the inequality is reversed when $0<r<1$.  Finally,
\begin{align*}
\int_{H_{1}}\mathcal{C}(F,G_{0})^{r}\left(\alpha+\beta\Delta\right)^{1-r}\,d\nu
=\int_{H_{1}}V^{r}\Delta^{\frac{r}{p}-1}\left(\alpha+\beta\Delta\right)^{1-r}\,d\mu.
\end{align*}
Combining the pointwise estimate with the bound for $V$ and taking
the positive power $\frac{1}{r}$ proves the forward assertion and,
with every inequality reversed, the reverse assertion.  The argument
is valid for nonnegative extended integrals; in particular, an
infinite left-hand side in the reverse range causes no difficulty.
\end{proof}

The next lemma combines two established ingredients.  The
one-dimensional maps used below are the monotone rearrangements from
the proof of \cite[Lemma~1, equation~(4)]{Bar1998}; see also
\cite[Proposition~2.2 and Theorem~2.5]{San2015} and
\cite[Lemma~3.1, equation~(3.1)]{JT2026}.  The ordered-Iwasawa
diagonal, its injectivity mechanism, and its Jacobian are taken from
\cite[Lemma~4.1, Corollary~4.2, and the proof of Proposition~5.1,
equations~(5.2)--(5.4)]{JT2026}.  The point specific to the present
argument is to combine two independently prescribed one-dimensional
transports with the mixed convolution density on $H_{1}$, thereby
obtaining an exact functional disintegration of $f*g$ that applies in
both the forward and reverse ranges.

\begin{lemma}\label{lem:rank-one-double-transport}
Let $f$ and $g$ be bounded nonnegative compactly supported functions.
Define
\begin{align*}
 F_{t}(a)=f(k_{t}a),
 \qquad
 G_{s}(b)=g(bk_{s}),
\end{align*}
and
\begin{align*}
 A_{f}(t)=\|F_{t}\|_{L^{p}(H_{1},\nu_{H_{1}})},
 \qquad
 B_{g}(s)=\|G_{s}\|_{L^{q}(H_{1},\mu_{H_{1}})}.
\end{align*}
Assume that there are bounded intervals $I_{f}$ and $I_{g}$
such that $A_{f}^{p}$ and $B_{g}^{q}$ are continuous, vanish outside
the closures of the corresponding intervals, and are strictly
positive in their interiors.
Assume initially that
\begin{align*}
 \|f\|_{L^{p}(G_{1})}=\|g\|_{L^{q}(G_{1})}=1.
\end{align*}
Let $a_{0}$ and $b_{0}$ be positive functions satisfying
\begin{align*}
 \|a_{0}\|_{L^{p}(\mathbb{R})}
 =\|b_{0}\|_{L^{q}(\mathbb{R})}=1.
\end{align*}
Assume in addition that $a_{0}$ and $b_{0}$ are continuous and
strictly positive on $\mathbb{R}$.  This entails no loss below,
because the transport targets used in the sharp estimate are
Gaussian extremizers.
There are locally absolutely continuous, strictly increasing
transport maps $T$ and $S$, with ranges equal to the interiors of
$I_{f}$ and $I_{g}$, respectively, such that
\begin{align*}
 A_{f}(T(x))^{p}T'(x)=a_{0}(x)^{p}, \quad B_{g}(S(y))^{q}S'(y)=b_{0}(y)^{q}
\end{align*}
almost everywhere.
For $u\in\mathbb{R}$, define
\begin{align*}
 \Psi_{u}(x,h)=k_{T(x)}h k_{S(x+u)}.
\end{align*}
Then $\Psi_{u}$ is injective and
\begin{align*}
 J_{\Psi_{u}}(x,h)
 =T'(x)+S'(x+u)\Delta_{H_{1}}(h).
\end{align*}
Let
\begin{align*}
 C_{t,s}(h)=\mathcal{C}(F_{t},G_{s})(h).
\end{align*}
On $\operatorname{Im}(\Psi_{u})$, define
\begin{align*}
 U_{u}(\Psi_{u}(x,h))
 =
 \frac{T'(x)S'(x+u)}
 {T'(x)+S'(x+u)\Delta_{H_{1}}(h)}
 C_{T(x),S(x+u)}(h),
\end{align*}
and let $U_{u}$ vanish outside $\operatorname{Im}(\Psi_{u})$.  Then
$(u,z)\mapsto U_{u}(z)$ is jointly measurable and
\begin{align*}
 f*g=\int_{\mathbb{R}}U_{u}\,du
\end{align*}
almost everywhere.
\end{lemma}

\begin{proof}
Let
\begin{align*}
 P_{f}(t)&=\int_{-\infty}^{t}A_{f}(v)^{p}\,dv,
 &P_{a}(x)&=\int_{-\infty}^{x}a_{0}(v)^{p}\,dv,\\
 P_{g}(s)&=\int_{-\infty}^{s}B_{g}(v)^{q}\,dv,
 &P_{b}(y)&=\int_{-\infty}^{y}b_{0}(v)^{q}\,dv.
\end{align*}
The restrictions of $P_{f}$ and $P_{g}$ to the interiors of
$I_{f}$ and $I_{g}$ are $C^{1}$ diffeomorphisms onto $(0,1)$.
Define
\begin{align*}
 T=P_{f}^{-1}\circ P_{a},
 \qquad
 S=P_{g}^{-1}\circ P_{b}.
\end{align*}
This is precisely the one-dimensional cumulative-distribution
construction in \cite[proof of Lemma~1]{Bar1998},
\cite[Proposition~2.2 and Theorem~2.5]{San2015}, and
\cite[proof of Lemma~3.1]{JT2026}.
Then $T$ and $S$ are $C^{1}$, strictly increasing, and map
$\mathbb{R}$ onto the interiors of $I_{f}$ and $I_{g}$.  Differentiating
$P_{f}(T(x))=P_{a}(x)$ and $P_{g}(S(y))=P_{b}(y)$ gives the identities
corresponding to \cite[equation~(4)]{Bar1998} and
\cite[equation~(3.1)]{JT2026}:
\begin{align*}
 A_{f}(T(x))^{p}T'(x)=a_{0}(x)^{p},
 \qquad
 B_{g}(S(y))^{q}S'(y)=b_{0}(y)^{q}.
\end{align*}
In particular,
\begin{align*}
 T'(x)>0,
 \qquad
 S'(y)>0.
\end{align*}
Lemma
\ref{lem:ordered-Iwasawa-diagonal-map}, applied with
\begin{align*}
 a(x)=T(x),
 \qquad
 b(x)=S(x+u),
\end{align*}
gives injectivity and the Jacobian formula in
Lemma~\ref{lem:rank-one-double-transport}.  The
Jacobian is everywhere positive, so $\Psi_{u}$ is a $C^{1}$
diffeomorphism onto its open image.  More explicitly, the sign
argument proving injectivity is the one in
\cite[Lemma~4.1 and the proof of Proposition~5.1]{JT2026}, while the
Jacobian is the two-speed version of
\cite[proof of Proposition~5.1, equations~(5.2)--(5.4)]{JT2026}:
\begin{align*}
 J_{\Psi_{u}}(x,h)
 =T'(x)+S'(x+u)\Delta_{H_{1}}(h).
\end{align*}

Choose Borel representatives of $f$ and $g$.  Tonelli's theorem shows
that
\begin{align*}
 (t,s,h)\longmapsto C_{t,s}(h)
\end{align*}
is Borel.  The map
\begin{align*}
 \widehat{\Psi}:\mathbb{R}^{2}\times H_{1}\longrightarrow
 \mathbb{R}\times G_{1},
 \qquad
 \widehat{\Psi}(u,x,h)=(u,\Psi_{u}(x,h)),
\end{align*}
is a continuous injection.  Its differential is nonsingular because
the $u$ coordinate is retained and $J_{\Psi_{u}}>0$.  Hence it is an
open embedding by the inverse function theorem and the elementary
properties of local diffeomorphisms
\cite[Theorem~4.5 and Proposition~4.6]{Lee2013}.  Its inverse on its
open image is continuous, so the
definition of $U_{u}$ in Lemma~\ref{lem:rank-one-double-transport},
composed with this inverse and extended by
zero off the image, defines a jointly Borel function $(u,z)\mapsto
U_{u}(z)$.  The change-of-variables formula below may be applied first
on relatively compact coordinate domains and then globally by
monotone convergence; see \cite[Section~3.3]{EG2025} and compare the
measurable Lipschitz-piece argument in
\cite[proof of Proposition~5.1]{JT2026}.

At this point the construction departs from the product-set argument
of \cite[Proposition~5.1]{JT2026}.  Instead of estimating the measure
of transported product fibres, we transport the mixed convolution
density $C_{t,s}$ and retain the translation parameter $u$.  This is
what produces the following exact identity rather than a set-measure
lower bound.

For a nonnegative compactly supported Borel function $\varphi$, the
area formula and the Jacobian formula in
Lemma~\ref{lem:rank-one-double-transport} give
\begin{align*}
 &\int_{G_{1}}\varphi(z)
 \int_{\mathbb{R}}U_{u}(z)\,du\,dz
 \\
 &={}
 \int_{\mathbb{R}}\int_{\mathbb{R}}\int_{H_{1}}
 T'(x)S'(x+u)C_{T(x),S(x+u)}(h)
 \times
 \varphi(k_{T(x)}hk_{S(x+u)})
 \,d\nu_{H_{1}}(h)\,dx\,du.
\end{align*}
The change of variables
\begin{align*}
 (x,u)\longmapsto(t,s)=(T(x),S(x+u))
\end{align*}
has Jacobian $T'(x)S'(x+u)$.  Thus the preceding expression equals
\begin{align*}
 \int_{\mathbb{R}^{2}}\int_{H_{1}}
 C_{t,s}(h)\varphi(k_{t}hk_{s})
 \,d\nu_{H_{1}}(h)\,dt\,ds.
\end{align*}
By the definition of the mixed convolution in
Lemma~\ref{lem:mixed-Iwasawa-convolution} and
$d\mu_{H_{1}}=\Delta_{H_{1}}d\nu_{H_{1}}$, this is
\begin{align*}
 &\int_{\mathbb{R}^{2}}\int_{H_{1}}\int_{H_{1}}
 F_{t}(a)G_{s}(a^{-1}h)\varphi(k_{t}hk_{s})
 \,d\nu_{H_{1}}(a)\,d\mu_{H_{1}}(h)\,dt\,ds\\
 &={}
 \int_{\mathbb{R}^{2}}\int_{H_{1}}\int_{H_{1}}
 F_{t}(a)G_{s}(b)\varphi(k_{t}abk_{s})
 \,d\nu_{H_{1}}(a)\,d\mu_{H_{1}}(b)\,dt\,ds.
\end{align*}
Here the second equality uses $h=ab$ and the left invariance of
$d\mu_{H_{1}}$.  The two Haar disintegrations
\eqref{eq:rank-one-KH-Haar} and \eqref{eq:rank-one-HK-Haar} now give
\begin{align*}
 \int_{G_{1}}\int_{G_{1}}f(x)g(y)\varphi(xy)\,dx\,dy
 =\int_{G_{1}}(f*g)(z)\varphi(z)\,dz.
\end{align*}
The last identification is the standard group-convolution identity;
see \cite[Section~2.5, equation~(2.34)]{Fol2016}.
This proves the exact disintegration identity in
Lemma~\ref{lem:rank-one-double-transport}.  Thus this function-level
identity is the convolutional analogue of the set-theoretic
transported diagonal in \cite[Proposition~5.1]{JT2026}; the jointly
measurable family $U_{u}$ and the identity itself are the functional
adaptation required here.

It remains to prove density of the regular transport core in every
range under consideration.  Write
\begin{align*}
 \widetilde{f}(t,h)=f(k_{t}h),
 \qquad
 \widetilde{g}(h,s)=g(hk_{s}).
\end{align*}
Choose a nonnegative $\rho\in C_{c}^{\infty}(\mathbb{R})$ with
$\int_{\mathbb{R}}\rho=1$, and let
\begin{align*}
 \rho_{\varepsilon}(t)
 =\frac{1}{\varepsilon}\rho\left(\frac{t}{\varepsilon}\right).
\end{align*}
Choose bounded intervals $I_{f}$ and $I_{g}$ containing the
real-coordinate projections of the supports of all mollifications
with $0<\varepsilon\leq1$.  Choose nonnegative
$\chi_{f},\chi_{g}\in C_{c}^{\infty}(\mathbb{R})$, supported in the
closures of these intervals and strictly positive in their interiors,
and nonzero nonnegative $\eta_{f},\eta_{g}\in C_{c}(H_{1})$.  Define
$$\widetilde{f}_{\varepsilon}(t,h)=
 \int_{\mathbb{R}}\rho_{\varepsilon}(t-v)\widetilde{f}(v,h)\,dv +\varepsilon\chi_{f}(t)\eta_{f}(h),$$
and
$$\widetilde{g}_{\varepsilon}(h,s)=
 \int_{\mathbb{R}}\rho_{\varepsilon}(s-v)\widetilde{g}(h,v)\,dv+\varepsilon\eta_{g}(h)\chi_{g}(s).$$
Use the two Iwasawa coordinate diffeomorphisms to regard these as
$f_{\varepsilon}$ and $g_{\varepsilon}$ on $G_{1}$.  Their supports
lie in fixed compact sets and they are uniformly bounded.  Dominated
convergence in the $H_{1}$ variable shows that their fiber masses are
continuous; the product bumps make them strictly positive in the
interiors of $I_{f}$ and $I_{g}$ and they vanish outside the closures.

Translation continuity in $L^{1}(\mathbb{R})$ and Fubini's theorem
give convergence of both approximants in $L^{1}(G_{1})$; see
\cite[Proposition~2.42]{Fol2016} for translation continuity.  On a
finite-measure set $E$ one has
$$\|u\|_{L^{s}(E)}\leq \mu_{G_{1}}(E)^{\frac{1}{s}-1}\|u\|_{L^{1}(E)},\quad0<s<1,$$
and
$$\|u\|_{L^{s}(E)}^{s}\leq \|u\|_{L^{\infty}(E)}^{s-1}\|u\|_{L^{1}(E)},\quad1\leq s<\infty.$$
The common compact supports and uniform bounds therefore imply
\begin{align*}
 f_{\varepsilon}\longrightarrow f
 \quad\text{in }L^{p}(G_{1})\cap L^{1}(G_{1}),
 \qquad
 g_{\varepsilon}\longrightarrow g
 \quad\text{in }L^{q}(G_{1})\cap L^{1}(G_{1}).
\end{align*}
If normalization is required, divide by the corresponding $L^{p}$
and $L^{q}$ norms; the normalizing factors tend to one.

The $L^{1}$ convolution inequality
\cite[Proposition~2.40]{Fol2016} gives
\begin{align*}
 \|f_{\varepsilon}*g_{\varepsilon}-f*g\|_{L^{1}(G_{1})}
 \leq
 \|f_{\varepsilon}-f\|_{L^{1}(G_{1})}
 \|g_{\varepsilon}\|_{L^{1}(G_{1})}
+ \|f\|_{L^{1}(G_{1})}
 \|g_{\varepsilon}-g\|_{L^{1}(G_{1})}
 \longrightarrow0.
\end{align*}
These convolutions are uniformly bounded and supported in one fixed
compact set.  Applying the preceding finite-measure estimates with
$s=r$ proves convergence in $L^{r}(G_{1})$ for every $0<r<\infty$.
Thus every estimate obtained on the regular transport core passes to
arbitrary bounded compactly supported nonnegative functions.
\end{proof}

\begin{theorem}\label{thm:helical-rank-one-sharp}
For
\begin{align*}
 G_{1}=\widetilde{\operatorname{PSL}}_{2}(\mathbb{R}),
\end{align*}
one has
\begin{align*}
 \mathsf{Y}_{p,q}(G_{1})=C_{p,q,r}^{3}
\end{align*}
in the interior forward range and
\begin{align*}
 \mathsf{R}_{p,q}(G_{1})=C_{p,q,r}^{3}
\end{align*}
in the reverse range.  The forward boundary constants equal one.
\end{theorem}

\begin{proof}
First let $f$ and $g$ belong to the regular transport core of
Lemma~\ref{lem:rank-one-double-transport}.  By homogeneity, assume
\begin{align*}
 \|f\|_{L^{p}(G_{1})}=\|g\|_{L^{q}(G_{1})}=1.
\end{align*}
The area formula gives
\begin{align*}
 \|U_{u}\|_{L^{r}(G_{1})}^{r}
 ={}
 \int_{\mathbb{R}}
 \bigl(T'(x)S'(x+u)\bigr)^{r}
 \times
 \int_{H_{1}}C_{T(x),S(x+u)}(h)^{r}
 \bigl(T'(x)+S'(x+u)\Delta_{H_{1}}(h)\bigr)^{1-r}
 \,d\nu_{H_{1}}(h)\,dx.
\end{align*}
Apply Lemma~\ref{lem:mixed-Iwasawa-convolution} with
\begin{align*}
 \alpha=T'(x),
 \qquad
 \beta=S'(x+u).
\end{align*}
The two fiber transport identities in
Lemma~\ref{lem:rank-one-double-transport} give
\begin{align*}
 \|U_{u}\|_{L^{r}(G_{1})}\leq C_{p,q,r}^{2}\kappa_{p,q,r}
 \left( \int_{\mathbb{R}}a_{0}(x)^{r}b_{0}(x+u)^{r}\,dx\right)^{\frac{1}{r}}
\end{align*}
in the forward range, with the reverse inequality in the reverse
range.  By Lemma~\ref{lem:minkowski-directions} and the exact
disintegration identity in Lemma~\ref{lem:rank-one-double-transport},
\begin{align}
 \|f*g\|_{L^{r}(G_{1})}
 &\leq
 C_{p,q,r}^{2}\kappa_{p,q,r}J(a_{0},b_{0})
 \label{eq:rank-one-before-last-factor}
\end{align}
in the forward range, again with the reverse inequality in the
reverse range, where
\begin{align*}
 J(a_{0},b_{0})
 =\int_{\mathbb{R}}
 \left(
 \int_{\mathbb{R}}a_{0}(x)^{r}b_{0}(x+u)^{r}\,dx
 \right)^{\frac{1}{r}}du.
\end{align*}

Let
\begin{align*}
 P=\frac{p}{r},
 \qquad
 Q=\frac{q}{r},
 \qquad
 R=\frac{1}{r}.
\end{align*}
Then
\begin{align*}
 \frac{1}{P}+\frac{1}{Q}=1+\frac{1}{R}.
\end{align*}
If $p,q,r>1$, then $P,Q,R<1$, whereas if $0<p,q,r<1$, then
$P,Q,R>1$.  Let
\begin{align*}
 \widetilde{a}=a_{0}^{r},
 \qquad
 \widetilde{b}=b_{0}^{r},
 \qquad
 \check{\widetilde{b}}(x)=\widetilde{b}(-x).
\end{align*}
The normalization of $a_{0}$ and $b_{0}$ gives
\begin{align*}
 \|\widetilde{a}\|_{L^{P}(\mathbb{R})}
 =\|\widetilde{b}\|_{L^{Q}(\mathbb{R})}=1,
\end{align*}
and
\begin{align*}
 J(a_{0},b_{0})
 =\|\widetilde{a}*\check{\widetilde{b}}\|_{L^{R}(\mathbb{R})}^{\frac{1}{r}}.
\end{align*}
The transport maps are reconstructed after the targets have been
chosen.  By Theorem~\ref{thm:euclidean-young}, if $p,q,r>1$, choose
$\widetilde{a}=a_{0}^{r}$ and
$\widetilde{b}=b_{0}^{r}$ to be Gaussian extremizers for the
one-dimensional reverse Young inequality with exponents $P,Q,R$.
If $0<p,q,r<1$, choose them to be Gaussian extremizers for the
corresponding one-dimensional forward Young inequality.  These
targets are smooth and strictly positive, so they satisfy the
hypotheses of Lemma~\ref{lem:rank-one-double-transport}.  In either
range, the selected pair satisfies
\begin{align*}
 J(a_{0},b_{0})
 =
 C_{\frac{p}{r},\frac{q}{r},\frac{1}{r}}^{\frac{1}{r}}.
\end{align*}
The Beckner constants satisfy
\begin{align}
 \kappa_{p,q,r}
 C_{\frac{p}{r},\frac{q}{r},\frac{1}{r}}^{\frac{1}{r}}
 =C_{p,q,r}.
 \label{eq:Beckner-factor-identity}
\end{align}
Indeed, if
\begin{align*}
 x=\frac{1}{p},
 \qquad
 y=\frac{1}{q},
 \qquad
 z=\frac{1}{r},
\end{align*}
then $x+y=1+z$ and
\begin{align*}
 \theta=\frac{1-x}{1-z},
 \qquad
 \eta=\frac{1-y}{1-z}.
\end{align*}
Expanding the logarithms in the definitions of the Beckner constants
gives
\begin{align*}
 \log C_{p,q,r}
 -\frac{1}{r}
 \log C_{\frac{p}{r},\frac{q}{r},\frac{1}{r}}
 =\frac{1}{p'}\log\theta+\frac{1}{q'}\log\eta
 =\log\kappa_{p,q,r}.
\end{align*}
Equations \eqref{eq:rank-one-before-last-factor}--
\eqref{eq:Beckner-factor-identity} prove the required forward upper
bound and reverse lower bound.  This fiberized argument is the
ordered-Iwasawa analogue of Barthe's transport proof
\cite[proof of Lemma~1 and Theorem~2]{Bar1998}.

The group $G_{1}$ has no nontrivial compact subgroup, so
$\mathrm{n}(G_{1})=3$.  Lemmas~\ref{lem:tubular-contraction} and
\ref{lem:motion-group-constants} supply the opposite sharpness
inequalities.  The density argument in
Lemma~\ref{lem:rank-one-double-transport} passes both estimates from
the regular core to bounded compactly supported nonnegative inputs.
Monotone compact exhaustion then passes them to all admissible
nonnegative inputs.  In the forward range,
\begin{align*}
 |f*g|\leq |f|*|g|
\end{align*}
and density of bounded compactly supported functions in
$L^{p}(G_{1})\times L^{q}(G_{1})$ extend the estimate to complex
inputs.  On the forward boundary the Beckner constant is
one.  Ordinary Young gives the upper bound.  For $p=1$ or $q=1$,
normalized two-sided approximate identities give the lower bound,
and for $r=\infty$ the sharp $L^{p}$--$L^{p'}$ pairing gives it,
exactly as in Section~\ref{sec:proof-main}.
\end{proof}

\subsection{Central quotients and normal series}

\begin{lemma}\label{lem:finite-central-quotient}
Let $L$ be a second countable unimodular locally compact group and
let $F$ be a finite central subgroup.  Then
\begin{align*}
 \mathsf{Y}_{p,q}(L)=\mathsf{Y}_{p,q}(L/F)
\end{align*}
in the interior forward range and
\begin{align*}
 \mathsf{R}_{p,q}(L)=\mathsf{R}_{p,q}(L/F)
\end{align*}
in the reverse range.
\end{lemma}

\begin{proof}
Theorem~\ref{thm:weighted-normal-extension}, applied to
\begin{align*}
 1\longrightarrow F\longrightarrow L\longrightarrow L/F
 \longrightarrow1,
\end{align*}
and the fact that both constants on $F$ equal one give one direction
in each range.  Normalize Haar measure on $F$ to have mass one and
use Weil's formula.  If $a$ and $b$ are functions on $L/F$, their
lifts $a\circ\pi$ and $b\circ\pi$ have the same norms and satisfy
\begin{align*}
 (a\circ\pi)*(b\circ\pi)=(a*b)\circ\pi.
\end{align*}
Their quotients therefore give the opposite directions.
\end{proof}

\begin{lemma}\label{lem:central-lattice-series}
Let
\begin{align*}
 S=S_{1}\times\cdots\times S_{m}
\end{align*}
be a product of connected simply connected simple real Lie groups,
let $\Gamma\subseteq Z(S)$, and let $G=S/\Gamma$.  For
$0\leq j\leq m$, let
\begin{align*}
 S_{\leq j}=S_{1}\times\cdots\times S_{j},
 \qquad
 \Gamma_{j}=\Gamma\cap S_{\leq j},
\end{align*}
and let $G_{j}$ be the image of $S_{\leq j}$ in $G$.  Then
\begin{align*}
 \{e\}=G_{0}\triangleleft G_{1}\triangleleft\cdots
 \triangleleft G_{m}=G
\end{align*}
is a normal series of closed connected subgroups.  Moreover,
\begin{align*}
 G_{j}/G_{j-1}
 \simeq S_{j}/D_{j},
 \qquad
 D_{j}=\operatorname{pr}_{j}(\Gamma_{j})\subseteq Z(S_{j}),
\end{align*}
and
\begin{align*}
 \mathrm{n}(G)
 =\sum_{j=1}^{m}\mathrm{n}(S_{j}/D_{j}).
\end{align*}
\end{lemma}

\begin{proof}
Let $q:S\to G$ be the quotient map.  Since
\begin{align*}
 q^{-1}(G_{j})
 =S_{\leq j}\Gamma
 =\operatorname{pr}_{>j}^{-1}
 \left(\operatorname{pr}_{>j}(\Gamma)\right),
\end{align*}
and the center of each $S_{j}$ is discrete,
$\operatorname{pr}_{>j}(\Gamma)$ lies in a discrete closed center and
is therefore closed.  Hence $q^{-1}(G_{j})$ is closed, so $G_{j}$ is
closed.  It is connected
and normal because it is the image of the connected normal subgroup
$S_{\leq j}$.  Projection onto the last factor gives
\begin{align*}
 G_{j}/G_{j-1}
 \simeq
 \frac{S_{\leq j}}{S_{\leq j-1}\Gamma_{j}}
 \simeq
 \frac{S_{j}}{\operatorname{pr}_{j}(\Gamma_{j})},
\end{align*}
which proves the quotient identity in
Lemma~\ref{lem:central-lattice-series}.

Let $d_{j}$ be the symmetric-space dimension of a finite-center
global form of $S_{j}$, and let
\begin{align*}
 \varepsilon_{j}
 =\operatorname{rank}
 \left(Z(S_{j})/Z(S_{j})_{\mathrm{tors}}\right).
\end{align*}
For a simple real group, $\varepsilon_{j}\in\{0,1\}$, and the value
one occurs precisely in the simply connected Hermitian cases.  For
every $D\subseteq Z(S_{j})$,
\begin{align}
 \mathrm{n}(S_{j}/D)
 =d_{j}+\varepsilon_{j}
 -\operatorname{rank}(D/D_{\mathrm{tors}}).
 \label{eq:simple-global-n-dimension}
\end{align}
Indeed, a free central generator unwraps one circle direction in a
maximal compact subgroup, while quotienting by that generator
compactifies the same direction.
This is also the simple-factor form of the noncompact-dimension and
helix calculations in \cite[Propositions~2.3 and~2.12]{JTZ2023}; see
\cite[Chapters~VII--VIII]{Kna2002} for the corresponding structure of
maximal compact subgroups.

Each $Z(S_{j})$ is a discrete finitely generated abelian group.
Consequently $\Gamma$, its intersections, and their projections are
discrete finitely generated abelian groups.  The restriction of
$\operatorname{pr}_{j}$ gives an exact sequence
of finitely generated abelian groups
\begin{align*}
 0\longrightarrow\Gamma_{j-1}
 \longrightarrow\Gamma_{j}
 \longrightarrow D_{j}\longrightarrow0.
\end{align*}
Consequently,
\begin{align*}
 \operatorname{rank}(\Gamma)
 =\sum_{j=1}^{m}\operatorname{rank}(D_{j}).
\end{align*}
The Cartan structure of $S/\Gamma$ gives
\begin{align*}
 \mathrm{n}(G)
 =\sum_{j=1}^{m}(d_{j}+\varepsilon_{j})
 -\operatorname{rank}(\Gamma).
\end{align*}
Combining this identity with \eqref{eq:simple-global-n-dimension}
proves the dimension identity in Lemma~\ref{lem:central-lattice-series}.
\end{proof}

\subsection{Contact parabolics and induction}

\begin{lemma}\label{lem:reductive-reduction}
Let $R$ be a connected reductive real Lie group.  Suppose that, for
every noncompact simple global form whose Lie algebra occurs as a
simple ideal of $[\mathfrak{r},\mathfrak{r}]$, the forward upper bound
and reverse lower bound with exponent $\mathrm{n}$ are known.  Then
\begin{align*}
 \mathsf{Y}_{p,q}(R)\leq C_{p,q,r}^{\mathrm{n}(R)}
\end{align*}
in the interior forward range and
\begin{align*}
 \mathsf{R}_{p,q}(R)\geq C_{p,q,r}^{\mathrm{n}(R)}
\end{align*}
in the reverse range.
\end{lemma}

\begin{proof}
Let
\begin{align*}
 A=Z(R)^{\circ}.
\end{align*}
Then $A$ is a connected closed central subgroup and, for some
$a,b\geq0$,
\begin{align*}
 A\simeq\mathbb{R}^{a}\times\mathbb{T}^{b},
 \qquad
 \mathrm{n}(A)=a.
\end{align*}
Apply Theorem~\ref{thm:weighted-normal-extension} to
\begin{align*}
 1\longrightarrow\mathbb{R}^{a}\longrightarrow A
 \longrightarrow\mathbb{T}^{b}\longrightarrow1.
\end{align*}
The Euclidean sharp theorem and the fact that both constants of a
compact probability group equal one give
\begin{align}\label{eq:reductive-center-forward}
\mathsf{Y}_{p,q}(A)\leq C_{p,q,r}^{a},\qquad
\mathsf{R}_{p,q}(A)\geq C_{p,q,r}^{a}.
\end{align}

The quotient
\begin{align*}
 Q=R/A
\end{align*}
is a connected semisimple real Lie group.  Write its universal
cover as a product of connected simply connected simple groups,
\begin{align*}
 \widetilde{Q}=S_{1}\times\cdots\times S_{m},
\end{align*}
and let $\Gamma\subseteq Z(\widetilde{Q})$ be the kernel of the
covering map.  Lemma~\ref{lem:central-lattice-series} gives a
connected closed normal series for $Q$ whose successive quotients
are the simple global forms $S_{j}/D_{j}$.  Compact quotients have
both constants equal to one, while the assumed estimates apply to
every noncompact quotient.  Repeated use of
Theorem~\ref{thm:weighted-normal-extension} and the dimension identity
in Lemma~\ref{lem:central-lattice-series} therefore give
\begin{align}\label{eq:reductive-semisimple-reverse}
 \mathsf{Y}_{p,q}(Q)\leq C_{p,q,r}^{\mathrm{n}(Q)},\qquad
 \mathsf{R}_{p,q}(Q)\geq C_{p,q,r}^{\mathrm{n}(Q)}.
\end{align}

Finally apply Theorem~\ref{thm:weighted-normal-extension} to
\begin{align*}
 1\longrightarrow A\longrightarrow R
 \longrightarrow Q\longrightarrow1.
\end{align*}
The connected extension formula for the noncompact dimension,
proved independently in
Lemma~\ref{lem:connected-exact-n-additivity}, gives
\begin{align*}
 \mathrm{n}(R)=\mathrm{n}(A)+\mathrm{n}(Q)
 =a+\mathrm{n}(Q).
\end{align*}
Combining this identity with
\eqref{eq:reductive-center-forward}--
\eqref{eq:reductive-semisimple-reverse} proves both assertions.
The reductive structure facts used here are standard; see
\cite[Theorems~12.1.17, 12.1.18, 14.1.3, and~14.3.11]{HN2012}.
\end{proof}

\begin{lemma}\label{lem:contact-parabolic-structure}
Let $L$ be a connected simply connected noncompact simple real Lie
group of Hermitian type and assume that
\begin{align*}
 L\neq\widetilde{\operatorname{PSL}}_{2}(\mathbb{R}).
\end{align*}
There are a compact connected subgroup $C\subseteq L$ and a connected
closed proper contact parabolic subgroup $P\subseteq L$ with the
following properties.
\begin{enumerate}[\rm(i)]
 \item\label{item:contact-factorization} One has
 \begin{align*}
  L=CP=PC,
  \qquad
  C\cap P\text{ is compact},
  \qquad
  \mathrm{n}(P)=\mathrm{n}(L).
 \end{align*}
 \item\label{item:contact-langlands} If $P=MAN$ is a Langlands decomposition and $S=AN$, then $S$
 is closed, connected, simply connected, normal, and completely
 solvable.  The quotient $\overline{M}=P/S$ is connected and reductive, and
 \begin{align*}
  \mathrm{n}(P)=\dim(S)+\mathrm{n}(\overline{M}).
 \end{align*}
 \item\label{item:contact-lower-dimension} Every noncompact simple Lie algebra factor of
 $\overline{M}$ has dimension strictly smaller than $\dim(L)$.
\end{enumerate}
\end{lemma}

\begin{proof}
The contact grading has the form
\begin{align*}
 \mathfrak{l}
 =\mathfrak{l}_{-2}\oplus\mathfrak{l}_{-1}
 \oplus(\mathfrak{m}\oplus\mathfrak{a})
 \oplus\mathfrak{l}_{1}\oplus\mathfrak{l}_{2},
\end{align*}
where
\begin{align*}
 \dim(\mathfrak{a})=1,
 \qquad
 \dim(\mathfrak{l}_{2})=1,
 \qquad
 \mathfrak{n}=\mathfrak{l}_{1}\oplus\mathfrak{l}_{2}.
\end{align*}
The bracket on $\mathfrak{l}_{1}$ takes values in the
one-dimensional space $\mathfrak{l}_{2}$, while the eigenvalues of
$\operatorname{ad}(\mathfrak{a})$ on $\mathfrak{n}$ are positive.
Thus $S=AN$ is connected, simply connected, and completely solvable.
In the Langlands decomposition, $M$ centralizes $A$ and normalizes
$N$, while $A$ normalizes $N$; hence $S=AN$ is normal in $P=MAN$.
Since both $P$ and $S$ are connected,
the quotient $\overline{M}=P/S$ is connected.  Its Lie algebra is
reductive by the Langlands decomposition.  The contact-parabolic classification
shows that the noncompact simple factors of $\overline{M}$ are of
strictly lower dimension; see \cite{Zha2022}.

The factorization $L=CP=PC$, the compactness of $C\cap P$, and the
identity $\mathrm{n}(P)=\mathrm{n}(L)$ are proved in
\cite[Proposition~7.2]{JT2026}.  Since a connected simply connected
completely solvable group has no nontrivial compact subgroup, maximal
compact subgroups of $P$ and $\overline{M}$ have the same dimension.
The exact sequence
\begin{align*}
 1\longrightarrow S\longrightarrow P
 \longrightarrow\overline{M}\longrightarrow1
\end{align*}
then proves Lemma~\ref{lem:contact-parabolic-structure}\,(\ref{item:contact-langlands}).
\end{proof}

\begin{theorem}\label{thm:simple-global-forms}
Let $L$ be a connected noncompact simple real Lie group.  Then
\begin{align*}
 \mathsf{Y}_{p,q}(L)=C_{p,q,r}^{\mathrm{n}(L)}
\end{align*}
in the interior forward range and
\begin{align*}
 \mathsf{R}_{p,q}(L)=C_{p,q,r}^{\mathrm{n}(L)}
\end{align*}
in the reverse range.
\end{theorem}

\begin{proof}
We first prove the assertion for simply connected $L$ by strong
induction on $\dim(L)$.  If $L$ has finite center, the result is the finite-center
case proved in Section~\ref{sec:proof-main}.  A simply connected simple
group has infinite center only in the Hermitian cases.  The smallest
case is $\widetilde{\operatorname{PSL}}_{2}(\mathbb{R})$, which is
Theorem~\ref{thm:helical-rank-one-sharp}.

For the induction step, we record the strengthened form of the
induction hypothesis used below: the conclusion holds for every
global form of each lower-dimensional noncompact simple real Lie
algebra.  Indeed, write such a global form as $L_{0}/D$, where
$L_{0}$ is simply connected and $D\subseteq Z(L_{0})$.  The
conclusion holds for $L_{0}$ by strong induction.  Since
$Z(L_{0})$ has free rank at most one, if $D$ has positive free rank,
then $L_{0}/D$ has finite center and the finite-center result applies.
If $D$ has free rank zero, then $D$ is finite, and
Lemma~\ref{lem:finite-central-quotient} transfers the conclusion from
$L_{0}$ to $L_{0}/D$.  In the latter case,
\begin{align*}
 \mathrm{n}(L_{0}/D)=\mathrm{n}(L_{0})
\end{align*}
by \eqref{eq:simple-global-n-dimension}.

Let $L$ be any other simply connected infinite-center simple group.
Choose $P$, $S$, $\overline{M}$, and $C$ from Lemma
\ref{lem:contact-parabolic-structure}.  Corollary
\ref{cor:solvable-bounds} gives
\begin{align*}
 \mathsf{Y}_{p,q}(S)\leq C_{p,q,r}^{\dim(S)},\qquad
 \mathsf{R}_{p,q}(S)\geq C_{p,q,r}^{\dim(S)}.
\end{align*}
Every noncompact simple global form required in
Lemma~\ref{lem:reductive-reduction} has a lower-dimensional simple
Lie algebra by Lemma~\ref{lem:contact-parabolic-structure}\,(\ref{item:contact-lower-dimension}).  Hence
the strengthened induction hypothesis verifies the assumptions of
Lemma~\ref{lem:reductive-reduction}, and that lemma gives
\begin{align*}
 \mathsf{Y}_{p,q}(\overline{M})\leq C_{p,q,r}^{\mathrm{n}(\overline{M})},\qquad
 \mathsf{R}_{p,q}(\overline{M})\geq C_{p,q,r}^{\mathrm{n}(\overline{M})}.
\end{align*}
Apply Theorem~\ref{thm:weighted-normal-extension} to
\begin{align*}
 1\longrightarrow S\longrightarrow P
 \longrightarrow\overline{M}\longrightarrow1.
\end{align*}
Using Lemma~\ref{lem:contact-parabolic-structure}\,(\ref{item:contact-langlands}), we obtain
\begin{align*}
 \mathsf{Y}_{p,q}(P)\leq C_{p,q,r}^{\mathrm{n}(P)},\qquad
 \mathsf{R}_{p,q}(P)\geq C_{p,q,r}^{\mathrm{n}(P)}.
\end{align*}
Proposition~\ref{prop:compact-factor-transfer} and
Lemma~\ref{lem:contact-parabolic-structure}\,(\ref{item:contact-factorization}) transfer these estimates to $L$.
Since $\mathrm{n}(P)=\mathrm{n}(L)$, apply
Lemma~\ref{lem:tubular-contraction} to a maximal compact subgroup of
$L$, and then use Lemma~\ref{lem:motion-group-constants}; these give
the opposite sharpness directions.  This completes the induction.

Finally, apply the same dichotomy in the current dimension.  Let
$L_{0}/D$ be an arbitrary global form of the simple Lie algebra under
consideration, where $L_{0}$ is simply connected and
$D\subseteq Z(L_{0})$.  If $D$ has positive free rank, then
$L_{0}/D$ has finite center and the finite-center result applies.  If
$D$ has free rank zero, then $D$ is finite, and
Lemma~\ref{lem:finite-central-quotient}, together with
\begin{align*}
 \mathrm{n}(L_{0}/D)=\mathrm{n}(L_{0}),
\end{align*}
transfers the result from $L_{0}$ to $L_{0}/D$.
\end{proof}

\subsection{Completion of the proof of the main theorem}

\begin{proof}[Completion of the proof of Theorem~\ref{thm:semisimple-main}]
Let
\begin{align*}
 S=S_{1}\times\cdots\times S_{m}
\end{align*}
be the simply connected covering group of $G$, and write
\begin{align*}
 G=S/\Gamma,
 \qquad
 \Gamma\subseteq Z(S).
\end{align*}
Use the normal series from Lemma
\ref{lem:central-lattice-series}.  Each quotient
$G_{j}/G_{j-1}\simeq S_{j}/D_{j}$ is a simple global form.  If its
Lie algebra is compact, both constants equal one and its noncompact
dimension is zero.  For every noncompact quotient, Theorem
\ref{thm:simple-global-forms} applies.  Repeated use of Theorem
\ref{thm:weighted-normal-extension}, followed by the dimension identity
in Lemma~\ref{lem:central-lattice-series}, gives that
$$\mathsf{Y}_{p,q}(G)\leq
 \prod_{j=1}^{m}C_{p,q,r}^{\mathrm{n}(S_{j}/D_{j})}=C_{p,q,r}^{\mathrm{n}(G)},$$
and
$$\mathsf{R}_{p,q}(G)\geq
 \prod_{j=1}^{m}C_{p,q,r}^{\mathrm{n}(S_{j}/D_{j})}=C_{p,q,r}^{\mathrm{n}(G)}.$$
A maximal compact subgroup of $G$ has codimension $\mathrm{n}(G)$.
Lemmas~\ref{lem:tubular-contraction} and
\ref{lem:motion-group-constants} give the opposite inequalities and
hence equality in the two interior ranges.

Every connected semisimple group is unimodular.  The forward boundary
constant is one by ordinary Young's inequality, and the approximate
identity and $L^{p}$--$L^{p'}$ pairing arguments from Section
\ref{sec:proof-main} prove sharpness at every boundary point.
\end{proof}

\section{Connected solvable and arbitrary connected Lie groups}
\label{sec:connected-lie-groups}

In this section we pass from the semisimple result to arbitrary
connected Lie groups.  The main additional ingredients are a
codimension-one induction for connected solvable groups and a weighted
tubular contraction which remains valid in the nonunimodular case.

\subsection{Noncompact dimension in connected extensions}

Recall that, for a connected Lie group $L$,
\begin{align*}
 \mathrm{n}(L)
 =
 \dim(L)
 -
 \max\{
 \dim(C):
 C\subseteq L\text{ is a compact subgroup}
 \}.
\end{align*}

\begin{lemma}\label{lem:connected-exact-n-additivity}
Let
\begin{align*}
 1\longrightarrow N\longrightarrow L
 \longrightarrow Q\longrightarrow1
\end{align*}
be an exact sequence of connected Lie groups.  Then
\begin{align*}
 \mathrm{n}(L)
 =
 \mathrm{n}(N)+\mathrm{n}(Q).
\end{align*}
\end{lemma}

Lemma~\ref{lem:connected-exact-n-additivity} is
\cite[Proposition~2.12\,(1)]{JTZ2023}.

\subsection{Connected solvable global forms}

The following structural fact allows an induction which does not
require simple connectedness or complete solvability.

\begin{lemma}\label{lem:solvable-codimension-one}
Let $S$ be a connected solvable Lie group with
$\dim(S)\geq1$.  Then there is a connected closed normal subgroup
$N\triangleleft S$ such that
\begin{align*}
 \dim(S/N)=1.
\end{align*}
Consequently,
\begin{align*}
 S/N\simeq\mathbb{R}
 \qquad\text{or}\qquad
 S/N\simeq\mathbb{T}.
\end{align*}
\end{lemma}

\begin{proof}
Let
\begin{align*}
 S_{1}=\overline{[S,S]}.
\end{align*}
The subgroup $S_{1}$ is connected, closed, and normal.  Since $S$ is
nontrivial and solvable, $S_{1}\neq S$; see
\cite[Chapter~I, Section~3, Theorem~3.1(ii)]{OV1994}.  Hence
\begin{align*}
 A=S/S_{1}
\end{align*}
is a nontrivial connected abelian Lie group, and therefore
\begin{align*}
 A\simeq\mathbb{R}^{a}\times\mathbb{T}^{b}
\end{align*}
for some $a,b\geq0$ with $a+b\geq1$.  If $a\geq1$, let $A_{1}$ be
the kernel of a coordinate projection $A\to\mathbb{R}$.  If $a=0$,
let $A_{1}$ be the kernel of a primitive coordinate character
$A\to\mathbb{T}$.  In both cases $A_{1}$ is connected, closed, and
of codimension one.  If $\pi:S\to A$ is the quotient map, let
\begin{align*}
 N=\pi^{-1}(A_{1}).
\end{align*}
Then $N$ is closed and normal.  It is connected because both
$S_{1}$ and $N/S_{1}\simeq A_{1}$ are connected: more explicitly,
\begin{align*}
 1\longrightarrow S_{1}\longrightarrow N\longrightarrow A_{1}
 \longrightarrow1
\end{align*}
is a locally trivial Lie-group fibration with connected fiber and
connected base.  Finally,
$S/N\simeq A/A_{1}$ is $\mathbb{R}$ in the first case and
$\mathbb{T}$ in the second.
\end{proof}

\begin{lemma}\label{lem:one-dimensional-global-constants}
In the interior forward range,
\begin{align*}
 \mathsf{Y}_{p,q}(\mathbb{R})
 =
 C_{p,q,r},
 \qquad
 \mathsf{Y}_{p,q}(\mathbb{T})
 =
 1.
\end{align*}
In the reverse range,
\begin{align*}
 \mathsf{R}_{p,q}(\mathbb{R})
 =
 C_{p,q,r},
 \qquad
 \mathsf{R}_{p,q}(\mathbb{T})
 =
 1.
\end{align*}
Here Haar measure on $\mathbb{T}$ is normalized to have mass one.
\end{lemma}

\begin{proof}
The assertions on $\mathbb{R}$ are the one-dimensional cases of
Theorem~\ref{thm:euclidean-young}.  On the compact probability group
$\mathbb{T}$, the universal Young and reverse Young inequalities
give the constants one, and equality is obtained by constant
functions.
\end{proof}

\subsection{Weighted tubular contraction}

The contraction in Lemma~\ref{lem:tubular-contraction} was stated for
unimodular groups.  We now record the weighted form needed for
arbitrary connected Lie groups.

\begin{lemma}\label{lem:weighted-tubular-contraction}
Let $L$ be a connected Lie group, let $C\subseteq L$ be a maximal
compact subgroup, and choose an $\operatorname{Ad}(C)$-invariant
decomposition
\begin{align*}
 \mathfrak{l}
 =
 \mathfrak{c}\oplus\mathfrak{v}.
\end{align*}
Equip $\mathfrak{v}$ with an $\operatorname{Ad}(C)$-invariant inner
product and let $dX$ denote its Lebesgue measure.
Let
\begin{align*}
 d=\dim(\mathfrak{v})=\mathrm{n}(L)
\end{align*}
and let
\begin{align*}
 L_{0}=C\ltimes\mathfrak{v}
\end{align*}
be the corresponding motion group.  Then
\begin{align*}
 \mathsf{Y}_{p,q}(L)
 \geq
 \mathsf{Y}_{p,q}(L_{0})
\end{align*}
in the interior forward range, and
\begin{align*}
 \mathsf{R}_{p,q}(L)
 \leq
 \mathsf{R}_{p,q}(L_{0})
\end{align*}
in the reverse range.
\end{lemma}

\begin{proof}
Normalize Haar measure on $C$ by
\begin{align*}
 \int_{C}dc=1.
\end{align*}
The tubular-neighborhood theorem gives a neighborhood $U$ of zero
in $\mathfrak{v}$ such that
\begin{align*}
 \Theta:C\times U\longrightarrow L,
 \qquad
 \Theta(c,X)=c\exp(X),
\end{align*}
is a diffeomorphism onto a neighborhood of $C$.  Rescale $dX$ and
left Haar measure $dg$ so that
\begin{align*}
 \Theta^{*}(dg) =J(X)\,dc\,dX, \qquad J(0)=1,
\end{align*}
where $J$ is smooth and strictly positive.

For $\varepsilon>0$, let
\begin{align*}
 \Theta_{\varepsilon}(c,X)
 =
 c\exp(\varepsilon X).
\end{align*}
On every fixed compact subset of $C\times\mathfrak{v}$,
$\Theta_{\varepsilon}$ is injective for all sufficiently small
$\varepsilon$, and
\begin{align}
 \Theta_{\varepsilon}^{*}(dg)
 =
 \varepsilon^{d}J(\varepsilon X)\,dc\,dX.
 \label{eq:weighted-tubular-scaled-density}
\end{align}

Let
\begin{align*}
 \ell
 =
 d(\log\Delta_{L})_{e}.
\end{align*}
Since every continuous homomorphism from the compact group $C$ to
$\mathbb{R}_{>0}$ is trivial,
\begin{align*}
 \Delta_{L}|_{C}=1.
\end{align*}
Consequently,
\begin{align*}
 \delta_{\varepsilon}(c,X):=
 \Delta_{L}\left(\Theta_{\varepsilon}(c,X)\right)= \exp\left(\varepsilon\ell(X)\right).
\end{align*}
It follows that
\begin{align}
 \delta_{\varepsilon}^{\frac{1}{p'}}
 \longrightarrow1
 \label{eq:weighted-tubular-modular-limit}
\end{align}
in $C^{\infty}$ on compact subsets.  This remains true in the
reverse range, where $p'<0$.

Pull the group multiplication and inversion of $L$ back through
$\Theta_{\varepsilon}$, and denote them by
\begin{align*}
 *_{\varepsilon}
 \qquad\text{and}\qquad
 {}^{-1_{\varepsilon}}.
\end{align*}
The Baker--Campbell--Hausdorff formula gives
\begin{align}
 (c,X)*_{\varepsilon}(c',Y)
 \longrightarrow
 \left(
 cc',
 \operatorname{Ad}(c'^{-1})X+Y
 \right)
 \label{eq:weighted-tubular-product-limit}
\end{align}
in $C^{\infty}$ on compact subsets, together with the analogous
convergence for inversion.  The limiting law is Haar-preservingly
isomorphic to the standard motion group law on
$C\ltimes\mathfrak{v}$.

Take
\begin{align*}
 F,D\in C_{c}(L_{0}),
\end{align*}
and assume additionally that $F,D\geq0$ in the reverse range.
For sufficiently small $\varepsilon$, define
\begin{align*}
 f_{\varepsilon}\left(\Theta_{\varepsilon}(c,X)\right)=\varepsilon^{-\frac{d}{p}}F(c,X),\qquad
 g_{\varepsilon}\left(\Theta_{\varepsilon}(c,X)\right)=\varepsilon^{-\frac{d}{q}}D(c,X),
\end{align*}
and let both functions vanish outside the tubular neighborhood.  Let
\begin{align*}
 dm_{\varepsilon}(c,X)
 =
 J(\varepsilon X)\,dc\,dX.
\end{align*}
Then
$$\|f_{\varepsilon}\|_{L^{p}(L)}=\|F\|_{L^{p}(m_{\varepsilon})}\longrightarrow \|F\|_{L^{p}(L_{0})},$$
and
$$ \|g_{\varepsilon}\|_{L^{q}(L)}=\|D\|_{L^{q}(m_{\varepsilon})}\longrightarrow \|D\|_{L^{q}(L_{0})}.$$

For $z=(c,Z)$, let
\begin{align}
 H_{\varepsilon}(z)
 =
 \varepsilon^{\frac{d}{r}}
 \left[
 f_{\varepsilon}*
 \left(
 g_{\varepsilon}\Delta_{L}^{\frac{1}{p'}}
 \right)
 \right]
 \left(\Theta_{\varepsilon}(z)\right).
 \label{eq:weighted-tubular-output}
\end{align}
The exponent identity
\begin{align*}
 \frac{d}{r}+d-\frac{d}{p}-\frac{d}{q}=0
\end{align*}
gives the exact pulled-back formula
\begin{align}
 H_{\varepsilon}
 =
 F*_{\varepsilon}
 \left(
 D\delta_{\varepsilon}^{\frac{1}{p'}}
 \right),
 \label{eq:weighted-tubular-pulled-convolution}
\end{align}
where the convolution on the right uses the measure
$m_{\varepsilon}$.  Explicitly,
\begin{align*}
 H_{\varepsilon}(z)
 ={}
 \int_{C}\int_{\mathfrak{v}}
 F(c',Y)
 D\left(
 (c',Y)^{-1_{\varepsilon}}*_{\varepsilon}z
 \right)
 \times
 \delta_{\varepsilon}
 \left(
 (c',Y)^{-1_{\varepsilon}}*_{\varepsilon}z
 \right)^{\frac{1}{p'}}
 J(\varepsilon Y)\,dY\,dc'.
\end{align*}

Let $K_{1}$ and $K_{2}$ contain the $\mathfrak{v}$-projections of the
supports of $F$ and $D$.  Uniform convergence of multiplication and
inversion on compact sets gives a compact
$K_{3}\subset\mathfrak{v}$ and $\varepsilon_{0}>0$ such that all
$*_{\varepsilon}$-products relevant to
\eqref{eq:weighted-tubular-pulled-convolution} lie in
$C\times K_{3}$ when $0<\varepsilon\leq\varepsilon_{0}$.  Decreasing
$\varepsilon_{0}$ if necessary, assume $\varepsilon K_{3}\subset U$.
Thus the weighted convolution in
\eqref{eq:weighted-tubular-output} is supported inside
$\Theta_{\varepsilon}(C\times K_{3})$, and its global $L^{r}$ norm is
entirely represented by the pulled-back formula.  Equations
\eqref{eq:weighted-tubular-modular-limit} and
\eqref{eq:weighted-tubular-product-limit} therefore imply
\begin{align*}
 H_{\varepsilon} \longrightarrow F*_{L_{0}}D
\end{align*}
uniformly on a fixed compact set.  Hence, for every $0<r<\infty$,
\begin{align*}
 \|H_{\varepsilon}\|_{L^{r}(m_{\varepsilon})}
 \longrightarrow
 \|F*_{L_{0}}D\|_{L^{r}(L_{0})}.
\end{align*}
For $r=\infty$, the same conclusion follows directly from uniform
convergence.

By \eqref{eq:weighted-tubular-scaled-density} and
\eqref{eq:weighted-tubular-output},
\begin{align*}
 \left\|f_{\varepsilon}*\left( g_{\varepsilon}\Delta_{L}^{\frac{1}{p'}}\right)\right\|_{L^{r}(L)}
 =\|H_{\varepsilon}\|_{L^{r}(m_{\varepsilon})}.
\end{align*}
Thus the weighted Young quotient of
$(f_{\varepsilon},g_{\varepsilon})$ converges to the ordinary Young
quotient of $(F,D)$ on $L_{0}$.  Taking the supremum gives the forward
assertion of Lemma~\ref{lem:weighted-tubular-contraction}, while taking
the infimum over nonzero nonnegative pairs gives its reverse assertion.

Compactly supported functions suffice for the forward supremum by
ordinary $L^{p}$-approximation.  By
Lemma~\ref{lem:motion-group-constants}, the opposite motion-group
constants are realized by lifts of nonnegative radial Euclidean
Gaussian extremizers.  In the reverse range, truncate those
Gaussians by increasing balls.  The two input powers and the
convolution output power then converge monotonically, so their Young
quotients converge to the Gaussian quotient.  Hence restricting the
preceding contraction argument to compactly supported pairs does not
change the sharp constant.
\end{proof}

\begin{corollary}\label{cor:weighted-local-sharpness}
Let $L$ be a connected Lie group.  Then
\begin{align*}
 \mathsf{Y}_{p,q}(L)
 \geq
 C_{p,q,r}^{\mathrm{n}(L)}
\end{align*}
in the interior forward range and
\begin{align*}
 \mathsf{R}_{p,q}(L)
 \leq
 C_{p,q,r}^{\mathrm{n}(L)}
\end{align*}
in the reverse range.
\end{corollary}

\begin{proof}
By Lemma~\ref{lem:weighted-tubular-contraction}, it is enough to
compute the constants on the motion group
\begin{align*}
 C\ltimes\mathfrak{v}.
\end{align*}
Lemma~\ref{lem:motion-group-constants} gives
\begin{align*}
 \mathsf{Y}_{p,q}(C\ltimes\mathfrak{v})
 =
 \mathsf{R}_{p,q}(C\ltimes\mathfrak{v})
 =
 C_{p,q,r}^{\dim(\mathfrak{v})}.
\end{align*}
Since
\begin{align*}
 \dim(\mathfrak{v})=\mathrm{n}(L),
\end{align*}
the result follows.
\end{proof}

\subsection{Sharp constants on connected solvable Lie groups}

\begin{theorem}\label{thm:connected-solvable-sharp}
Let $S$ be a connected solvable Lie group.  In the interior forward
range,
\begin{align*}
 \mathsf{Y}_{p,q}(S)
 =
 C_{p,q,r}^{\mathrm{n}(S)}.
\end{align*}
In the reverse range,
\begin{align*}
 \mathsf{R}_{p,q}(S)
 =
 C_{p,q,r}^{\mathrm{n}(S)}.
\end{align*}
On the forward boundary the optimal weighted constant is one.
\end{theorem}

\begin{proof}
We first treat the two interior ranges by induction on $\dim(S)$.
The zero-dimensional case is trivial.  If $\dim(S)=1$, then
\begin{align*}
 S\simeq\mathbb{R}
 \qquad\text{or}\qquad
 S\simeq\mathbb{T},
\end{align*}
and the result is Lemma~\ref{lem:one-dimensional-global-constants}.

Suppose that $\dim(S)\geq2$, and assume the result for all connected
solvable Lie groups of smaller dimension.  Choose the connected closed
normal subgroup $N$ from
Lemma~\ref{lem:solvable-codimension-one}, and let
\begin{align*}
 Q=S/N.
\end{align*}
Theorem~\ref{thm:weighted-normal-extension}, the induction
hypothesis, and Lemma~\ref{lem:one-dimensional-global-constants} give
\begin{align*}
 \mathsf{Y}_{p,q}(S)
 \leq\mathsf{Y}_{p,q}(N)\mathsf{Y}_{p,q}(Q)
=
 C_{p,q,r}^{\mathrm{n}(N)+\mathrm{n}(Q)}
 =
 C_{p,q,r}^{\mathrm{n}(S)}
\end{align*}
in the interior forward range, where the last equality follows from
Lemma~\ref{lem:connected-exact-n-additivity}.  The same argument in
the reverse range gives
\begin{align*}
 \mathsf{R}_{p,q}(S)
 \geq\mathsf{R}_{p,q}(N)\mathsf{R}_{p,q}(Q)
 =
 C_{p,q,r}^{\mathrm{n}(N)+\mathrm{n}(Q)}
 =
 C_{p,q,r}^{\mathrm{n}(S)}.
\end{align*}
Corollary~\ref{cor:weighted-local-sharpness} supplies the opposite
inequalities, proving both assertions of
Theorem~\ref{thm:connected-solvable-sharp}.

On the forward boundary,
\begin{align*}
 C_{p,q,r}=1.
\end{align*}
The universal weighted Young inequality gives an upper bound of one.
Choose a nonnegative normalized two-sided $C_{c}$ approximate
identity $(u_{j})$ with
\begin{align*}
 \|u_{j}\|_{L^{1}(S)}=1
\end{align*}
and supports shrinking to the identity.  If $p=1$, the convergence
$u_{j}*g\to g$ gives sharpness in every finite $L^{q}$ space; for
$q=\infty$ one fixes a nonzero function in $C_{c}(S)$ and uses
uniform convergence, which follows from uniform continuity under
translations.  If $q=1$, use $ g_{j}= u_{j}\Delta_{S}^{-\frac{1}{p'}}.$
Then
\begin{align*}
 \|g_{j}\|_{L^{1}(S)}
 \longrightarrow1
\end{align*}
and
\begin{align*}
 f*
 \left(
 g_{j}\Delta_{S}^{\frac{1}{p'}}
 \right)
 =
 f*u_{j}
 \longrightarrow f
\end{align*}
in $L^{p}(S)$ when $p<\infty$; for $p=\infty$ one again fixes a
nonzero function in $C_{c}(S)$ and uses the right-convolution half of
the same two-sided approximate identity and uniform continuity.

It remains to consider $r=\infty$, $q=p'$, and $1<p<\infty$.  Define
\begin{align*}
 (Jg)(y)
 =
 g(y^{-1})\Delta_{S}(y^{-1})^{\frac{1}{p'}}.
\end{align*}
The inversion formula gives
\begin{align*}
 \|Jg\|_{L^{p'}(S)}
 =
 \|g\|_{L^{p'}(S)},
\end{align*}
and the modular identity gives $J^{2}=I$.  Thus $J$ is a surjective
isometry of $L^{p'}(S)$.  Moreover,
\begin{align*}
 \mathcal{T}_{S}(f,g)(e)
 =
 \int_{S}f(y)(Jg)(y)\,dy.
\end{align*}
Choose $Jg$ to be a H\"older norming function for $f$.  This proves
the lower bound one at the remaining endpoint.  Hence every forward
boundary constant is one.
\end{proof}

\subsection{The radical reduction}

For a connected Lie group $G$, let
\begin{align*}
 \operatorname{Rad}(G)
\end{align*}
denote its solvable radical, that is, its largest connected closed
solvable normal subgroup.

\begin{theorem}\label{thm:all-connected-lie-groups}
Let $G$ be a connected Lie group.  In the interior forward range,
\begin{align*}
 \mathsf{Y}_{p,q}(G)
 =
 C_{p,q,r}^{\mathrm{n}(G)}.
\end{align*}
In the reverse range,
\begin{align*}
 \mathsf{R}_{p,q}(G)
 =
 C_{p,q,r}^{\mathrm{n}(G)}.
\end{align*}
Every forward boundary constant equals one.
\end{theorem}

\begin{proof}
Let
\begin{align*}
 R=\operatorname{Rad}(G),
 \qquad
 G_{\mathrm{ss}}=G/R.
\end{align*}
Then $R$ is a connected solvable Lie group and $G_{\mathrm{ss}}$
is a connected semisimple Lie group.  No restriction on the center of
$G_{\mathrm{ss}}$ is required.  By
Lemma~\ref{lem:connected-exact-n-additivity},
\begin{align}
 \mathrm{n}(G)
 =
 \mathrm{n}(R)+\mathrm{n}(G_{\mathrm{ss}}).
 \label{eq:radical-n-additivity}
\end{align}

Theorem~\ref{thm:connected-solvable-sharp} and
Theorem~\ref{thm:semisimple-main} give
\begin{align*}
 \mathsf{Y}_{p,q}(R)
 &=
 C_{p,q,r}^{\mathrm{n}(R)},&
 \mathsf{Y}_{p,q}(G_{\mathrm{ss}})
 &=
 C_{p,q,r}^{\mathrm{n}(G_{\mathrm{ss}})}
\end{align*}
in the interior forward range.  Applying
Theorem~\ref{thm:weighted-normal-extension} to
\begin{align*}
 1\longrightarrow R\longrightarrow G
 \longrightarrow G_{\mathrm{ss}}\longrightarrow1
\end{align*}
and using \eqref{eq:radical-n-additivity}, we obtain
\begin{align*}
 \mathsf{Y}_{p,q}(G)
 \leq
 C_{p,q,r}^{\mathrm{n}(G)}.
\end{align*}
Similarly,
\begin{align*}
 \mathsf{R}_{p,q}(G)
 \geq
 C_{p,q,r}^{\mathrm{n}(G)}
\end{align*}
in the reverse range.  Corollary
\ref{cor:weighted-local-sharpness} gives the opposite inequalities.
This proves both assertions of
Theorem~\ref{thm:all-connected-lie-groups}.

On the forward boundary the universal weighted Young inequality gives
the upper bound one, and the approximate-identity and weighted
pairing arguments from the proof of
Theorem~\ref{thm:connected-solvable-sharp} give sharpness.
\end{proof}

\begin{remark}
\label{rem:weight-essential-nonunimodular}
The modular weight in Theorems
\ref{thm:connected-solvable-sharp} and
\ref{thm:all-connected-lie-groups} is essential.  If $G$ is
nonunimodular, the corresponding unweighted forward constant is
generally infinite in the interior range, while the unweighted
reverse constant is zero.  Thus the ordinary convolution formulation
is recovered without loss precisely in the unimodular case.
\end{remark}

\section{Second countable locally compact groups}
\label{sec:locally-compact-groups}

In this section we pass from connected Lie groups to arbitrary second
countable locally compact groups.  No amenability, property
$\left(T\right)$, Haagerup property, or proper-action hypothesis is
used.

We continue to write
\begin{align*}
 \mathcal{T}_{L}(f,g)
 =
 f*\left(g\Delta_{L}^{\frac{1}{p'}}\right)
\end{align*}
and use the constants
$\mathsf{Y}_{p,q}(L)$ and $\mathsf{R}_{p,q}(L)$ defined in
\eqref{eq:weighted-forward-constant} and
\eqref{eq:weighted-reverse-constant}.

\subsection{The universal constant-one inequalities}

We first record the weighted Young and reverse Young inequalities
with constant one.  This also supplies the totally disconnected base
case used below.

\begin{lemma}\label{lem:universal-weighted-young}
Let $L$ be a second countable locally compact group.
If $1\leq p,q,r\leq\infty$ and
\begin{align*}
 \frac{1}{p}+\frac{1}{q}
 =
 1+\frac{1}{r},
\end{align*}
then
\begin{align*}
 \left\|
 f*\left(g\Delta_{L}^{\frac{1}{p'}}\right)
 \right\|_{L^{r}(L)}
 \leq
 \|f\|_{L^{p}(L)}
 \|g\|_{L^{q}(L)}.
\end{align*}
If $0<p,q,r<1$ satisfy the same relation and $f,g\geq0$, then
\begin{align*}
 \left\|
 f*\left(g\Delta_{L}^{\frac{1}{p'}}\right)
 \right\|_{L^{r}(L)}
 \geq
 \|f\|_{L^{p}(L)}
 \|g\|_{L^{q}(L)}.
\end{align*}
\end{lemma}

\begin{proof}
In the forward range we may replace the inputs by their absolute
values.  By homogeneity, it is enough to assume
\begin{align*}
 \|f\|_{L^{p}(L)}
 =
 \|g\|_{L^{q}(L)}
 =
 1.
\end{align*}
In the interior forward range, fix $x\in L$, put $z=y^{-1}x$, and use
the factorization
\begin{align}
 f(y)g(z)\Delta_{L}(z)^{\frac{1}{p'}}=
 f(y)^{\frac{p}{q'}}
 \left(
 g(z)^{\frac{q}{p'}}
 \Delta_{L}(z)^{\frac{1}{p'}}
 \right)
 \left(
 f(y)^{p}g(z)^{q}
 \right)^{\frac{1}{r}}.
 \label{eq:universal-holder-factorization}
\end{align}
The exponent relation gives
\begin{align*}
 \frac{1}{q'}+\frac{1}{p'}+\frac{1}{r}=1.
\end{align*}
Moreover, the change of variables $y=xz^{-1}$ gives
\begin{align*}
 dy=\Delta_{L}(z)^{-1}\,dz,
\end{align*}
and hence
\begin{align*}
 \int_{L}
 \left(
 g(y^{-1}x)^{\frac{q}{p'}}
 \Delta_{L}(y^{-1}x)^{\frac{1}{p'}}
 \right)^{p'}dy
 =
 \int_{L}g(z)^{q}\Delta_{L}(z)
 \Delta_{L}(z)^{-1}\,dz
 =1.
\end{align*}

Ordinary H\"older applied to
\eqref{eq:universal-holder-factorization} gives
\begin{align*}
 \mathcal{T}_{L}(f,g)(x)^{r}
 \leq
 \int_{L}
 f(y)^{p}g(y^{-1}x)^{q}\,dy.
\end{align*}
Integrating in $x$ and using Tonelli's theorem gives
\begin{align*}
 \|\mathcal{T}_{L}(f,g)\|_{L^{r}(L)}^{r}
 \leq\int_{L}\int_{L}f(y)^{p}g(y^{-1}x)^{q}\,dy\,dx
 =\|f\|_{L^{p}(L)}^{p}\|g\|_{L^{q}(L)}^{q}
 =1.
\end{align*}

At the forward endpoints the same conclusion follows directly.  If
$p=1$, then $r=q$ and Minkowski's inequality gives
\begin{align*}
 \|f*g\|_{L^{q}(L)}
 \leq
 \|f\|_{L^{1}(L)}\|g\|_{L^{q}(L)}.
\end{align*}
If $q=1$, then $r=p$.  Writing $z=y^{-1}x$ and using
\begin{align*}
 dy=\Delta_{L}(z)^{-1}\,dz,
\end{align*}
one obtains
\begin{align*}
 \mathcal{T}_{L}(f,g)(x)
 =
 \int_{L}f(xz^{-1})g(z)
 \Delta_{L}(z)^{-\frac{1}{p}}\,dz.
\end{align*}
Since
\begin{align*}
 \|f(\,\cdot\,z^{-1})\|_{L^{p}(L)}
 =
 \Delta_{L}(z)^{\frac{1}{p}}
 \|f\|_{L^{p}(L)},
\end{align*}
Minkowski's inequality gives the required
$L^{p}\times L^{1}\to L^{p}$ estimate.  Finally, if $r=\infty$ and
$q=p'$, then for every $x\in L$,
\begin{align*}
 &\left\|
 y\longmapsto
 g(y^{-1}x)
 \Delta_{L}(y^{-1}x)^{\frac{1}{p'}}
 \right\|_{L^{p'}(L)}
 =
 \|g\|_{L^{p'}(L)},
\end{align*}
and H\"older's inequality gives the forward assertion of
Lemma~\ref{lem:universal-weighted-young}.

We now treat the reverse range.  Here $p',q'<0$, and
\begin{align*}
 \frac{1}{q'}+\frac{1}{p'}+\frac{1}{r}=1.
\end{align*}
We use the following mixed reverse H\"older inequality.  If
\begin{align*}
 a<0,
 \qquad
 b<0,
 \qquad
 0<c<1,
 \qquad
 \frac{1}{a}+\frac{1}{b}+\frac{1}{c}=1,
\end{align*}
and $U,V,W$ are strictly positive on a measurable set $E$, then
\begin{align}
 \int_{E}UVW
 \geq
 \left(\int_{E}U^{a}\right)^{\frac{1}{a}}
 \left(\int_{E}V^{b}\right)^{\frac{1}{b}}
 \left(\int_{E}W^{c}\right)^{\frac{1}{c}},
 \label{eq:universal-mixed-reverse-holder}
\end{align}
whenever the quantities are finite and nonzero.  Indeed, ordinary
H\"older with exponents
\begin{align*}
 \frac{1}{c},
 \qquad
 -\frac{a}{c},
 \qquad
 -\frac{b}{c}
\end{align*}
applied to
\begin{align*}
 W^{c}=(UVW)^{c}U^{-c}V^{-c}
\end{align*}
gives \eqref{eq:universal-mixed-reverse-holder}.

Fix $x\in L$ and let
\begin{align*}
 E_{x}
 =
 \{y\in L:f(y)>0,\ g(y^{-1}x)>0\}.
\end{align*}
Since the Haar measure is $\sigma$-finite, choose finite-measure
Borel sets $K_{n}\uparrow L$ and let
\begin{align*}
 E_{x,n}={}
 \left\{
 y\in E_{x}\cap K_{n}:
 \frac{1}{n}\leq f(y)\leq n,
 \ \frac{1}{n}\leq g(y^{-1}x)\leq n,
 \right.
 \left.
 \frac{1}{n}\leq\Delta_{L}(y^{-1}x)\leq n
 \right\}.
\end{align*}
The sets $E_{x,n}$ increase to $E_{x}$ up to a null set.  On a set
$E_{x,n}$ of positive measure, put $z=y^{-1}x$ and apply
\eqref{eq:universal-mixed-reverse-holder} with
\begin{align*}
 a&=q',
 &U(y)&=f(y)^{\frac{p}{q'}},\\
 b&=p',
 &V(y)&=g(z)^{\frac{q}{p'}}
 \Delta_{L}(z)^{\frac{1}{p'}},\\
 c&=r,
 &W(y)&=\left(f(y)^{p}g(z)^{q}\right)^{\frac{1}{r}}.
\end{align*}
This gives
\begin{align}
 \int_{E_{x,n}}f(y)g(y^{-1}x) \Delta_{L}(y^{-1}x)^{\frac{1}{p'}}\,dy
 \geq
 A_{x,n}^{\frac{1}{q'}}
 B_{x,n}^{\frac{1}{p'}}
 C_{x,n}^{\frac{1}{r}},
 \label{eq:universal-reverse-truncated}
\end{align}
where
\begin{align*}
 A_{x,n}
 &=
 \int_{E_{x,n}}f(y)^{p}\,dy,\\
 B_{x,n}
 &=
 \int_{E_{x,n}}g(y^{-1}x)^{q}
 \Delta_{L}(y^{-1}x)\,dy,\\
 C_{x,n}
 &=
 \int_{E_{x,n}}f(y)^{p}g(y^{-1}x)^{q}\,dy.
\end{align*}
The substitution $z=y^{-1}x$ has
\begin{align*}
 dy=\Delta_{L}(z)^{-1}\,dz.
\end{align*}
Consequently,
\begin{align*}
 0<A_{x,n}\leq1,
 \qquad
 0<B_{x,n}\leq1.
\end{align*}
Because $1/q'<0$ and $1/p'<0$, the first two factors on the
right-hand side of \eqref{eq:universal-reverse-truncated} have
product at least one.  Sets of measure zero contribute nothing.
Therefore
\begin{align*}
 \mathcal{T}_{L}(f,g)(x)
 \geq
 C_{x,n}^{\frac{1}{r}}.
\end{align*}
Letting $n\to\infty$ and using monotone convergence yields
\begin{align}
 \mathcal{T}_{L}(f,g)(x)^{r}
 \geq
 \int_{L}f(y)^{p}g(y^{-1}x)^{q}\,dy.
 \label{eq:universal-reverse-pointwise}
\end{align}
The inequality is understood in the extended sense.  Integrating
\eqref{eq:universal-reverse-pointwise} and applying Tonelli's theorem
gives
\begin{align*}
 \|\mathcal{T}_{L}(f,g)\|_{L^{r}(L)}^{r}\geq\int_{L}\int_{L} f(y)^{p}g(y^{-1}x)^{q}\,dy\,dx
 =\|f\|_{L^{p}(L)}^{p}\|g\|_{L^{q}(L)}^{q}
 =1.
\end{align*}
This proves the reverse assertion of
Lemma~\ref{lem:universal-weighted-young}; rescaling proves
the assertion for arbitrary nonnegative inputs.
\end{proof}

\subsection{Noncompact Lie dimension}

We recall the noncompact Lie dimension of a locally compact group.
By the Gleason--Yamabe theorem \cite{Gle1952,Yam1953}, there are an open subgroup
$L'\subseteq L$ and a compact normal subgroup $C\triangleleft L'$
such that $L'/C$ is a Lie group.

\begin{definition}\label{def:noncompact-lie-dimension}
Let $L$ be a second countable locally compact group.  Choose $L'$ and
$C$ as above and define
\begin{align*}
 \mathrm{n}(L)
 =
 \dim(L'/C)
 -
 \max
 \left\{
 \dim(K):
 K\subseteq L'/C
 \text{ is a compact subgroup}
 \right\}.
\end{align*}
\end{definition}

The following structural facts are
\cite[Proposition~2.8 and Corollaries~2.9--2.10]{JTZ2023}.

\begin{lemma}\label{lem:noncompact-dimension-invariance}
The number in Definition~\ref{def:noncompact-lie-dimension} is independent of the
choice of $L'$ and $C$.  Moreover:
\begin{enumerate}
 \item\label{item:n-open-invariance} if $H\subseteq L$ is open, then
 \begin{align*}
  \mathrm{n}(H)=\mathrm{n}(L);
 \end{align*}
 \item\label{item:n-compact-kernel-invariance} if $C\triangleleft L$ is compact, then
 \begin{align*}
  \mathrm{n}(L/C)=\mathrm{n}(L).
 \end{align*}
\end{enumerate}
\end{lemma}

\begin{remark}
\label{rem:no-general-n-additivity}
The noncompact Lie dimension is not additive along arbitrary locally
compact extensions.  For example,
\begin{align*}
 1\longrightarrow\mathbb{Z}
 \longrightarrow\mathbb{R}
 \longrightarrow\mathbb{R}/\mathbb{Z}
 \longrightarrow1
\end{align*}
has
\begin{align*}
 \mathrm{n}(\mathbb{R})=1,
 \qquad
 \mathrm{n}(\mathbb{Z})
 =
 \mathrm{n}(\mathbb{R}/\mathbb{Z})
 =0.
\end{align*}
The proof below uses only
Lemma~\ref{lem:noncompact-dimension-invariance}\,(\ref{item:n-open-invariance}) and
Lemma~\ref{lem:noncompact-dimension-invariance}\,(\ref{item:n-compact-kernel-invariance}).
\end{remark}

\subsection{Totally disconnected and compact-kernel reductions}

\begin{lemma}\label{lem:tdlc-constants}
Let $D$ be a second countable totally disconnected locally compact
group.  Then
\begin{align*}
 \mathsf{Y}_{p,q}(D)=1
\end{align*}
in the interior forward range, and
\begin{align*}
 \mathsf{R}_{p,q}(D)=1
\end{align*}
in the reverse range.
\end{lemma}

By van Dantzig's theorem \cite{Dan1936}, $D$ contains a compact open
subgroup.  Hence the forward assertion is precisely the
compact-open-subgroup case of \cite[Section~1]{Nie1994}.  We prove
only the reverse assertion in the canonical modularly balanced form.
In the unimodular case, the constant-one reverse inequality is also
contained in \cite[Theorem~2.4]{Sat2023}.

\begin{proof}[Proof of the reverse assertion]
Let $U\subseteq D$ be a compact open subgroup.  Since the image of
$U$ under the continuous homomorphism
\begin{align*}
 \Delta_{D}:D\longrightarrow\mathbb{R}_{>0}
\end{align*}
is trivial,
\begin{align*}
 \Delta_{D}|_{U}=1.
\end{align*}
Let
\begin{align*}
 f
 =
 \mu_{D}(U)^{-\frac{1}{p}}\mathbf{1}_{U},
 \qquad
 g
 =
 \mu_{D}(U)^{-\frac{1}{q}}\mathbf{1}_{U}.
\end{align*}
Then
\begin{align*}
 \|f\|_{L^{p}(D)}
 =
 \|g\|_{L^{q}(D)}
 =
 1.
\end{align*}
Since $U$ is a subgroup,
\begin{align*}
 \mathbf{1}_{U}*\mathbf{1}_{U}
 =
 \mu_{D}(U)\mathbf{1}_{U},
\end{align*}
and therefore
\begin{align*}
 f*\left(g\Delta_{D}^{\frac{1}{p'}}\right)
 =
 \mu_{D}(U)^{-\frac{1}{r}}\mathbf{1}_{U}.
\end{align*}
Its $L^{r}$ norm equals one.  Thus
\begin{align*}
 \mathsf{R}_{p,q}(D)\leq1.
\end{align*}
The reverse inequality follows from
Lemma~\ref{lem:universal-weighted-young}.
\end{proof}

\begin{lemma}\label{lem:compact-normal-kernel}
Let $L$ be a second countable locally compact group and let
$C\triangleleft L$ be compact.  Then
\begin{align*}
 \mathsf{Y}_{p,q}(L)
 =
 \mathsf{Y}_{p,q}(L/C)
\end{align*}
in the interior forward range and
\begin{align*}
 \mathsf{R}_{p,q}(L)
 =
 \mathsf{R}_{p,q}(L/C)
\end{align*}
in the reverse range.
\end{lemma}

\begin{proof}
Normalize Haar measure on $C$ by
\begin{align*}
 \int_{C}dc=1
\end{align*}
and normalize Haar measure on $L/C$ so that Weil's formula holds.
Lemma~\ref{lem:universal-weighted-young}, applied to the compact
probability group $C$, and constant functions give
\begin{align*}
 \mathsf{Y}_{p,q}(C)
 =
 \mathsf{R}_{p,q}(C)
 =
 1.
\end{align*}
Theorem~\ref{thm:weighted-normal-extension}, applied to
\begin{align*}
 1\longrightarrow C\longrightarrow L
 \longrightarrow L/C\longrightarrow1,
\end{align*}
gives
\begin{align*}
 \mathsf{Y}_{p,q}(L)\leq \mathsf{Y}_{p,q}(L/C),\quad
 \mathsf{R}_{p,q}(L)\geq \mathsf{R}_{p,q}(L/C).
\end{align*}

For the opposite inequalities, let
\begin{align*}
 \pi:L\longrightarrow L/C
\end{align*}
be the quotient map.  Compact normality gives
\begin{align*}
 \Delta_{L}
 =
 \Delta_{L/C}\circ\pi.
\end{align*}
For functions $a,b$ on $L/C$, define
\begin{align*}
 \widetilde{a}=a\circ\pi,
 \qquad
 \widetilde{b}=b\circ\pi.
\end{align*}
Weil's formula gives
\begin{align*}
 \|\widetilde{a}\|_{L^{p}(L)}
 =
 \|a\|_{L^{p}(L/C)},
 \qquad
 \|\widetilde{b}\|_{L^{q}(L)}
 =
 \|b\|_{L^{q}(L/C)}.
\end{align*}
Furthermore,
\begin{align*}
 \widetilde{a}*\left( \widetilde{b}\Delta_{L}^{\frac{1}{p'}}\right)
 \qquad=\left[ a* \left( b\Delta_{L/C}^{\frac{1}{p'}} \right) \right]\circ\pi.
\end{align*}
Taking the corresponding suprema and infima proves both assertions of
Lemma~\ref{lem:compact-normal-kernel}.
\end{proof}

\begin{lemma}\label{lem:open-subgroup-tests}
Let $H\subseteq L$ be an open subgroup.  Then
\begin{align*}
 \mathsf{Y}_{p,q}(L)
 \geq
 \mathsf{Y}_{p,q}(H)
\end{align*}
and
\begin{align*}
 \mathsf{R}_{p,q}(L)
 \leq
 \mathsf{R}_{p,q}(H).
\end{align*}
\end{lemma}

\begin{proof}
Take Haar measure on $H$ to be the restriction of Haar measure on
$L$.  Then
\begin{align*}
 \Delta_{H}
 =
 \Delta_{L}|_{H}.
\end{align*}
Extend functions on $H$ by zero to $L$.  Their $L^{p}$ and $L^{q}$
norms do not change.  Since $H$ is a subgroup, the resulting weighted
convolution is supported in $H$ and agrees there with the weighted
convolution computed in $H$.  Taking the supremum and the infimum
gives the assertions.
\end{proof}

\subsection{Almost connected groups}

\begin{lemma}\label{lem:almost-connected-reduction}
Let $H$ be a second countable locally compact group such that
$H/H^{\circ}$ is compact.  There are a compact normal subgroup
$C\triangleleft H$ and a Lie group
\begin{align*}
 L=H/C
\end{align*}
such that $L/L^{\circ}$ is finite and
\begin{align*}
 L^{\circ}
 =
 H^{\circ}C/C
 \simeq
 H^{\circ}/(H^{\circ}\cap C).
\end{align*}
Moreover,
\begin{align*}
 \mathsf{Y}_{p,q}(H)
 =
 \mathsf{Y}_{p,q}(L^{\circ})
\end{align*}
in the interior forward range, and
\begin{align*}
 \mathsf{R}_{p,q}(H)
 =
 \mathsf{R}_{p,q}(L^{\circ}).
\end{align*}
in the reverse range.
Finally,
\begin{align*}
 \mathrm{n}(H)=\mathrm{n}(L^{\circ}).
\end{align*}
\end{lemma}

\begin{proof}
The Gleason--Yamabe theorem \cite{Gle1952,Yam1953} for almost connected
groups gives a
compact normal subgroup $C\triangleleft H$ such that $L=H/C$ is a Lie
group.  Let
\begin{align*}
 J=H^{\circ}C/C.
\end{align*}
Then $J$ is connected, so $J\subseteq L^{\circ}$.  On the other hand,
\begin{align*}
 L/J
 \simeq
 H/(H^{\circ}C)
\end{align*}
is compact and totally disconnected.  Since $L/J$ is a Lie group, it
is discrete and hence finite.  Thus $J$ is open and closed in $L$.
Because $J$ contains the identity and is both open and closed, the
connected set $L^{\circ}$ is contained in $J$.
Thus $J=L^{\circ}$, proving the quotient assertion in
Lemma~\ref{lem:almost-connected-reduction}, and $L/L^{\circ}$ is
finite.

Lemma~\ref{lem:compact-normal-kernel} gives
\begin{align*}
 \mathsf{Y}_{p,q}(H)=\mathsf{Y}_{p,q}(L),
 \qquad
 \mathsf{R}_{p,q}(H)=\mathsf{R}_{p,q}(L).
\end{align*}
Apply Theorem~\ref{thm:weighted-normal-extension} to
\begin{align*}
 1\longrightarrow L^{\circ}\longrightarrow L
 \longrightarrow L/L^{\circ}\longrightarrow1.
\end{align*}
The finite quotient has both constants equal to one by
Lemma~\ref{lem:tdlc-constants}.  Hence
\begin{align*}
 \mathsf{Y}_{p,q}(L)\leq\mathsf{Y}_{p,q}(L^{\circ}),\quad
 \mathsf{R}_{p,q}(L)\geq \mathsf{R}_{p,q}(L^{\circ}).
\end{align*}
Since $L^{\circ}$ is open in $L$,
Lemma~\ref{lem:open-subgroup-tests} gives the opposite inequalities.
This proves the forward and reverse assertions of
Lemma~\ref{lem:almost-connected-reduction}.

Finally, compact-normal invariance and open-subgroup invariance of the
noncompact Lie dimension give
\begin{align*}
 \mathrm{n}(H)
 =
 \mathrm{n}(L)
 =
 \mathrm{n}(L^{\circ}).
\end{align*}
\end{proof}

\begin{lemma}\label{lem:identity-component-dimension}
Let $L$ be a second countable locally compact group.  Then
\begin{align*}
 \mathrm{n}(L^{\circ})=\mathrm{n}(L).
\end{align*}
\end{lemma}

\begin{proof}
Let
\begin{align*}
 \pi:L\longrightarrow L/L^{\circ}.
\end{align*}
The quotient is totally disconnected.  Choose a compact open subgroup
$U\subseteq L/L^{\circ}$ and let
\begin{align*}
 H=\pi^{-1}(U).
\end{align*}
Then $H$ is open in $L$, contains $L^{\circ}$, and therefore
$H^{\circ}=L^{\circ}$.  Hence $H/H^{\circ}=H/L^{\circ}\simeq U$ is
compact.  Apply Lemma~\ref{lem:almost-connected-reduction}.  With its
notation,
\begin{align*}
 L_{0}^{\circ}
 \simeq
 L^{\circ}/(L^{\circ}\cap C),
\end{align*}
where $L_{0}=H/C$ is a Lie group.  Therefore
\begin{align*}
 \mathrm{n}(L)
 =\mathrm{n}(H)
 = \mathrm{n}(L_{0}^{\circ})
 =\mathrm{n}\left( L^{\circ}/(L^{\circ}\cap C) \right)
 = \mathrm{n}(L^{\circ}),
\end{align*}
using successively open-subgroup invariance and compact-normal
invariance.
\end{proof}

\subsection{The sharp theorem for locally compact groups}

We now use the connected Lie-group result proved in
Theorem~\ref{thm:all-connected-lie-groups}.

\begin{proof}[Proof of Theorem~\ref{thm:main}]
Let
\begin{align*}
 Q=L/L^{\circ}.
\end{align*}
Let $\pi:L\longrightarrow Q$ be the quotient map.
Then $Q$ is totally disconnected, and hence
\begin{align*}
 \mathsf{Y}_{p,q}(Q)
 =
 \mathsf{R}_{p,q}(Q)
 =
 1
\end{align*}
by Lemma~\ref{lem:tdlc-constants}.

By the Gleason--Yamabe theorem \cite{Gle1952,Yam1953}, the connected
locally compact group $L^{\circ}$ has a compact normal subgroup
$C_{0}$ such that $L^{\circ}/C_{0}$
is a connected Lie group.  Lemma~\ref{lem:compact-normal-kernel},
Theorem~\ref{thm:all-connected-lie-groups}, and
Lemma~\ref{lem:noncompact-dimension-invariance}\,(\ref{item:n-compact-kernel-invariance}) together with
Lemma~\ref{lem:identity-component-dimension} give
\begin{align*}
 \mathrm{n}(L^{\circ}/C_{0})
 =
 \mathrm{n}(L^{\circ})
 =
 \mathrm{n}(L)
\end{align*}
and therefore
\begin{align*}
 \mathsf{Y}_{p,q}(L^{\circ})= C_{p,q,r}^{\mathrm{n}(L)},\quad
 \mathsf{R}_{p,q}(L^{\circ})= C_{p,q,r}^{\mathrm{n}(L)}.
\end{align*}

Apply Theorem~\ref{thm:weighted-normal-extension} to
\begin{align*}
 1\longrightarrow L^{\circ}\longrightarrow L
 \longrightarrow Q\longrightarrow1.
\end{align*}
We obtain
\begin{align}
 \mathsf{Y}_{p,q}(L)
 \leq
 C_{p,q,r}^{\mathrm{n}(L)}
 \label{eq:all-lc-forward-upper}
\end{align}
and
\begin{align}
 \mathsf{R}_{p,q}(L)
 \geq
 C_{p,q,r}^{\mathrm{n}(L)}.
 \label{eq:all-lc-reverse-lower}
\end{align}

For the opposite inequalities, choose a compact open subgroup
$U\subseteq Q$ and let
\begin{align*}
 H=\pi^{-1}(U).
\end{align*}
Then $H$ is open and almost connected.  By
Lemma~\ref{lem:almost-connected-reduction}, there is a connected Lie
group $M$ such that
\begin{align*}
 \mathsf{Y}_{p,q}(H)
 =
 \mathsf{Y}_{p,q}(M),
 \qquad
 \mathsf{R}_{p,q}(H)
 =
 \mathsf{R}_{p,q}(M),
\end{align*}
and
\begin{align*}
 \mathrm{n}(M)
 =
 \mathrm{n}(H)
 =
 \mathrm{n}(L).
\end{align*}
The connected Lie-group theorem gives
\begin{align*}
 \mathsf{Y}_{p,q}(H)
 =
 \mathsf{R}_{p,q}(H)
 =
 C_{p,q,r}^{\mathrm{n}(L)}
\end{align*}
in their respective exponent ranges.  Since $H$ is open in $L$,
Lemma~\ref{lem:open-subgroup-tests} yields
\begin{align*}
 \mathsf{Y}_{p,q}(L) \geq C_{p,q,r}^{\mathrm{n}(L)},\quad
 \mathsf{R}_{p,q}(L)\leq C_{p,q,r}^{\mathrm{n}(L)}.
\end{align*}
Together with
\eqref{eq:all-lc-forward-upper} and
\eqref{eq:all-lc-reverse-lower}, these inequalities prove
the two interior assertions of
Theorem~\ref{thm:main}\,(\ref{item:main-forward}) and
Theorem~\ref{thm:main}\,(\ref{item:main-reverse}).

It remains to treat the forward boundary.  On that boundary, $C_{p,q,r}=1.$
The universal weighted Young inequality gives the upper bound one.

Choose a nonnegative normalized two-sided $C_{c}$ approximate
identity $\left(u_{j}\right)$ whose supports shrink to the identity
and with
\begin{align*}
 \|u_{j}\|_{L^{1}(L)}=1
\end{align*}
throughout the endpoint argument.  If $p=1$, then $r=q$, and, when
$q<\infty$,
\begin{align*}
 u_{j}*g\longrightarrow g
\end{align*}
in $L^{q}(L)$.  If $q=\infty$, fix a nonzero
$g\in C_{c}(L)$; the same convergence holds uniformly by uniform
continuity under translations.

If $q=1$, then $r=p$.  Using the two-sided approximate identity
chosen above, let
\begin{align*}
 g_{j}
 =
 u_{j}\Delta_{L}^{-\frac{1}{p'}}.
\end{align*}
Then, when $p<\infty$,
\begin{align*}
 f*
 \left(
 g_{j}\Delta_{L}^{\frac{1}{p'}}
 \right)
 =
 f*u_{j}
 \longrightarrow f
\end{align*}
in $L^{p}(L)$.  If $p=\infty$, fix a nonzero
$f\in C_{c}(L)$ and use uniform convergence, again by uniform
continuity under translations.  In either case
\begin{align*}
 \|g_{j}\|_{L^{1}(L)}
 \longrightarrow1
\end{align*}
because $\Delta_{L}$ tends uniformly to one on the shrinking supports
of $u_{j}$.

Finally, suppose $r=\infty$, $q=p'$, and $1<p<\infty$.  Define
\begin{align*}
 (Jg)(y)
 =
 g(y^{-1})
 \Delta_{L}(y^{-1})^{\frac{1}{p'}}.
\end{align*}
The inversion formula gives
\begin{align*}
 \|Jg\|_{L^{p'}(L)}
 =
 \|g\|_{L^{p'}(L)}.
\end{align*}
The modular identity also gives $J^{2}=I$, so this isometry is
surjective.
Moreover,
\begin{align*}
 \mathcal{T}_{L}(f,g)(e)
 =
 \int_{L}f(y)(Jg)(y)\,dy.
\end{align*}
Choosing $Jg$ to be a H\"older extremizer for $f$ proves that the
optimal $L^{p}\times L^{p'}\to L^{\infty}$ constant is at least one.
Thus every forward boundary constant equals one.
\end{proof}

\begin{remark}\label{rem:modular-weight-necessary}
The factor $\Delta_{L}^{\frac{1}{p'}}$ cannot in general be removed.  If $L$ is nonunimodular, choose
$a\in L$ and define
\begin{align*}
 g_{a}(x)
 =
 \Delta_{L}(a)^{\frac{1}{q}}g(xa).
\end{align*}
Then
\begin{align*}
 \|g_{a}\|_{L^{q}(L)}
 =
 \|g\|_{L^{q}(L)}
\end{align*}
while a direct change of variables gives
\begin{align*}
 \|f*g_{a}\|_{L^{r}(L)}
 =
 \Delta_{L}(a)^{\frac{1}{p'}}
 \|f*g\|_{L^{r}(L)}.
\end{align*}
Since the image of a nontrivial modular homomorphism is unbounded
above and below, the unweighted forward constant is infinite in the
interior range and the unweighted reverse constant is zero.
\end{remark}

\section{Examples}
\label{sec:examples}

Retain the notation $C_{p,q,r}$ from
Theorem~\ref{thm:euclidean-young}.  For the forward range one has
$C_{p,q,r}\leq1$, whereas for the reverse range one has
$C_{p,q,r}\geq1$.
Theorem~\ref{thm:main}\,(\ref{item:main-forward}) and
Theorem~\ref{thm:main}\,(\ref{item:main-reverse}) give the following
constants in both ranges, with the direction of the inequality chosen
accordingly.

The theorem immediately gives genuinely non-Lie examples.  If $D$ is
a second countable totally disconnected locally compact group, then
\begin{align*}
 \mathrm{n}(D)=0,
 \qquad
 \mathsf{Y}_{p,q}(D)=\mathsf{R}_{p,q}(D)=1
\end{align*}
in the corresponding exponent ranges.  This applies, for example, to
additive and linear groups over non-Archimedean local fields and to
closed second countable subgroups of automorphism groups of locally
finite trees.  More generally, for every $d\geq0$,
\begin{align*}
 \mathrm{n}(\mathbb{R}^{d}\times D)=d,
\end{align*}
so the sharp constant on $\mathbb{R}^{d}\times D$ is
$C_{p,q,r}^{d}$.

As a basic nonunimodular example, consider the affine group
\begin{align*}
 G_{\mathrm{aff}}
 =
 \mathbb{R}\rtimes\mathbb{R}_{>0},
 \qquad
 (b,a)(b',a')=(b+ab',aa').
\end{align*}
With left Haar measure $a^{-2}\,db\,da$, its modular function is
\begin{align*}
 \Delta_{G_{\mathrm{aff}}}(b,a)=a^{-1}.
\end{align*}
The group is connected solvable and has no nontrivial compact
subgroup, hence
\begin{align*}
 \mathrm{n}(G_{\mathrm{aff}})=2.
\end{align*}
Consequently the sharp weighted convolution inequality has the factor
$C_{p,q,r}^{2}$ and uses
\begin{align*}
 g(b,a)\Delta_{G_{\mathrm{aff}}}(b,a)^{\frac{1}{p'}}
 =
 g(b,a)a^{-\frac{1}{p'}}.
\end{align*}

We use the standard real-form notation.  Thus
$\operatorname{SO}_{0}(a,b)$ is the identity component of
\begin{align*}
 \left\{g\in\operatorname{SL}_{a+b}(\mathbb{R}):
 g^{\mathsf{T}}\operatorname{diag}(I_{a},-I_{b})g
 =\operatorname{diag}(I_{a},-I_{b})\right\},
\end{align*}
$\operatorname{Sp}(2n,\mathbb{R})$ is the real symplectic group,
$\operatorname{Sp}(a,b)$ is the quaternionic unitary group of
signature $(a,b)$, and $\operatorname{SO}^{*}(2n)$ is the real form of
$\operatorname{SO}(2n,\mathbb{C})$ with maximal compact subgroup
$\operatorname{U}(n)$.  A complex classical group described as a real
group is regarded as a real Lie group, so its real dimension is twice
its complex dimension.  For an exceptional symbol such as
$E_{6(-26)}$, $F_{4(4)}$, or $G_{2(2)}$, the subscript identifies the
real form by the signature of its Killing form.  A tilde denotes the
simply connected covering group.

\begin{center}
\begin{tabular}{lll}
\toprule
$G$ & maximal compact subgroup $K$ & sharp constant \\
\midrule
compact connected semisimple $G$ & $G$ & $1$ \\
$\operatorname{SL}_{2}(\mathbb{R})$ & $\operatorname{SO}(2)$ & $C_{p,q,r}^{2}$ \\
$\widetilde{\operatorname{SL}}_{2}(\mathbb{R})$ & trivial & $C_{p,q,r}^{3}$ \\
$\operatorname{SL}_{2}(\mathbb{C})$ & $\operatorname{SU}(2)$ & $C_{p,q,r}^{3}$ \\
$\operatorname{SO}_{0}(n,1)$, $n\geq2$ & $\operatorname{SO}(n)$ & $C_{p,q,r}^{n}$ \\
$\operatorname{SL}_{n}(\mathbb{R})$, $n\geq2$ & $\operatorname{SO}(n)$ & $C_{p,q,r}^{\frac{n(n+1)}{2}-1}$ \\
\bottomrule
\end{tabular}
\end{center}

The same computation gives a wider list of classical finite-center examples for classical groups.

\begin{example}\label{prop:classical-examples}
For each finite-center group below, the exponent of the sharp constant $C_{p,q,r}^{d}$ is as follows. The below results from the standard dimension formulas in \cite{Hel2001,Kna2002}.
\begin{center}
\begin{tabular}{lll}
\toprule
$G$ & maximal compact subgroup $K$ & $d=\dim(G/K)$ \\
\midrule
$\operatorname{SL}_{n}(\mathbb{R})$
& $\operatorname{SO}(n)$
& $\frac{n(n+1)}{2}-1$ \\
$\operatorname{SL}_{n}(\mathbb{C})$ as a real group
& $\operatorname{SU}(n)$
& $n^{2}-1$ \\
$\operatorname{SO}_{n}(\mathbb{C})$ as a real group
& $\operatorname{SO}(n)$
& $\frac{n(n-1)}{2}$ \\
$\operatorname{Sp}_{2n}(\mathbb{C})$ as a real group
& $\operatorname{Sp}(n)$
& $n(2n+1)$ \\
$\operatorname{SU}(a,b)$
& $\operatorname{S}(\operatorname{U}(a)\times\operatorname{U}(b))$
& $2ab$ \\
$\operatorname{SO}_{0}(a,b)$
& $\operatorname{SO}(a)\times\operatorname{SO}(b)$
& $ab$ \\
$\operatorname{Sp}(2n,\mathbb{R})$
& $\operatorname{U}(n)$
& $n(n+1)$ \\
$\operatorname{SO}^{*}(2n)$
& $\operatorname{U}(n)$
& $n(n-1)$ \\
$\operatorname{Sp}(a,b)$
& $\operatorname{Sp}(a)\times\operatorname{Sp}(b)$
& $4ab$ \\
\bottomrule
\end{tabular}
\end{center}
\end{example}

For the indicated finite-center real forms, the sharp exponent is
given in the last column.
\begin{center}
\begin{tabular}{lll}
\toprule
$G$ & Lie algebra of $K$ & $d$ \\
\midrule
$E_{6(-26)}$ & $\mathfrak{f}_{4}$ & $26$ \\
$E_{6(-14)}$ & $\mathfrak{so}(10)\oplus\mathfrak{so}(2)$ & $32$ \\
$E_{7(-25)}$ & $\mathfrak{e}_{6}\oplus\mathfrak{so}(2)$ & $54$ \\
$E_{7(7)}$ & $\mathfrak{su}(8)$ & $70$ \\
$E_{8(-24)}$ & $\mathfrak{e}_{7}\oplus\mathfrak{su}(2)$ & $112$ \\
$E_{8(8)}$ & $\mathfrak{so}(16)$ & $128$ \\
$F_{4(-20)}$ & $\mathfrak{so}(9)$ & $16$ \\
$F_{4(4)}$ & $\mathfrak{sp}(3)\oplus\mathfrak{sp}(1)$ & $28$ \\
$G_{2(2)}$ & $\mathfrak{so}(4)$ & $8$ \\
\bottomrule
\end{tabular}
\end{center}
These are the standard real-form and maximal-compact tables; see \cite{Ada1996,OV1994}.

\begin{example}\label{ex:infinite-central-covers}
The next examples exhibit the change in noncompact dimension caused
by unwrapping or compactifying a central helical direction. 
The noncompact dimensions of the universal covering groups
of the Hermitian simple groups are
\begin{center}
\begin{tabular}{ll}
\toprule
$\widetilde{G}$ & $\mathrm{n}(\widetilde{G})$ \\
\midrule
$\widetilde{\operatorname{SL}}_{2}(\mathbb{R})$ & $3$ \\
$\widetilde{\operatorname{SU}}(a,b)$ & $2ab+1$ \\
$\widetilde{\operatorname{Sp}}(2n,\mathbb{R})$ & $n(n+1)+1$ \\
$\widetilde{\operatorname{SO}}_{0}(2,n)$ & $2n+1$ \\
$\widetilde{\operatorname{SO}}^{*}(2n)$ & $n(n-1)+1$ \\
$\widetilde{E}_{6(-14)}$ & $33$ \\
$\widetilde{E}_{7(-25)}$ & $55$ \\
\bottomrule
\end{tabular}
\end{center}
The additional one comes from unwrapping the central circle in the
maximal compact subgroup.  Theorem~\ref{thm:main}\,(\ref{item:main-forward})
and Theorem~\ref{thm:main}\,(\ref{item:main-reverse}) give the sharp constant
$C_{p,q,r}^{\mathrm{n}(\widetilde{G})}$ in every row.
\end{example}

\begin{example}\label{ex:diagonal-central-quotient}
Let $z$ generate the infinite cyclic center of
$\widetilde{\operatorname{SL}}_{2}(\mathbb{R})$ and set
\begin{align*}
 L=
 \frac{
 \widetilde{\operatorname{SL}}_{2}(\mathbb{R})
 \times
 \widetilde{\operatorname{SL}}_{2}(\mathbb{R})
 }{\langle(z,z)\rangle}.
\end{align*}
The two universal factors contribute $3+3$ noncompact directions,
while the rank-one central lattice compactifies one helical direction.
Thus
\begin{align*}
 \mathrm{n}(L)=5.
\end{align*}
The sharp constant is $C_{p,q,r}^{5}$ by
Theorem~\ref{thm:main}\,(\ref{item:main-forward}),
Theorem~\ref{thm:main}\,(\ref{item:main-reverse}), and
Lemma~\ref{lem:central-lattice-series}.  Direct multiplicativity over
the discrete kernel would miss the compactified helical direction.
\end{example}

For example, in the reverse range
\begin{align*}
 p=q=\frac{2}{3},
 \qquad
 r=\frac{1}{2},
 \qquad
 C_{p,q,r}=\frac{8}{3\sqrt{3}}.
\end{align*}
Since
\begin{align*}
 \dim\left(\operatorname{SL}_{2}(\mathbb{R})/\operatorname{SO}(2)\right)=2,
\end{align*}
Theorem~\ref{thm:main}\,(\ref{item:main-reverse}) yields the sharp inequality
\begin{align*}
 \|f*g\|_{L^{\frac{1}{2}}(\operatorname{SL}_{2}(\mathbb{R}))}
 \geq
 \frac{64}{27}
 \|f\|_{L^{\frac{2}{3}}(\operatorname{SL}_{2}(\mathbb{R}))}
 \|g\|_{L^{\frac{2}{3}}(\operatorname{SL}_{2}(\mathbb{R}))}
\end{align*}
for all nonnegative $f$ and $g$ in the indicated spaces.

For the universal covering group, the same exponents give
\begin{align*}
 \|f*g\|_{L^{\frac{1}{2}}(\widetilde{\operatorname{SL}}_{2}(\mathbb{R}))}
 \geq
 \frac{512}{81\sqrt{3}}
 \|f\|_{L^{\frac{2}{3}}(\widetilde{\operatorname{SL}}_{2}(\mathbb{R}))}
 \|g\|_{L^{\frac{2}{3}}(\widetilde{\operatorname{SL}}_{2}(\mathbb{R}))}.
\end{align*}

\section*{Declaration of generative AI use}
During the preparation of this work, the authors used generative AI
tools to improve the language and readability of the manuscript and
to assist with developing and checking mathematical arguments.
The authors reviewed and revised the AI-assisted content and verified
the mathematical statements and proofs.
The authors take full responsibility for the accuracy and integrity
of the manuscript.

{\bf Acknowledgement.} J. Wu was supported by grants from Beijing Institute of Mathematical Sciences and Applications.
J.~Wu was supported by NSFC (Grant no. 12371124).  Fulin Yang is supported by NSFC (Grant no. 12601240)

\end{document}